\documentclass[11pt,reqno]{amsart}
\usepackage{amsmath,amssymb,amsthm}
\usepackage[margin=1.2in]{geometry}
\usepackage{tikz}
\usetikzlibrary{arrows.meta,decorations.pathreplacing}
\usepackage[colorlinks=true,linkcolor=blue,citecolor=blue,urlcolor=blue]{hyperref}

\theoremstyle{plain}
\newtheorem{mainthm}{Theorem}

\newtheorem{thm}{Theorem}[section]
\newtheorem{prop}[thm]{Proposition}
\newtheorem{cor}[thm]{Corollary}
\newtheorem{lem}[thm]{Lemma}
\theoremstyle{definition}
\newtheorem{defn}[thm]{Definition}
\theoremstyle{remark}
\newtheorem{rem}[thm]{Remark}
\numberwithin{equation}{section}

\newcommand{\thmref}[1]{Theorem~\ref{#1}}
\newcommand{\propref}[1]{Proposition~\ref{#1}}
\newcommand{\corref}[1]{Corollary~\ref{#1}}
\newcommand{\lemref}[1]{Lemma~\ref{#1}}

\newcommand{\remref}[1]{Remark~\ref{#1}}
\newcommand{\secref}[1]{Section~\ref{#1}}
\newcommand{\figref}[1]{Figure~\ref{#1}}

\newcommand{\CC}{\mathbb{C}}
\newcommand{\RR}{\mathbb{R}}
\newcommand{\NN}{\mathbb{N}}
\newcommand{\QQ}{\mathbb{Q}}
\newcommand{\DD}{\mathbb{D}}
\newcommand{\riem}{\widehat{\CC}}
\newcommand{\ov}{\overline}
\DeclareMathOperator{\diam}{diam}
\DeclareMathOperator{\dist}{dist}

\newcommand{\cA}{\mathcal{A}}
\newcommand{\HH}{\mathcal{H}}
\newcommand{\eps}{\varepsilon}

\title{Computability of conformal welding}
\author[I. Binder]{Ilia Binder}
\address{Department of Mathematics, University of Toronto, Toronto, Ontario, Canada}
\email{ilia@math.toronto.edu}
\author[M. Yampolsky]{Michael Yampolsky}
\address{Department of Mathematics, University of Toronto, Toronto, Ontario, Canada}
\email{yampol@math.toronto.edu}
\author[M. Younsi]{Malik Younsi}
\address{Department of Mathematics, University of Hawai\textquoteleft i at M\=anoa, Honolulu, Hawaii, USA}
\email{malik.younsi@gmail.com}
\hypersetup{
  pdftitle={Computability of conformal welding},
  pdfauthor={Ilia Binder, Michael Yampolsky, Malik Younsi}
}
\providecommand{\cD}{\mathcal D}

\providecommand{\cE}{\mathcal E}

\providecommand{\area}{\operatorname{area}}
\date{}
\begin{document}

\begin{abstract}
We construct a computable welding whose Jordan realizations are
conformally removable and noncomputable as compact sets. Both Douglas
energies can be arbitrarily close to the least possible value $2\pi$.
Each energy and their minimum have the Turing degree of the halting problem.

For a Jordan curve locally a regular analytic arc off a set of zero length, the
welding and the value of the smaller energy, if finite, compute both
normalized boundary Riemann maps. Given the compact curve and poles
$z_+,\infty$, an upper bound for the smaller energy at these poles
suffices to compute a homeomorphic parametrization.

We also construct a computable compact removable curve with a computable
welding but no computable homeomorphic parametrization in its M\"obius
orbit. Each construction approximates any given Jordan curve and its
welding simultaneously.

For fixed complementary poles a uniform bound on the smaller energy
implies Fr\'echet convergence whenever the Hausdorff limit is a Jordan
curve. For rectifiable limits we give a sharp condition on energy growth. We also
prove reconstruction under Lehto's condition and compute a dense
sequence of normalized realizations from a name of a log-singular welding.
\end{abstract}
\maketitle

\section*{Introduction}
Let $W_+,W_-$ be the complementary domains
of a Jordan curve $\Gamma\subset\CC$, with $\infty\in W_-$. Conformal
maps $f_\pm:\DD\to W_\pm$ extend to homeomorphisms of the closures.
Write
$$
 u=f_+|_{S^1},\qquad v=f_-|_{S^1},\qquad h=u^{-1}\circ v.
$$
The map $h$ is a \emph{welding} of $\Gamma$. We call
$(\Gamma,f_+,f_-)$ a \emph{realization} of $h$ and $f_\pm(0)$ its
\emph{poles}. Since both source domains are disks, $h$ reverses
orientation and $k=h\circ c$ preserves it, where $c(z)=\ov z$.
By a common M\"obius transformation we obtain a \emph{normalized}
realization, i.e., one for which
$$
 f_+(0)=0,\qquad f_+'(0)=1,\qquad f_-(0)=\infty.
$$

Given a computable homeomorphic parametrization of a Jordan curve, one can compute a welding of the curve (\thmref{welding-comp}). To what extent can this procedure be reversed? Recall that a Jordan curve $\Gamma$ is \emph{conformally removable} if every homeomorphism of the sphere that is conformal off $\Gamma$ is M\"obius. In this case, the welding of $\Gamma$ determines it uniquely up to a M\"obius transformation. It is therefore natural to ask whether this uniqueness has an effective counterpart. More precisely, if the welding is computable, must some M\"obius image of $\Gamma$ be computable as a compact set? If both the curve and its welding are computable, must the curve admit a computable homeomorphic parametrization? We show that surprisingly both questions have negative answers.

The \emph{Douglas energy} of a continuous function $\varphi:S^1\to\CC$
is the Dirichlet integral of its Poisson extension $P[\varphi]$.
We write
$$
 \cD(\varphi)=\int_\DD|\nabla P[\varphi]|^2\,dA,\qquad
 E(h)=\min\{\cD(h),\cD(h^{-1})\}.
$$
Finiteness of either energy is independent of the choice of $f_\pm$
(\secref{en:preliminaries}).

A striking feature of our construction is that one can introduce ``folds'' of a fixed size into a Jordan curve while changing its welding arbitrarily little in the uniform norm. These folds nevertheless make a definite contribution to the Douglas energy of the welding. This observation suggests that knowledge of the energy may provide the additional information needed to recover the curve.

What can one recover from $h$ and $E(h)$? Suppose that $\Gamma$ is
locally a regular analytic arc off a set of zero length and $E(h)<\infty$.
Then one can compute both normalized boundary Riemann maps. An upper
bound for $E(h)$ does not suffice. Indeed, we construct a computable
welding for which both energies are arbitrarily close to $2\pi$,
although no M\"obius image of the curve is computable as a compact set.

Given $\Gamma$ as a compact set and the poles $z_+,\infty$, an upper
bound for $E(h)$ at these poles suffices to compute a homeomorphic
parametrization.

\subsection*{Computability conventions}
A \emph{name} of a real $x$ supplies rationals $q_n$ with
$|x-q_n|<2^{-n}$; $x$ is \emph{computable} if an algorithm produces
$q_n$ from $n$. For compact sets we use finite rational sets and
Hausdorff distance; for continuous circle maps, polygonal
approximations and the uniform norm.

A \emph{uniform} computation transforms any input name into an
output name, reading finitely many input terms for each output term.

An \emph{oracle} $X\subseteq\NN$ answers membership queries in $X$.
An object is \emph{$X$-computable} if an algorithm with oracle $X$
produces a name of it; $X=\varnothing$ gives ordinary computability.
A set is \emph{computably enumerable relative to $X$} if such an
algorithm lists its members. The \emph{jump} $X'$ consists of the
indices of oracle programs that halt on their own index with
oracle $X$; it is computably enumerable relative to $X$ and not
$X$-computable \cite[Part~I]{Soare2016}.

Write $A\le_T B$ when oracle $B$ decides membership in $A$, and
$A\equiv_T B$ when each computes the other; then they have the same
\emph{Turing degree}. The join $A\oplus B$ supplies both oracles.
For a real $x$ we use the degree of its lower cut $\{q\in\QQ:q<x\}$.
For each fixed $x$ an oracle computes this cut if and only if it
computes some name of $x$. Indeed, for irrational $x$ one can decide
$q<x$ by successive approximation, and for rational $x$ the cut is
computable. The passage from a name to the cut is not uniform in $x$.

\subsection*{Dense counterexamples}
\begin{mainthm}
\label{density:main}
Let $X\subseteq\NN$ be any oracle, let $\gamma:S^1\to\Gamma$ be a
homeomorphic parametrization of a Jordan curve, and let $h$ be any
welding of $\Gamma$. For every $\eps>0$ there are homeomorphic
parametrizations $\gamma_i:S^1\to\Gamma_i$ and $X$-computable weldings
$h_i$ of $\Gamma_i$, $i=1,2$, such that
$$
 \|\gamma_i-\gamma\|_\infty<\eps,\qquad
 \|h_i-h\|_\infty<\eps,\qquad
 \|h_i^{-1}-h^{-1}\|_\infty<\eps,
$$
with the following properties.
\begin{enumerate}
\item No curve in the M\"obius orbit of $\Gamma_1$ is $X$-computable
as a compact set. Both Douglas energies are finite, and
$$
 X\oplus\cD(h_1)\equiv_T X\oplus\cD(h_1^{-1})
 \equiv_T X\oplus E(h_1)\equiv_T X'.
$$
\item $\Gamma_2$ is an $X$-computable compact set, but no curve in its
M\"obius orbit has an $X$-computable homeomorphic parametrization.
Both Douglas energies are infinite.
\end{enumerate}
Both curves are locally regular analytic arcs except at countably
many points. In particular they have $\sigma$-finite length and
are conformally removable.
\end{mainthm}

Given $X$, either energy in (1), or their minimum, determines which
programs halt with oracle $X$. The given $\gamma$ and $h$ may be
noncomputable. For $\gamma(z)=z$, $h(z)=\ov z$, we can also arrange
$$
 2\pi<\cD(h_1),\,\cD(h_1^{-1})<2\pi+\eps ,
$$
where $2\pi$ is the least possible energy (\corref{density:minimum}).

A circle homeomorphism is \emph{locally quasisymmetric} on an open
set if it is quasisymmetric in the chordal metric on some open arc
about each point of the set. Each $\Gamma_i$ has a point $p_i$ such
that every welding $u^{-1}\circ v$ of $\Gamma_i$ is locally
quasisymmetric off $v^{-1}(p_i)$ and quasisymmetric on no open arc
containing that point.

\subsection*{Recovery from the compact curve}

A number in $[0,\infty]$ is \emph{lower semicomputable}
if one can enumerate all rationals strictly below it.

A strictly increasing function $m(r)$ tending to zero with $r$ is a
\emph{modulus of local connectivity} for $\Gamma$ if any two points
of $\Gamma$ at distance less than $r$ lie on a subarc of diameter
at most $m(r)$, for all sufficiently small $r>0$.

\begin{mainthm}
\label{energy:main}
Let $X\subseteq\NN$ be any oracle. Let $\Gamma$ be an $X$-computable
compact Jordan curve and $z_+\in W_+$ an $X$-computable point.
Choose $f_+(0)=z_+$ and $f_-(0)=\infty$, with arbitrary phases,
and let $h$ be the corresponding welding. Both Douglas energies are
lower semicomputable relative to $X$, uniformly from $\Gamma,z_+$.

If $E(h)<\infty$, then $\Gamma$ has an $X$-computable homeomorphic
parametrization. Uniformly from $\Gamma,z_+$ and a rational
$M\ge E(h)$, one computes a modulus of local connectivity and a
homeomorphic parametrization. The algorithm requires neither a
name of $h$ nor a choice of a finite-energy side.
\end{mainthm}

Thus, if an $X$-computable compact Jordan curve has no
$X$-computable homeomorphic parametrization, both Douglas energies
of every welding of the curve are infinite. This gives the assertion
about the energies in (2) of \thmref{density:main}.

Write $d_H$ for the Hausdorff distance. Let $\gamma,\lambda$ be
consistently oriented homeomorphic parametrizations of the Jordan
curves $\Gamma,\Lambda$. Their \emph{Fr\'echet distance} is
$$
 d_{\mathrm F}(\Gamma,\Lambda)=
 \inf_{\varphi\in\operatorname{Homeo}_+(S^1)}
 \|\gamma-\lambda\circ\varphi\|_\infty .
$$
It is independent of the chosen parametrizations and dominates $d_H$.

\thmref{energy:main} has a somewhat unexpected consequence for
conformal welding. A uniform bound on the smaller of the two Douglas
energies suffices to deduce Fr\'echet convergence from Hausdorff
convergence. To the best of our knowledge, this result is new.
For rectifiable limits we obtain a sharp estimate on the allowable
rate of growth of the energies.

\begin{mainthm}[Stability under energy bounds]
\label{stability:main}
Let $\Gamma_n,\Gamma\subset\CC$ be Jordan curves with common
complementary poles $z_\pm$, and let $h_n,h$ be the corresponding
weldings. Suppose that $\delta_n=d_H(\Gamma_n,\Gamma)\to0$.
\begin{enumerate}
\item[(i)] If $\sup_n E(h_n)<\infty$, then
$d_{\mathrm F}(\Gamma_n,\Gamma)\to0$.
\item[(ii)] If every open subarc of $\Gamma$ contains a nontrivial
rectifiable subarc, it suffices that $\delta_n E(h_n)\to0$ along
the indices with $\delta_n>0$.
\end{enumerate}
In either case, with fixed phases, both Riemann maps converge uniformly
on the closed disk, in the spherical metric for the exterior map.
Also, $h_n\to h$ and $h_n^{-1}\to h^{-1}$ uniformly.

The order of growth in (ii) is sharp even when $\Gamma$ is a rectangle.
\end{mainthm}

Observe that even uniform convergence of the weldings and their
inverses, together with Hausdorff convergence of the curves, does
not imply Fr\'echet convergence (\corref{m2:classical}).

\subsection*{Effective reconstruction from a welding}
A homeomorphism $H$ of $\DD$ has \emph{finite distortion} if
$H\in W^{1,1}_{\mathrm{loc}}$, its Jacobian $J_H$ is nonnegative and
locally integrable, and $DH=0$ almost everywhere on $\{J_H=0\}$.
Its distortion is
$$
 K_H=\frac{\|DH\|_{\mathrm{op}}^2}{J_H},
 \qquad K_H=1\quad\text{where }DH=0.
$$
We say that $H$ has \emph{integrable distortion} if $K_H\in L^1(\DD)$.
An integral bound on the distortion of an extension of $k$ or $k^{-1}$
also suffices in \thmref{energy:main} (\corref{en:cor:lehto}).

For a measurable function $K\ge1$ on $\CC$ put
$$
 L_K(z,r,R)=\int_r^R\Bigl(\int_0^{2\pi}K(z+\rho e^{i\theta})\,d\theta\Bigr)^{-1}
 \frac{d\rho}{\rho}.
$$
Here $1/\infty=0$. We say that the \emph{Lehto integral} diverges
at $z$ if $L_K(z,r,R)\to\infty$ as $r\to0$ for some, or equivalently
every, $R>0$. A \emph{uniform Lehto gauge} on $S^1$ is a nonincreasing
function $\Lambda:(0,R_0)\to[0,\infty)$ such that
$$
 L_K(z,r,R_0)\ge\Lambda(r)\quad(z\in S^1,\ 0<r<R_0),
 \qquad \lim_{r\to0}\Lambda(r)=\infty.
$$
For a disk extension $H$ we put $K=K_H$ in $\DD$ and $K=1$ elsewhere.

\begin{mainthm}
\label{rec:holder-main}\label{deg:rec:lehto-gauge}
Let $X\subseteq\NN$ be any oracle.
\begin{enumerate}
\item[(i)] Let $h$ be an $X$-computable welding of a Jordan curve
$\Gamma$. Suppose that one of the following conditions holds.
\begin{enumerate}
\item[(a)] One of the boundary Riemann maps is H\"older of positive order.
\item[(b)] The curve $\Gamma$ is conformally removable and one of the
boundary Riemann maps has an $X$-computable modulus of continuity.
\end{enumerate}
Then the normalized realization has $X$-computable boundary Riemann
maps. In either case we can compute both maps uniformly from $h$ and
a modulus of continuity for one of the normalized boundary maps,
without knowing which one.
\item[(ii)] Let $h$ be an $X$-computable orientation-reversing circle
homeomorphism. Suppose $\varphi=h\circ c$ or $\varphi=(h\circ c)^{-1}$
has a homeomorphic disk extension of integrable distortion $K$.
If the Lehto integral diverges at every point of $S^1$, then $h$
has a Jordan realization.
From $h$ and either of the following data one computes a common
modulus for both normalized boundary maps of all realizations.
\begin{enumerate}
\item[(a)] A uniform Lehto gauge and a positive rational lower bound
for its outer radius $R_0\le1$. The choice of $\varphi$ need not be given.
\item[(b)] A name of $\cD(\varphi^{-1})$ and the choice of $\varphi$.
\end{enumerate}
If some realization is conformally removable, the same data compute
both normalized boundary maps.
\item[(iii)] Let $h$ be an $X$-computable welding of a Jordan curve
which is locally a regular analytic arc off a set of zero length.
If $E(h)<\infty$, one computes both normalized boundary maps
uniformly from $h$ and a name of $E(h)$. One can use instead the value
of either finite energy with its direction specified.
\end{enumerate}
\end{mainthm}

In (iii) no description of the analytic arcs or exceptional set is
needed. In (1) of \thmref{density:main} we can also arrange that
$h_1\circ c$ and its inverse have locally quasiconformal disk
extensions of integrable distortion for which the Lehto integral
diverges at every point of $S^1$. By \thmref{rec:holder-main}(ii)
neither extension can have an $X$-computable uniform Lehto gauge.

\subsection*{Flexible curves}
A Jordan curve is \emph{flexible} if homeomorphisms of the sphere
conformal off the curve can map it arbitrarily close in Hausdorff
distance to any given Jordan curve, with one prescribed point in
each complementary domain sent to a prescribed point on the
corresponding side of the target. Bishop~\cite[Theorem~3]{Bishop2007}
proved that the weldings of flexible curves are precisely the
\emph{log-singular} homeomorphisms. This means that there is a Borel
set $E\subset S^1$ such that both $E$ and $h(S^1\setminus E)$ have
zero logarithmic capacity.

Both Douglas energies of a log-singular homeomorphism $h$ are infinite.
Indeed, let $m$ be normalized arclength on $S^1$. By Astala, Iwaniec,
Martin and Onninen \cite[Theorem~11.1 and proof of Theorem~11.4]{AIMO},
$\cD(h)<\infty$ if and only if $(h^{-1})_*m$ has finite logarithmic
energy. For $h$ reversing orientation apply their result to $c\circ h$,
since $c$ preserves $m$ and reflection preserves Douglas energy.
But $m(h(S^1\setminus E))=0$, so $(h^{-1})_*m$ is carried by $E$,
a contradiction. The same argument applies to $h^{-1}$.

\begin{mainthm}
\label{flex:main}
Let $X\subseteq\NN$ be any oracle, and let $h:S^1\to S^1$ be an
$X$-computable orientation-reversing log-singular homeomorphism.
Uniformly from a name of $h$, one computes relative to $X$ a sequence
dense in the set of all normalized Jordan realizations in the
uniform norm on the two boundary maps. The conformal maps, including
their boundary extensions, are computable uniformly in the sequence.
\end{mainthm}

This gives an $X$-computable homeomorphic parametrization of a flexible realization
of $h$, without a description of $E$. Two names of the same $h$ may
give different dense sequences.

\subsection*{The three descriptions}
Write $K,P$ for the existence of a M\"obius representative computable
as a compact set or with a computable homeomorphic parametrization,
respectively, and $W$ for the existence of a computable welding.
A M\"obius transformation leaves the welding
unchanged or replaces it by its inverse if the sides are interchanged.
By \thmref{welding-comp}, \thmref{density:main} and
\corref{s2:any-welding},
$$
 P\Longrightarrow (K\ \text{and}\ W),\qquad
 K\not\Rightarrow W,\qquad W\not\Rightarrow K,\qquad
 (K\ \text{and}\ W)\not\Rightarrow P.
$$
If at least one Douglas energy is finite, \thmref{energy:main}
and \thmref{density:main}(1) give
$$
 K\Longleftrightarrow P\Longrightarrow W,\qquad W\not\Longrightarrow K.
$$
For a removable curve with a computable modulus for one boundary
Riemann map all three conditions are equivalent
(\corref{rec:holder-equivalence}).

\subsection*{Outline of the proofs}
In \secref{sec:statement2} thin hooks force every modulus of the welding
or its inverse to compute a noncomputable set. In \secref{sec:reconstruction}
we use a boundary modulus to obtain an effectively compact family of
realizations. Removability gives uniqueness.

In \secref{en:recovery} we try the energy bound on both sides and
discard a side when we find a violation. Since computability implies
continuity, the uniformity in \thmref{energy:main} gives the
non-effective assertion of \thmref{stability:main}(i).

For \thmref{density:main} we insert folds at the enumeration stages
of a given set (\secref{sec:inverse}). A modulus of local connectivity
bounds the enumeration times. In \secref{sec:m1} a folded patch of
size $r$ has energy of order $r^2$ in either direction, uniformly in
the mesh.
In \secref{sec:m2} we confine the folds to thin ellipses.

For \thmref{stability:main}(ii) we estimate the Dirichlet integral on
segments transverse to a rectifiable arc (\secref{en:sharp-rate}).
In \secref{sec:flexible} we use short crosscuts to recognize the open
balls containing a realization.

\subsection*{Relation to earlier work}
Binder, Rojas, and Yampolsky
\cite[Theorem~4.4]{Binder_Rojas_Yampolsky_2014} characterize effective
boundary extension of a computable Riemann map by a computable
Carath\'eodory modulus (\secref{sec:moduli}). H\"older removability follows from
Jones--Smirnov~\cite[Corollary~2]{JonesSmirnov2000}.
The class of conformally removable Jordan curves is not Borel in the
Hausdorff hyperspace \cite[Theorem~1.2]{BishopRemovability}. We take
removability as a promise whenever it is assumed.

Hamilton~\cite[pp.~141--142]{Hamilton2002} gives a sufficient welding
condition using Dirichlet integrals with matching traces. We obtain
a diameter estimate and an effective search. Lehto's integral
condition provides such tests \cite{Lehto1970},
\cite[Theorem~20.9.4]{AIM2009}, \cite[Theorem~2.1]{AJKS2011}.
A disk extension $H$ of finite distortion is a \emph{David extension}
if $\int_\DD e^{pK_H}\,dA<\infty$ for some $p>0$
\cite{David1988,AIM2009}. When $k$ or $k^{-1}$ admits such an extension
we combine a finite-scale version of the
estimate in \cite[Section~3]{RSY2012} with the removability theorem
for David images of John domain boundaries \cite[Theorem~2.13]{LMMN}.

Astala, Iwaniec, Martin and Onninen~\cite{AIMO}, and Hencl, Koskela
and Onninen~\cite[Section~3]{HKO}, relate finite Douglas
energy to homeomorphic extensions with integrable distortion.
By the inverse-distortion identity \cite[Theorem~2.1]{HKO} we obtain
a bound for the Dirichlet integral of an extension of the inverse
Riemann map across $\Gamma$ (\lemref{en:lem:inverse-extension}).
\thmref{density:main}(1) shows why the compact curve is needed when
both energies are finite and the Lehto integrals diverge uniformly.

Miller's switchbacks \cite[Example 5.1]{Miller2002} give a computable
compact arc with computable endpoints and no computable injective
parametrization; he also notes a modification to an embedded circle.
Gu, Lutz, and Mayordomo
\cite[Theorem~3.2]{LM} construct a rectifiable arc for which every
computable parametrization retraces subarcs. In \thmref{density:main}(2) the curve is removable, its welding
is computable and no M\"obius image admits a computable homeomorphic
parametrization. Late enumeration also appears in
\cite[Theorem~4.6]{Binder_Rojas_Yampolsky_2014} for a non-Jordan boundary.

Bishop~\cite[Theorem~1]{Bishop2007} approximates any orientation-preserving
circle homeomorphism $w$ by a welding agreeing with $w$ off a set $E$
with $|E|,|w(E)|$ small, hence uniformly in both directions. Our folds
use his foliation, collapse and oscillating curves
\cite[Section~6]{Bishop2007}. We use \cite[Theorem~2.3]{BRY2019}
to identify the limits of both harmonic measures under a common
collapse. For \thmref{density:main} we control arbitrarily late
welding changes while preserving removability.

Our proof of \thmref{flex:main} uses analytic approximations as in
Rodriguez \cite[Theorem~6.3 and proof of Theorem~8.1]{Rodriguez2026Dimension}.
Bishop's localized realizations \cite[Theorem~25 and Lemma 29]{Bishop2007}
and the geodesic estimate of \lemref{flex:shadowing} give the test
in \lemref{flex:ball}.

Margarint and Mesikepp \cite[Lemma~4.9]{MM2024} give slit weldings
converging uniformly to that of a vertical segment, without uniform
convergence of the driving functions or hitting times.
For Jordan curves see \corref{m2:classical} and \remref{fold:classical}.

\section{Preliminaries}
\label{sec:jordan-moduli}

\subsection{Names, uniformity and effective compactness}
\label{sec:computability}
We use the conventions of \cite[Chapters~2--3, 5--6]{Weihrauch2000}.
We describe a continuous map $f$ on a given compact set by a procedure
which, with access to an oracle if necessary, computes a name of $f(x)$
from any name of $x$ in the set. The procedure together with its oracle
is a name of $f$.
On the circle we usually use the following equivalent description.

\begin{defn}\label{dyadic-polygonal}
A \emph{dyadic polygonal map} on $S^1$ is affine in normalized
angle on each interval $[j2^{-N},(j+1)2^{-N}]$ for some $N$, with
dyadic complex values at the endpoints. A name of a continuous
map $\gamma:S^1\to\CC$ supplies such approximations within $2^{-n}$
in the uniform norm on input $n$.
\end{defn}

A sufficiently close polygonal approximation gives the required value
at a point. Conversely, use the modulus in \propref{ca:operations} to
choose a fine mesh and interpolate approximate values at its vertices.

\emph{Uniformity.} A uniform algorithm uses only the names and bounds
specified in the statement. It works relative to any oracle $X$.
For a single object we can fix rational bounds whose existence is known. For instance, any H\"older
map, even a noncomputable one, has a computable modulus of continuity.
On distances less than one we can decrease the exponent to a positive
rational and increase the constant to an integer. Similarly, in
\thmref{energy:main} finiteness of $E(h)$ allows us to fix an integer
upper bound. The uniform algorithm takes a bound as input.

A single-valued operation computable uniformly from names is continuous
in the metrics used here for points, compact sets and circle maps. Indeed, the finitely many approximations
read for a given output accuracy remain valid for all sufficiently
close inputs, by the strict error inequalities. They can be completed
to names of those inputs.

\emph{Search.} A condition is \emph{semidecidable} if an algorithm
halts exactly when it holds. For instance, $x<y$ is semidecidable
from names of $x,y$, whereas equality is not. To find a successful
test in a computable list of such tests, at stage $n$ run the first
$n$ tests for $n$ steps each. This is called dovetailing. In particular,
if $a_j\to0$ and the reals $a_j$ are uniformly computable, we can
find a $j$ with $|a_j|<\eps$ for any rational $\eps>0$, even without
a rate of convergence.

For a lower semicomputable real $a$ relative to $X$, the test $q<a$
is semidecidable relative to $X$ for rational $q$. Thus $X'$ decides
these tests and computes $a$ by bisection.

\begin{prop}\label{ca:operations}
The following operations are uniform in the names of the data.
\begin{enumerate}
\item One can evaluate and compose continuous maps and integrate
continuous functions on a compact interval or the circle.
\item On a nonempty compact set given by a Hausdorff name one can
compute a modulus of uniform continuity of a given continuous map,
its compact image and, for a real-valued function, its extrema.
\item For an injective map in (2) one can compute the inverse on its image.
\end{enumerate}
\end{prop}
\begin{proof}
See \cite[Theorem~2.12 and Proposition~2.13]{Binder_Rojas_Yampolsky_2014}
and \cite[Chapters~5--6]{Weihrauch2000}.
\end{proof}

A compact family $K$ is \emph{effectively compact}
if one can semidecide whether finitely many rational open balls cover
it. In the space of circle maps we use dyadic polygonal centres.
An \emph{effectively open} set is a computably enumerable union of
such balls. Its complement is \emph{effectively closed}.
An effectively closed subset of $K$ is effectively compact, since
we can add the balls enumerated in its complement to a proposed
cover and search for a finite subcover of $K$. In particular, a point
uniquely specified in $K$ by effectively closed conditions is computable.
At each accuracy search for a single ball covering the resulting
singleton \cite[Proposition~2.11]{Binder_Rojas_Yampolsky_2014}.

\subsection{Moduli}\label{sec:moduli}
Let $d$ be normalized arclength distance on $S^1$. A modulus for
$g:S^1\to S^1$ is an increasing function $m$ tending to zero at
zero with $d(g(x),g(y))\le m(t)$ for $d(x,y)\le t$ and all sufficiently
small $t>0$. We use the analogous convention in other metrics.
A positive rational radius of validity is part of the modulus and of its name.
Equivalently one may give input scales for dyadic output errors.
One passes from a modulus to such scales by strict search. Conversely,
choose dyadics $\nu_j>0$ with $\nu_{j+1}<\nu_j/2$ so that input
distances less than $2\nu_j$ give output distances less than $2^{-j-2}$.
Interpolate $m(\nu_j)=2^{-j}$ linearly. For $\nu_{j+1}\le t\le\nu_j$
we have $m(t)\ge 2^{-j-1}$. To compute $m(t)$ for $0<t<\nu_1$,
find $\nu_j<t$ and use the finite interpolation on $[\nu_j,\nu_1]$.
This applies also to the moduli of local connectivity.

For circle homeomorphisms we put
$$
 d_{\mathrm w}(h,k)=
 \max\{\|h-k\|_\infty,\|h^{-1}-k^{-1}\|_\infty\},
$$
using Euclidean distance on $S^1$.

\begin{lem}\label{s2:comp-modulus}
Existence of a computable modulus for a circle map is invariant
under changes of disk coordinates, even noncomputable ones.
\end{lem}
\begin{proof}
If $m$ is a computable modulus, we can use $L m(Lt)$ on a smaller
interval, where $L$ is an integer bounding the bi-Lipschitz
constants of the two changes of coordinates.
\end{proof}

For a general boundary we replace the subarc in the definition of
a modulus of local connectivity by a connected subset of the boundary.
Let $(W,w)$ be a pointed simply connected domain. For a crosscut
$\gamma$ of $W$ missing $w$ write $N_\gamma$ for the component of
$W\setminus\gamma$ which does not contain $w$. A \emph{Carath\'eodory
modulus} $\eta(r)$ bounds $\diam N_\gamma$ whenever $\diam\gamma<r$
\cite[Definitions~3.2 and 3.3]{Binder_Rojas_Yampolsky_2014}.
Both functions are strictly increasing and tend to zero
with $r$. For a computable compact Jordan boundary and pole we will
show that either computable modulus is equivalent to a computable
homeomorphic parametrization.

\begin{prop}
\label{lc-to-carat-geom}
Let $(W,w)$ be a bounded simply connected pointed domain whose boundary is
locally connected, and let $m$ be a modulus of local connectivity for
$\partial W$. Then $\eta(r)=r+m(r)$ is a Carath\'eodory modulus on $(0,a)$
whenever
\begin{equation}
\label{jm:threshold}
a+m(a)<\dist(w,\partial W).
\end{equation}
If $m$ is computable, so is $\eta$. A suitable dyadic $a$ can be computed
from $m$ and any rational $0<\rho\le\dist(w,\partial W)$.
\end{prop}

\begin{proof}
For a crosscut $\gamma$ with $\diam\gamma<r<a$ and distinct endpoints,
\cite[Proposition~3.8]{Binder_Rojas_Yampolsky_2014} gives a boundary path
joining them of diameter at most $m(r)$. Choose an arc $\ell$ in its
image. The Jordan curve $J=\ov\gamma\cup\ell$ has diameter less than
$r+m(r)$, as does its bounded side. The choice of $a$ places $w$ in the unbounded component of $\CC\setminus J$.
Each component of $W\setminus\gamma$ lies on one side of $J$, since
$\ell\subset\partial W$. Both sides meet $W$ near any interior point
of $\gamma$, so the component $N_\gamma$ that misses $w$ lies on the
bounded side. If the endpoints coincide, use $J=\ov\gamma$ instead.

Search for a dyadic $a$ with $a+m(a)<\rho$.
\end{proof}

Without a supplied $\rho$, a sufficiently small dyadic $a$ can still be
fixed as a constant. Thus a computable local-connectivity modulus gives
a computable Carath\'eodory modulus even when the domain is not computable.
The converse fails for general locally connected boundaries
\cite[Theorem~4.6]{Binder_Rojas_Yampolsky_2014}.

\subsection{The equivalence for Jordan domains}

\begin{prop}
\label{inj-to-lc}
Let $\Gamma\subset\CC$ be compact and let $g:S^1\to\Gamma$ be a computable map
which is a homeomorphism onto $\Gamma$. Then one can compute a modulus of local
connectivity $m(r)$ for $\Gamma$.
\end{prop}

\begin{proof}
By \propref{ca:operations} we can compute moduli $\omega,\nu$ for
$g,g^{-1}$, respectively. Take $m(r)=r+\omega(\nu(r))$ for sufficiently
small $r$. Indeed, if $|x-y|<r$, the shorter circle arc between
$g^{-1}(x)$ and $g^{-1}(y)$ has normalized length at most $\nu(r)$.
Its image has diameter at most $\omega(\nu(r))$.
\end{proof}

\begin{thm}
\label{jordan-equiv}
Let $(W,w)$ be a bounded pointed Jordan domain.
Suppose $w$ is computable and $\partial W$ is computable. Let
$f:\DD\to W$ be the Riemann map normalized by $f(0)=w$ and $f'(0)>0$.
Then the following conditions are equivalent.
\begin{enumerate}
\item There exists a computable Carath\'eodory modulus $\eta(r)$ with
$\eta(r)\searrow 0$ as $r\searrow0$.
\item There exists a computable modulus of local connectivity $m(r)$ for
$\partial W$.
\item The boundary extension $\ov f:\ov\DD\to\ov W$ is computable.
\item There exists a computable map $g:S^1\to\partial W$ which is a
homeomorphism.
\end{enumerate}
In particular, given names of $\partial W$, $w$ and a modulus $m$
as in (2), one computes a parametrization as in (4) uniformly.
\end{thm}

\begin{proof}
For $(2)\Rightarrow(1)$ we compute a rational
$0<\rho<\dist(w,\partial W)$ from the pole and the compact boundary
and apply \propref{lc-to-carat-geom}.
For $(4)\Rightarrow(2)$ use \propref{inj-to-lc}. The compact boundary and
the pole compute the open Riemann map by
\cite[Theorem~2.10 and the remark after Theorem 4.3]{Binder_Rojas_Yampolsky_2014}.
The effective boundary-extension theorem
\cite[Theorem~4.4 and Remark~4.5]{Binder_Rojas_Yampolsky_2014}
gives $(1)\Leftrightarrow(3)$ uniformly. Finally, the boundary extension is a
homeomorphism by the classical Carath\'eodory theorem for Jordan domains,
so its restriction to $S^1$ gives $(3)\Rightarrow(4)$.
\end{proof}

\subsection{Computability of the conformal welding}
\label{ssec:welding}

\begin{thm}
\label{welding-comp}
Let $\Gamma\subset\CC$ be a Jordan curve and let $\gamma:S^1\to\Gamma$ be a
homeomorphism which is computable in the uniform norm. Let $W_+$ be the bounded
and $W_-$ the unbounded connected component of $\riem\setminus\Gamma$. Then one
can compute a point $w_+\in W_+$. For the conformal maps
$$
f_+:\DD\to W_+,\quad f_+(0)=w_+,\ f_+'(0)>0,
\qquad
f_-:\DD\to W_-,\quad f_-(0)=\infty,
$$
normalized by any computable choice of the remaining rotation, write
$g_\pm=\ov{f_\pm}|_{S^1}$. Then the \emph{welding}
$$
h=g_+^{-1}\circ g_-:S^1\to S^1
$$
is a computable homeomorphism.
\end{thm}

\begin{proof}
The parametrization computes $\Gamma$. Search for a dyadic point $w_+$
at positive distance from it with nonzero winding number, certified by
distance bounds and polygonal approximations. The bounded component
contains such a point.

Proposition~\ref{inj-to-lc} supplies a computable local-connectivity
modulus. Theorem~\ref{jordan-equiv} therefore computes the boundary
homeomorphism $g_+=\ov{f_+}|_{S^1}$. For the other side use the
computable inversion $\iota(z)=1/(z-w_+)$. The curve
$\iota\circ\gamma$ computably parametrizes the boundary of the bounded
Jordan domain $\iota(W_-)$ containing $0$. The same theorem, followed
by $\iota^{-1}$, computes $g_-=\ov{f_-}|_{S^1}$ with the prescribed
computable rotation. Finally apply \propref{ca:operations} to $g_+^{-1}\circ g_-$.
\end{proof}

\begin{rem}\label{inv:free-interior}
The compact curve and the poles determine the open complementary
domains effectively. Given also the phases, one can compute
both Riemann maps and their inverses on the open domains
\cite[Theorem~2.10 and the remark after Theorem~4.3]{Binder_Rojas_Yampolsky_2014}.
For the exterior component use the inversion in the preceding proof.
\end{rem}

\begin{rem}\label{jm:dependence}
The proof of \thmref{welding-comp} is uniform in the homeomorphic
parametrization, the poles and the phases. Thus the boundary maps
and the welding in both directions depend continuously on these data
(\secref{sec:computability}). The same holds if we prescribe a
boundary mark in place of the phases. Indeed, the inverse boundary
maps at the mark determine the two rotations.
\end{rem}

\begin{cor}[A computable compact curve with one effective boundary modulus]
\label{jm:holder-compact}
Let $\Gamma$ be a computable compact Jordan curve. If either boundary
Riemann map admits a computable modulus of continuity, then $\Gamma$
admits a computable homeomorphic parametrization and has computable
weldings at computable choices of poles and phases. In particular this
holds when either boundary map is H\"older of positive order.
\end{cor}
\begin{proof}
Let $W$ be the indicated side. Take $T=\operatorname{id}$ for $W_+$
and $T(z)=1/(z-q)$ for $W_-$, where $q\in W_+$ is a fixed rational
point. In either case $T(W)$ is bounded. Choose a computable pole in
$W$. The corresponding Riemann map $f:\DD\to T(W)$, with positive
derivative at zero, is computable on $\DD$ by
\cite[Theorem~2.10 and the remark after Theorem 4.3]{Binder_Rojas_Yampolsky_2014}.
The chart on $\Gamma$ and the change of disk normalization are
Lipschitz. Fixing integer bounds on their Lipschitz constants gives
a computable modulus $\omega$ for $u=f|_{S^1}$ in the Euclidean
metric. The Poisson formula gives, for $1/2\le r<1$,
\begin{equation}\label{jm:poisson}
 \sup_{\zeta\in S^1}|f(r\zeta)-u(\zeta)|
 \le \omega(\delta)+4\diam u(S^1)(1-r)/\delta^2 .
\end{equation}
Indeed, the Poisson kernel is at most $4(1-r)/\delta^2$
on $|\xi-\zeta|\ge\delta$. The compact boundary gives a bound
for the diameter.
Choose $\delta$ effectively and then a rational $r<1$ to make this
smaller than any requested tolerance. The computable maps
$\zeta\mapsto f(r\zeta)$ therefore converge effectively and uniformly
to $u$, so $T^{-1}\circ u$ is a computable homeomorphic
parametrization of $\Gamma$. Apply \thmref{welding-comp}.
For the H\"older case see \secref{sec:computability}.

For uniformity in this argument, supply the side, a pole and a
modulus in that normalization. On the exterior side also supply
$q\in W_+$. The distance from $q$ to $\Gamma$ then gives an effective
Lipschitz bound for $T$ on $\Gamma$.
\end{proof}

\begin{rem}
\label{why-not-main4}
The example in \cite[Theorem~4.6]{Binder_Rojas_Yampolsky_2014} has a
computable Carath\'eodory modulus and no computable local-connectivity
modulus. Its slits identify two prime-end banks, so the boundary map
is not injective and $(3)\Rightarrow(4)$ in \thmref{jordan-equiv}
fails. Section~\ref{sec:statement2} retains a Jordan boundary by hiding
thin hooks against a circle.
\end{rem}

\subsection{A common-boundary criterion}

The following criterion identifies the boundary limits in the positive
constructions.

\begin{samepage}
\begin{lem}[Common boundary of two conformal images]
\label{jordan:common-boundary}
Let $F:\DD\to\riem$ be a conformal embedding with a continuous
extension to $\ov\DD$. Then $F(S^1)=\partial F(\DD)$.
Suppose also that $G:\DD\to\riem$ is a conformal embedding with a
continuous extension, the open images of $F,G$ are disjoint, and
$$
 F(S^1)=G(S^1)=E\subset\CC.
$$
Then $E$ is a Jordan curve, the two open images are its complementary
components, and both boundary extensions are homeomorphisms.
\end{lem}
\end{samepage}
\begin{proof}
If $F(x)\in F(\DD)$ for $x\in S^1$, the interior inverse applied to
$F(rx)\to F(x)$ would give an interior limit for $rx\to x$.
This proves $F(S^1)\subset\partial F(\DD)$. Conversely, a sequence whose
images tend to a boundary point has a subsequence converging in
$\ov\DD$. Its limit lies on $S^1$ and has that boundary value.

Suppose that $F(x)=F(y)=p$ for distinct $x,y\in S^1$.
The images of the two radii to $x$ and $y$ form a Jordan curve $J$,
since $F$ is injective in $\DD$ and $p\notin F(\DD)$. The two sectors
between the radii map to opposite sides of $J$, as is seen near
$F(0)$. Now $G(\DD)$ lies on one side of $J$, so its boundary $E$
is contained in the closure of that side. The open arc of $S^1$
bounding the other sector must therefore map under $F$ into
$E\cap J=\{p\}$. Schwarz reflection across this arc and the identity
theorem give a contradiction. Thus $F|_{S^1}$ is injective and $E$
is a Jordan curve. Each open image is a complementary component,
since its boundary is $E$. The images are disjoint, and
Carath\'eodory's theorem gives both homeomorphic extensions.
\end{proof}


\subsection{Douglas energy and finite distortion}
\label{en:preliminaries}
By Douglas' formula, for a continuous function $\varphi:S^1\to\CC$,
\begin{equation}\label{en:douglas}
 \cD(\varphi)=\frac1{2\pi}\iint_{S^1\times S^1}
 \frac{|\varphi(\zeta)-\varphi(\xi)|^2}{|\zeta-\xi|^2}
 \,|d\zeta|\,|d\xi|.
\end{equation}
If we replace $|\zeta-\xi|$ in the denominator by
$\max\{|\zeta-\xi|,1/j\}$, $j\ge1$, the resulting integrals are
computable uniformly from $\varphi$ and $j$ and increase to
$\cD(\varphi)$. Thus $\cD(\varphi)$ is lower semicomputable
uniformly from $\varphi$.

Changing disk coordinates composes the welding with disk
automorphisms and preserves finiteness of both Douglas energies.
Finiteness of $\cD(h)$ is the $H^{1/2}$ condition on $h$ itself.
The Weil--Petersson condition requires absolute continuity and
$\log|h'|\in H^{1/2}(S^1)$ \cite[Theorem~2.6]{VW2020}.

For a homeomorphism $F$ of finite distortion we will also use the
\emph{symmetric distortion}
$\mathcal K_F=|DF|_{\mathrm{HS}}^2/(2J_F)$, with value $1$ where
$DF=0$. Here $|DF|_{\mathrm{HS}}$ is the Hilbert--Schmidt norm.
Thus $\mathcal K_F\le K_F\le 2\mathcal K_F$.

We use $c(z)=\overline z$ on the circle, so $k=h\circ c$ is orientation
preserving. The inverse-energy criterion
of \cite[proof of Theorem~11.4]{AIMO}, in the finite-distortion form of
\cite[Theorem~2.1 and Section~3]{HKO}, gives
$\cD(h^{-1})<\infty$ if and only if $k$ extends to a homeomorphism of
$\ov\DD$ with integrable distortion in $\DD$. For $\cD(h)$ use $k^{-1}$.

More precisely, suppose $H:\ov\DD\to\ov\DD$ is a homeomorphism of
integrable distortion in $\DD$ and put $\varphi=H|_{S^1}$, $q=H^{-1}$.
By \cite[Theorem~2.1 and Section~2.2]{HKO}, $q\in W^{1,2}(\DD)$,
$q$ has the Lusin $N$ property and $Dq=0$ almost everywhere on
$\{J_q=0\}$. Differentiating the inverse where $J_q>0$ gives
$\|Dq\|_{\rm op}^2=(K_H\circ q)J_q$ almost everywhere. By the
Dirichlet principle and the inverse identity in \cite[Theorem~2.1]{HKO},
\begin{equation}\label{en:distortion-bound}
 \cD(\varphi^{-1})\le\int_\DD|Dq|_{\rm HS}^2\,dA
 =2\int_\DD\mathcal K_H\,dA\le2\int_\DD K_H\,dA.
\end{equation}

We need the following extension of the inverse exterior coordinate,
both for reconstruction from a welding and for recovery from a compact
curve. Write $\DD^*=\{z:|z|>1\}\cup\{\infty\}$ and let $f:\DD\to W_+$,
$g:\DD^*\to W_-$ be conformal maps with $g(\infty)=\infty$ and
$g=f\circ k$ on $S^1$. We write $|DF|$ for the Hilbert--Schmidt norm.
The square of the mean norm in \cite[(3)]{HKO} is $\tfrac12|DF|^2$.

\begin{lem}\label{en:lem:inverse-extension}
If $\cD(k^{-1})<\infty$, the map
$$
 G(w)=
 \begin{cases}
 P[k^{-1}]\circ f^{-1}(w),& w\in W_+,\\
 g^{-1}(w),& w\in\ov{W_-}
 \end{cases}
$$
is a homeomorphism of the sphere. On the bounded domain $V$
enclosed by $g(2S^1)$,
\begin{equation}\label{en:inverse-energy}
 G\in W^{1,2}(V),\qquad
 \int_V|DG|^2\,dA=\cD(k^{-1})+6\pi,\qquad
 DG=0\ \text{a.e. on }\Gamma.
\end{equation}
\end{lem}

\begin{proof}
The harmonic extension $q=P[k^{-1}]$ is a diffeomorphism of $\DD$
onto itself by the Rad\'o--Kneser--Choquet theorem
\cite[Section~3]{HKO}, and a
homeomorphism of the closed disks. Define
$$
 F(z)=
 \begin{cases}
 f\circ q^{-1}(z),& |z|\le1,\\
 g(z),& |z|\ge1.
 \end{cases}
$$
Since $f\circ k=g$ on $S^1$, the two definitions agree there
and $F=G^{-1}$ is a plane homeomorphism, smooth off $S^1$. Conformal invariance of distortion
and change of variables under the disk diffeomorphism $q$ give
$$
 \int_\DD\mathcal K_F\,dA
 =\int_\DD\mathcal K_{q^{-1}}\,dA
 =\frac12\int_\DD|Dq|^2\,dA
 =\frac12\cD(k^{-1}).
$$
Also $\int_\DD J_F\,dA=\area(W_+)<\infty$. Cauchy--Schwarz
therefore gives
$$
 \int_\DD|DF|\,dA
 \le
 \left(2\int_\DD\mathcal K_F\,dA\right)^{1/2}
 \area(W_+)^{1/2}<\infty.
$$
On $1<|z|<2$, the map $F=g$ has finite Dirichlet integral, since
its image is bounded. The two Sobolev maps have matching continuous
traces on the smooth source circle. Gluing gives
$F\in W^{1,1}(B(0,2))$ with integrable Jacobian and
$K_F\le2\mathcal K_F\in L^1(B(0,2))$. The inverse identity of Hencl, Koskela and Onninen
\cite[Theorem~2.1]{HKO} gives $G\in W^{1,2}_{\mathrm{loc}}(V)$ and
$$
 \frac12\int_V |DG|^2\,dA
 =\int_{B(0,2)}\mathcal K_F\,dA
 =\frac12\cD(k^{-1})+3\pi.
$$
As $G$ is bounded on $V$, we have $G\in W^{1,2}(V)$. By conformal
invariance the two open pieces already contribute $\cD(k^{-1})$
and $6\pi$ to the integral. This proves the last assertion, without
any assumption on the area of $\Gamma$.
\end{proof}


\section{A computable compact curve without a computable welding}
\label{sec:statement2}

A computable Jordan parametrization gives a computable welding by
\thmref{welding-comp}. We construct a computable compact rectifiable
Jordan curve for which neither direction of the welding admits a computable
modulus of continuity.

We use the same observation in all three examples. Fix a computable
enumeration of a noncomputable set $B\subset\NN_{\ge1}$. For $n\in B$
let $k(n)$ be the stage at which $n$ first appears. Suppose we could
compute, for every $n$, a stage $N(n)$ such that $k(n)\le N(n)$ whenever
$n\in B$. Running the enumeration through stage $N(n)$ would then
decide membership in $B$.
Here a modulus of continuity of the welding or its inverse would give
such a bound. In \secref{sec:inverse} a modulus of local connectivity
will play the same role.

\subsection{The construction}
When $n$ appears in the enumeration of $B$, we attach a thin hook
to the unit circle. If this happens at stage $k$, the whole hook
lies within distance $2^{-k}$ of the circle. For fixed $n$ we can
choose an arc under the hook independently of $k$. Its harmonic
measure as seen from $0$ is bounded below by a positive constant
depending only on $n$, whereas its harmonic measure as seen from
$\infty$ tends to zero with the thickness of the hook.

\begin{defn}
\label{hook}
For $n\ge 1$ set
$$
\theta_n=2\pi(1-2^{-n}),\qquad L_n=2\pi\,2^{-n-2},
$$
so that the angular intervals $[\theta_n,\theta_n+L_n]$ are pairwise disjoint
and increase to $2\pi$. For $0<\delta\le 2^{-n}$ define the \emph{hook}
$U_n(\delta)\subset\CC\setminus\ov\DD$ as the interior of the union of
\begin{align*}
\text{the \emph{shaft}}\quad &\{re^{i\theta}:\ \theta_n\le\theta\le\theta_n+L_n,\
   1+\tfrac\delta2\le r\le 1+\delta\},\\
\text{the \emph{mouth}}\quad &\{re^{i\theta}:\ \theta_n\le\theta\le\theta_n+\tfrac\delta4,\
   1\le r\le 1+\tfrac\delta2\},
\end{align*}
and let $\iota_n(\delta)=\{e^{i\theta}:\theta_n<\theta<\theta_n+\frac\delta4\}$
be the open arc along which the mouth meets the unit circle. Finally set
$$
A_n=\{e^{i\theta}:\ \theta_n+\tfrac{L_n}4\le\theta\le\theta_n+\tfrac{L_n}2\},
\qquad a_n=|A_n|=\tfrac{L_n}4=\pi 2^{-n-3}.
$$
The arc $A_n$ is independent of $\delta$. Since
$\frac\delta4\le 2^{-n-2}<\frac{L_n}4$, it lies underneath the shaft
and misses $\ov{\iota_n(\delta)}$.
\end{defn}

\begin{defn}
\label{gamma-B}
For $n\in B$ put $\delta_n=\min\{2^{-k(n)},2^{-n}\}$ and
$U_n=U_n(\delta_n)$, $\iota_n=\iota_n(\delta_n)$. Define
$$
W_+=\DD\ \cup\bigcup_{n\in B}\bigl(\iota_n\cup U_n\bigr),\qquad
  \Gamma_B=\partial W_+,\qquad
  W_-=\riem\setminus\ov{W_+}.
$$
\end{defn}

The region
\begin{equation}
\label{s2:fjord}
F_n=\{re^{i\theta}:\ \theta_n+\tfrac{\delta_n}4<\theta<\theta_n+L_n,\
  1<r<1+\tfrac{\delta_n}2\}\subset W_-
\end{equation}
is a fjord between the shaft and the circle. Its floor contains $A_n$.
The only opening into $W_-$ is the crosscut
$$
 C_n=\{(1+s)\xi_n:0<s<\delta_n/2\},\qquad
 \xi_n=e^{i(\theta_n+L_n)}.
$$

\begin{figure}[ht]
\centering
\begin{tikzpicture}[scale=0.62]
  \fill[gray!10] (0,0) circle (3);
  \draw[thick] (0,0) circle (3);
  \foreach \ta/\tb/\dd/\tm in
     {180/225/0.62/186, 270/292.5/0.40/273,
      315/326.25/0.26/316.5, 337.5/343.125/0.16/338.2}{
    \pgfmathsetmacro{\rin}{3+\dd/2}
    \pgfmathsetmacro{\rout}{3+\dd}
    \fill[gray!10] (\ta:3) -- (\ta:\rout)
       arc[start angle=\ta, end angle=\tb, radius=\rout]
       -- (\tb:\rin) arc[start angle=\tb, end angle=\tm, radius=\rin]
       -- (\tm:3) arc[start angle=\tm, end angle=\ta, radius=3] -- cycle;
    \draw[gray!10, line width=1.6pt]
       (\ta:3) arc[start angle=\ta, end angle=\tm, radius=3];
    \draw[thick] (\tm:3) -- (\tm:\rin)
       arc[start angle=\tm, end angle=\tb, radius=\rin]
       -- (\tb:\rout) arc[start angle=\tb, end angle=\ta, radius=\rout]
       -- (\ta:3);
  }
  \fill (3,0) circle (1.7pt) node[right=2pt] {$1$};
  \node at (0,0) {$W_+$};
  \node at (-2.7,2.5) {$W_-$};
  \node at (202:4.2) {$U_1$};
  \node at (281:4.0) {$U_2$};
  \node at (321:3.8) {$U_3$};
  \node at (-3.4,-3.2) {(a)};
\end{tikzpicture}
\qquad
\begin{tikzpicture}[scale=0.78, >=Latex]
  \def\wid{8}\def\mth{0.6}\def\hgt{1.05}
  \pgfmathsetmacro{\hgtt}{2*\hgt}
  \pgfmathsetmacro{\hlf}{\wid/2}
  \pgfmathsetmacro{\qtr}{\wid/4}
  \fill[gray!10] (-0.9,-1.3) rectangle (\wid+1.3,0);
  \fill[gray!10] (0,0) -- (0,\hgtt) -- (\wid,\hgtt) -- (\wid,\hgt) -- (\mth,\hgt) -- (\mth,0) -- cycle;
  \fill[blue!7] (\mth,0) rectangle (\wid,\hgt);
  \node at (\qtr-0.5,0.52) {$F_n$};
  \draw[thick] (-0.9,0) -- (0,0);
  \draw[thick] (\mth,0) -- (\wid+1.3,0);
  \draw[very thick, red] (\qtr,0) -- (\hlf,0);
  \node[red] at (\qtr+1.0,-0.42) {$A_n$};
  \node at (0.3,-0.42) {$\iota_n$};
  \draw[thick] (0,0) -- (0,\hgtt) -- (\wid,\hgtt) -- (\wid,\hgt) -- (\mth,\hgt) -- (\mth,0);
  \node at (\hlf,\hgt+0.52) {$U_n$};
  \node at (1.5,-0.98) {$W_+$};
  \node at (1.6,\hgtt+0.75) {$W_-$};
  \draw[thick,dashed] (\wid,0) -- (\wid,\hgt);
  \node[below=2pt] at (\wid,0) {$C_n$};
  \draw[->, thick, blue!55!black]
     (\wid+1.05,2.95) .. controls (\wid+1.25,1.2) and (\wid+0.95,0.25) ..
     (\wid-0.15,0.52) -- (\qtr+0.75,0.52)
     .. controls (\qtr+0.45,0.45) .. (\qtr+0.55,0.08);
  \node[blue!55!black] at (\wid+1.05,3.3) {$\infty$};
  \draw[decorate, decoration={brace, amplitude=4pt}]
     (0,\hgtt+0.18) -- (\wid,\hgtt+0.18) node[midway, above=4pt] {$L_n$};
  \draw[decorate, decoration={brace, amplitude=4pt}]
     (-0.42,\hgt) -- (-0.42,0) node[midway, left=4pt] {$\tfrac{\delta_n}{2}$};
  \draw[decorate, decoration={brace, amplitude=4pt}]
     (-0.42,\hgtt) -- (-0.42,\hgt) node[midway, left=4pt] {$\tfrac{\delta_n}{2}$};
  \node at (-1.2,-1.3) {(b)};
\end{tikzpicture}
\caption{(a) The hooks of $\Gamma_B$ occupy disjoint angular sectors and
accumulate at $1$. Their radial extents are exaggerated.
(b) A hook in polar coordinates. The arc $A_n$ can be reached
radially from $0$. Every path in $W_-$ from $\infty$ to $A_n$
must cross the dashed segment $C_n$.}
\label{fig:hook}
\end{figure}
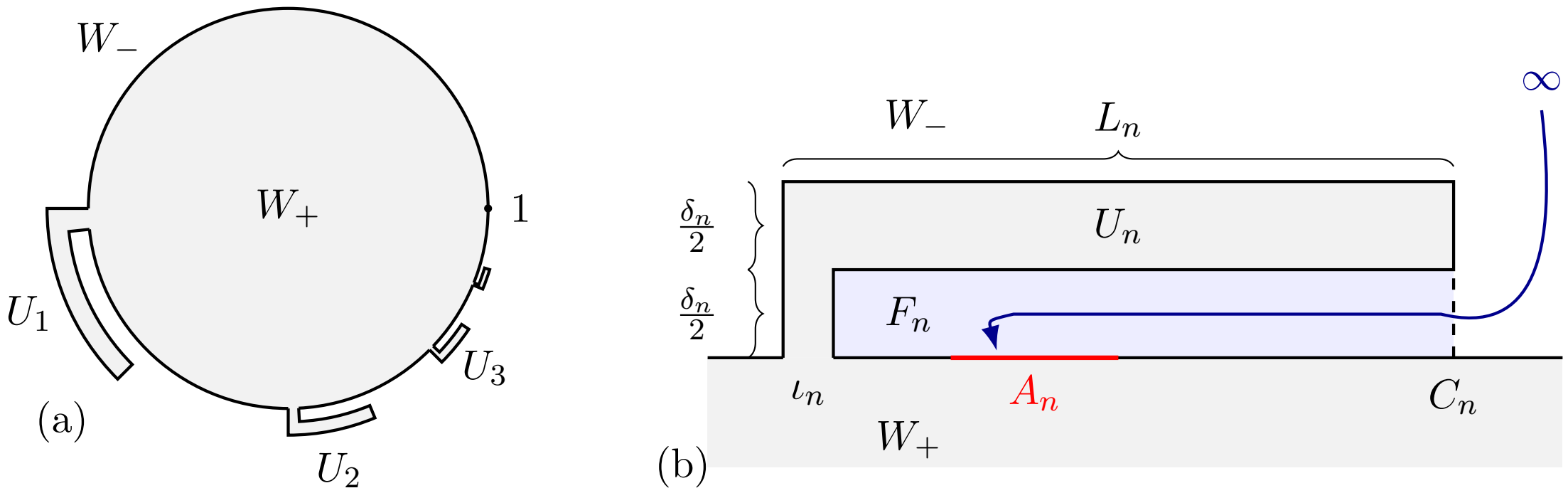

\begin{lem}
\label{s2:jordan}
$\Gamma_B$ is a Jordan curve with $\HH^1(\Gamma_B)<\infty$.
\end{lem}

\begin{proof}
Replace each mouth arc of $S^1$ by the simple detour around its hook,
parametrized on that interval. The disjoint sectors and
$\ov U_n\cap\ov\DD=\ov{\iota_n}$ give injectivity and continuity away
from $1$. Since
$\diam U_n\le L_n+2\cdot2^{-n}\to0$, it is continuous there as well.
Its image is $\partial W_+$, locally a finite detour away from $1$.

The detour consists of two circular arcs with total length at most
$3L_n$, since $1+\delta_n\le3/2$, and three radial segments with
total length $2\delta_n$. Therefore
$$
\HH^1(\Gamma_B)\le2\pi+
  \sum_{n\ge1}(3L_n+2\cdot2^{-n})<\infty.
$$
\end{proof}

\begin{cor}
\label{s2:unique}
$\Gamma_B$ is conformally removable. Consequently $\Gamma_B$ is determined by
its welding homeomorphism up to M\"obius equivalence.
\end{cor}

\begin{proof}
Finite length implies conformal removability by the classical
Besicovitch criterion \cite{Bes}, in the form
\cite[Corollary~5.2]{You}. Uniqueness up to M\"obius equivalence
then follows from \cite[Corollary~5.24]{You}.
\end{proof}

\begin{rem}
\label{s2:removability}
The summability of the $L_n$ gives rectifiability. The only role
of $L_n$ in the proof of noncomputability below is to give a computable
positive lower bound for the length of $A_n$. For rectifiable welding, see
\cite{BishopRect}.
\end{rem}

\begin{lem}
\label{s2:computable}
$\Gamma_B$ is computable as a compact subset of $\CC$.
\end{lem}

\begin{proof}
Let $B_S$ be the elements enumerated in the first $S$ steps and form
the finite computably parametrized curve
$$
\Gamma_S=\partial\Bigl(\DD\cup
  \bigcup_{n\in B_S,\ n\le S}(\iota_n\cup U_n)\Bigr).
$$
Every omitted hook has $\delta_n\le2^{-S}$. Its boundary points
project radially to the corresponding circle arc of $\Gamma_S$
within distance $\delta_n$. Conversely, the only points of that
circle arc removed from $\Gamma_B$ lie in the mouth. They are within
arclength $\delta_n/4$ of a retained mouth endpoint. The sectors are
disjoint, so these comparisons give
$\dist_H(\Gamma_S,\Gamma_B)\le2^{-S}$ with all hooks present.
On input $K$, take $S=K+2$ and approximate the finite curve
$\Gamma_S$ by a finite union of dyadic balls with Hausdorff error
less than $2^{-K-2}$. The total error is less than $2^{-K}$.
\end{proof}

\subsection{Harmonic measure on the two sides}

Since $0\in W_+$ and $\infty\in W_-$, choose the maps $f_\pm$ so that
$$
 f_+(0)=0,\qquad f_+'(0)>0,\qquad
 f_-(0)=\infty,\qquad \lim_{z\to0}zf_-(z)>0.
$$
Write $\omega_+=\omega(0,\cdot,W_+)$ and
$\omega_-=\omega(\infty,\cdot,W_-)$. Thus $\omega_\pm$ is the
image of normalized arclength under $f_\pm|_{S^1}$.

\begin{lem}[The floor and the roof of a hook]
\label{s2:inner}
Let $b_n=a_n\,2^{-\pi/a_n}/\pi^2$ for $n\ge1$. For $n\in B$ put
$$
 R_n=(1+\delta_n)A_n,\qquad
 \eps_n=\frac{\log 3}{\log(6/\delta_n)}.
$$
Then
$$
 \omega_+(A_n),\ \omega_-(R_n)\ge b_n,\qquad
 \omega_-(A_n),\ \omega_+(R_n)\le\eps_n .
$$
\end{lem}

\begin{proof}
A Brownian path from $0$ first leaving $\DD$ on $A_n$ also leaves
$W_+$ there. Hence $\omega_+(A_n)\ge a_n/(2\pi)$
\cite[Section~5.2]{Binder_Rojas_Yampolsky_2014}.
From $\infty$ first hit $|z|=2$ and then stay in the sector above
$A_n$ until hitting $R_n$. The first hit is uniform. In logarithmic
coordinates the sector is $0<t<a_n$, $y=\log(|z|/(1+\delta_n))>0$.
By the maximum principle the probability of hitting the base before
the sides is at least $e^{-\pi y/a_n}\sin(\pi t/a_n)$. Since the
starting height is at most $\log 2$, we get
$$
 \omega_-(R_n)\ge
 \frac1{2\pi}\int_0^{a_n}2^{-\pi/a_n}\sin(\pi t/a_n)\,dt=b_n .
$$

To reach $R_n$ from $0$ one must cross $\iota_n$, and to reach
$A_n$ from $\infty$ one must cross $C_n$ (\figref{fig:hook}).
In the second case apply $z\mapsto1/z$. In either case the component
containing $0$ after the cut lies in $|z|<3/2$, and the cut is
within $\delta_n/2$ of an endpoint $\xi\in S^1$. The positive
harmonic function
$$
 \frac{\log(3/|z-\xi|)}{\log(6/\delta_n)}
$$
is at least one on the cut. Its value at $0$ gives both upper bounds.
\end{proof}

\subsection{Noncomputability of the welding}

\begin{thm}
\label{s2:main}
Let $B\subset\NN_{\ge1}$ be computably enumerable and noncomputable.
Then $\Gamma_B$ is a rectifiable Jordan curve computable as a compact
set. Let $h$ be its welding with poles $0,\infty$ and the phases
chosen above. Both $h$ and $h^{-1}$ have the Turing degree of $B$.
Every modulus of continuity of either map computes $B$.
\end{thm}

\begin{proof}
The geometric assertions are \lemref{s2:jordan} and \lemref{s2:computable}.
Given a modulus $m$ of $h$ or $h^{-1}$, find for each $n$ a stage
$S$ such that
$$
 t=\frac{\log 3}{\log(6\cdot 2^S)}<1/2,\qquad m(t)<b_n/2,
$$
with $t$ in the interval of validity of $m$. If $n$ enters $B$ at
stage $k(n)\ge S$, then $\eps_n\le t$. By \lemref{s2:inner} the
map in question takes an arc of normalized length at most $t$ onto
one of length at least $b_n$. Indeed, use $f_-^{-1}(A_n)$ for $h$
and $f_+^{-1}(R_n)$ for $h^{-1}$. The image contains two points at
distance $b_n/2$ in normalized arclength, a contradiction. Thus
running the enumeration through stage $S$ decides whether $n\in B$.
Either map computes such a modulus by \propref{ca:operations}.

Conversely, with oracle $B$ we can compute the parametrization in
\lemref{s2:jordan}. For $n\le N$ ask whether $n\in B$ and wait for
all positive answers to appear in the enumeration. Parametrize each
of these detours at constant speed on its mouth arc. Omitting the
remaining hooks gives uniform error at most
$\sup_{n>N}(L_n+2\cdot2^{-n})$. Now apply \thmref{welding-comp}
and \propref{ca:operations} relative to $B$.
\end{proof}

\begin{cor}
\label{s2:any-welding}
Neither a welding of $\Gamma_B$ nor its inverse admits a computable
modulus of continuity. Both Douglas energies of every welding of
$\Gamma_B$ are infinite.
\end{cor}

\begin{proof}
Every other welding has the form $\alpha^{-1}\circ h\circ\beta$,
where $\alpha,\beta\in\operatorname{Aut}(\DD)$. Fix integer
bi-Lipschitz bounds for $\alpha,\beta$ as in \lemref{s2:comp-modulus}.
By \thmref{s2:main} every modulus in either direction still computes
$B$. Thus $\Gamma_B$ has no computable welding and hence no computable
homeomorphic parametrization by \thmref{welding-comp}. The assertion
about the energies follows from \thmref{energy:main}.
\end{proof}

By \thmref{jordan-equiv}, $\Gamma_B$ has no computable modulus of
local connectivity or Carath\'eodory modulus on either side.
By \corref{jm:holder-compact} neither boundary Riemann map has a
computable modulus of continuity. In particular neither is H\"older
of positive order.

\section{Reconstruction from a welding}
\label{sec:reconstruction}

\subsection{A boundary modulus}

\begin{samepage}
\begin{prop}[Reconstruction with an effective modulus]
\label{rec:modulus}
Let $X\subseteq\NN$ be any oracle, and let $h$ be an $X$-computable
welding with a conformally removable Jordan realization. Suppose either
boundary Riemann map admits an $X$-computable modulus of continuity.
Then the realization normalized by
\begin{equation}
\label{rec:normalization}
 f_+(0)=0,\qquad f_+'(0)=1,\qquad f_-(0)=\infty
\end{equation}
has $X$-computable boundary Riemann maps. Their names are computed
uniformly from $h$ and a continuity modulus for one of the normalized
boundary maps, even if we do not know which map satisfies the bound.
\end{prop}
\end{samepage}

\begin{proof}
Work relative to $X$. A common M\"obius
transformation gives \eqref{rec:normalization} without changing $h$.
On the boundary this transformation is Lipschitz, so a fixed integer
bound on its Lipschitz constant suffices for the individual assertion.
For the uniform assertion let $m$ be the given modulus in the
normalized coordinates. Write $u=f_+|_{S^1}$ and $v=f_-|_{S^1}$.
Since $v=u\circ h$, a modulus for $u$ is
$$
 m_+(t)=\max\{m(t),m(\mu(t))\},
$$
where $\mu$ is a computable modulus for $h^{-1}$ in Euclidean distance
on $S^1$ (\propref{ca:operations}). We use the formula for
sufficiently small $t$.

\emph{A compact family.} Using $m_+$, choose $N$ so that each of $N$ equal
arcs of the circle has image under $u$ of diameter $<1$.
Chaining gives $\diam u(S^1)\le N$. Since $u$ has mean zero and
$u(S^1)=v(S^1)$, both maps are bounded by $B=N+1$.
Choose computable scales $2^{-n(k)}$ for errors $2^{-k}$ in $u$,
so $|x-y|\le2^{-n(k)}$ implies $|u(x)-u(y)|\le2^{-k}$.
The functions bounded by $B$ that obey these closed constraints form an effectively compact
family in the uniform norm. Indeed, record their values on the dyadic
angular points in $([-B,B]^2)^{\NN}$. This product is effectively
compact since a finite cover by basic open sets involves only finitely
many coordinates. The norm and modulus inequalities are effectively
closed there, since the distances between dyadic angular points are
algebraic and can be compared with dyadic scales. Sampling on a mesh whose arcs have diameter
$<2^{-n(l+2)}$ and rounding the values within $2^{-l-2}$ gives a
rational polygonal approximation with error $<2^{-l}$. This computes
the extension from compatible value sequences to continuous functions
in the uniform norm. Its image is therefore effectively compact.
The pairs $(U,V)$ with $U$ in this family and $V=U\circ h$
form an effectively compact family $K$.

\emph{Constraints.} For a circle function $U$ let
$\widehat U(k)=\frac1{2\pi}\int_0^{2\pi}U(e^{it})e^{-ikt}\,dt$, and impose
the effectively closed conditions
\begin{equation}
\label{rec:fourier}
\begin{aligned}
 \widehat U(k)&=0\quad(k<0),&
 \widehat U(0)&=0,& \widehat U(1)&=1,\\
 \widehat V(k)&=0\quad(k<-1).&&&
\end{aligned}
\end{equation}
The Cauchy formula computes a holomorphic extension $F$ of $U$ to
$\DD$ and a meromorphic extension $G$ of $V$ with at most a simple
pole at $0$. For rational $z,w\in\DD$ require
$$
 |F(w)-F(z)|\ge\frac18
 \left(\frac{1-|z|}{1+|z|}\right)^2|w-z|.
$$
For a normalized univalent $F$ this follows from the growth theorem
after moving $0$ to $z$, since
$|(w-z)/(1-\bar z w)|\ge|w-z|/2$ and
$(1-|z|^2)|F'(z)|\ge (1-|z|)^2/(1+|z|)^2$ by distortion.
Conversely, the inequalities imply univalence by density.
Thus the pairs satisfying all these conditions form
an effectively closed subset $S$ of $K$, which contains $(u,v)$.

It remains to show that $G$ has a pole at zero and is univalent.
Both assertions follow from $V=U\circ h$.

For $(U,V)\in S$ put $\Omega=F(\DD)$
and $E=U(S^1)=V(S^1)$. Then $E=\partial\Omega$ by
\lemref{jordan:common-boundary}. Let $P\in\{0,1\}$ be the number of poles
of $G$. For finite $a\notin E$, the argument principle and the
orientation-reversing matching give
\begin{equation}
\label{rec:winding}
 N_G(a)-P=\operatorname{wind}(V,a)
         =-\operatorname{wind}(U,a)=-\mathbf1_{\Omega}(a),
\end{equation}
where $N_G(a)$ counts preimages with multiplicity. Radial convergence
justifies the formula for continuous boundary loops. Taking $a\in\Omega$
gives $P=1$ and $N_G(a)=0$, so $G(\DD)$ misses $\Omega$ and, by the open
mapping theorem, $E$. For $a\notin\ov\Omega$ we get $N_G(a)=1$.
Hence $G$ maps $\DD$ conformally onto $\riem\setminus\ov\Omega$. By
\lemref{jordan:common-boundary}, $E$ is a Jordan curve and both boundary
extensions are homeomorphisms.

\emph{Uniqueness.} Put $Q=F\circ f_+^{-1}$ on $W_+$ and
$Q=G\circ f_-^{-1}$ on $W_-$. This is a homeomorphism of the sphere,
conformal off the actual curve. By removability $Q$ is M\"obius, and the
normalization makes it the identity. Hence $S=\{(u,v)\}$, so the singleton
search in \secref{sec:computability} computes both maps. The map $u$
parametrizes the curve.
\end{proof}

Suppose $h_n\to h$ uniformly, where $h$ is an orientation-reversing
circle homeomorphism, and the normalized boundary pairs $(u_n,v_n)$
realizing $h_n$ converge uniformly to $(u,v)$. Then $(u,v)$ realizes
$h$. Indeed, the matching condition, \eqref{rec:fourier} and the
univalence inequalities pass to the limit. The argument following
\eqref{rec:fourier} does not use removability. In particular, for
fixed $h$ the set of normalized realizing pairs is closed in
$C(S^1,\CC)^2$.

\begin{proof}[Proof of \thmref{rec:holder-main}(i)]
Part (b) is \propref{rec:modulus}. In (a) we have a computable
modulus by \secref{sec:computability}.
The Poisson formula extends the boundary estimate to the closed disk
with any smaller exponent in $(0,1)$. For the exterior side use a bounded
M\"obius chart. The corresponding domain is H\"older, and its boundary is
removable by \cite[Corollary~2]{JonesSmirnov2000}. Thus the proposition
applies uniformly when the normalized H\"older bounds are supplied.
\end{proof}

\begin{prop}[Stability under a common boundary modulus]
\label{rec:classical-stability}
Let $h_n$ be weldings of Jordan curves $\Gamma_n$, with realizing maps
$f_{\pm,n}$ normalized by \eqref{rec:normalization}. Suppose that
$h_n\to h$ uniformly, where $h$ has a conformally removable Jordan
realization $(\Gamma,f_+,f_-)$ with the same normalization. Assume that,
for each $n$, one of $f_{+,n}|_{S^1}$ and $f_{-,n}|_{S^1}$ satisfies
a Euclidean continuity modulus independent of $n$. Then
$f_{\pm,n}|_{S^1}$ converge uniformly to
$f_\pm|_{S^1}$. In particular,
$\Gamma_n\to\Gamma$ in Fr\'echet distance.
Only the limiting curve is assumed removable.
\end{prop}
\begin{proof}
Since $h_n^{\pm1}\to h^{\pm1}$ uniformly, matching gives
equicontinuity of both families of boundary maps. The diameter
and mean-value argument in the proof of \propref{rec:modulus}
gives a common bound. By Arzel\`a--Ascoli and the observation
following \propref{rec:modulus}, every subsequence has a further
subsequence converging to a normalized realization of $h$.
By removability this realization is unique. Both assertions follow.
\end{proof}

\begin{cor}[Equivalent descriptions with a boundary modulus]
\label{rec:holder-equivalence}
Let $\Gamma$ be a conformally removable Jordan curve with a computable
continuity modulus for at least one boundary Riemann map. The following conditions
are equivalent.
\begin{enumerate}
\item Some M\"obius representative is computable as a compact set.
\item Some M\"obius representative admits a computable homeomorphic
parametrization.
\item $\Gamma$ admits a computable welding.
\end{enumerate}
In particular, this equivalence holds for every Jordan curve with a
H\"older boundary Riemann map on either side.
\end{cor}
\begin{proof}
Existence of a computable modulus is preserved by M\"obius changes of
physical chart and disk automorphisms, using fixed integer Lipschitz
bounds. A representative in (1) may be made bounded by
a computable chart change. Then $(1)\Rightarrow(2)$ is
\corref{jm:holder-compact}. For $(2)\Rightarrow(3)$ apply
\thmref{welding-comp} and invert the welding if the chart interchanges
the sides. For $(3)\Rightarrow(2)$ apply \thmref{rec:holder-main}(i)
with $X=\varnothing$. Taking the compact image gives $(2)\Rightarrow(1)$.
\end{proof}

\begin{rem}[A computable modulus without a computable map]
\label{rec:modulus-alone}
Choose a noncomputable real $a\in(1,3/2)$ and put
$f(z)=az+z^2/10$. Its divided differences
$a+(z+w)/10$ are bounded away from zero on the disk of radius two,
and have modulus less than two on $\ov\DD$, so $f$ extends conformally
across $\ov\DD$ and has the computable continuity modulus $2t$.
For every M\"obius transformation $M$, its Schwarzian derivative satisfies
$$
 S(M\circ f)(0)=Sf(0)=-\frac{3}{50a^2}.
$$
If $M\circ f$ were computable as a sphere-valued map, a computable
target chart near its value at zero and effective differentiation
would compute this number, and hence $a$. The normalized map $f/a$
has the same Schwarzian obstruction and the same modulus bound.
No welding induced by this interior map is computable, by
Theorem~\ref{rec:holder-main}(i).
\end{rem}

An oracle is \emph{PA relative to $X$} if it computes a member of
every nonempty effectively closed subset of $\{0,1\}^{\NN}$ relative
to $X$.

\begin{prop}[Realizations obeying a computable modulus]
\label{deg:rec:basis}
Let $h$ be an $X$-computable welding. Fix a side and an $X$-computable
continuity modulus $m$. Suppose the family $\mathcal R$ of normalized
boundary pairs realizing $h$ and satisfying $m$ on this side is
nonempty. Then $\mathcal R$ is effectively closed in an effectively
compact family relative to $X$. Every oracle PA relative to $X$
computes a member of $\mathcal R$, and some member is computable
from an oracle $Y$ with $(X\oplus Y)'\equiv_T X'$.

Every isolated member is $X$-computable. In particular, $\mathcal R$
has an $X$-computable member if it is countable. If some realization
is conformally removable, $\mathcal R$ is a singleton.
\end{prop}

\begin{proof}
Retain the inequalities for $m$ on the prescribed side in the proof
of \propref{rec:modulus}. This gives $\mathcal R$ as an effectively
closed subset of $K$ relative to $X$.

Rescale the real and imaginary parts of $U$ at the dyadic points
from $[-B,B]$ to $[0,1]$. Interleave their binary expansions with
the characteristic sequence of $X$, allowing either expansion when
there is a choice.
By the construction of $K$ the codes for $\mathcal R$ form a nonempty
effectively closed set relative to $X$, and each code computes the
pair. The assertions about PA and low degrees now follow from the
definition and the relativized low basis theorem \cite[Corollary~8.4]{BrattkaDeBrechtPauly2012}.

For an isolated member take a rational closed ball containing no
other member and apply the singleton argument of \propref{rec:modulus}.
Every nonempty countable compact metric space has an isolated point.
Uniqueness under removability follows as in \propref{rec:modulus}.
\end{proof}

\subsection{An estimate in terms of the welding}

We use the two Dirichlet integrals in Hamilton's condition (D)
\cite[pp.~141--142]{Hamilton2002}. Our purpose is to bound the
diameter of a prescribed arc for \emph{every} realization and to
compute the bound from the welding and one energy.

Let $h$ be an orientation-reversing circle homeomorphism and put
$k=h\circ c$, $p=k^{-1}$. For now assume $\cD(p)<\infty$.
As in \lemref{en:lem:inverse-extension}, for any realization write
$$
 f:\DD\to W_+,\qquad g:\DD^*\to W_-,\qquad
 g=f\circ k\ \text{on }S^1,\qquad g(z)=z+O(1/z)
$$
after a common M\"obius change. Thus $f=g\circ p$ on $S^1$.
For a real Lipschitz function $a$ of compact support in $B(0,2)$ put
$$
 A_p(a)=\int_{\DD^*}|\nabla a|^2\,dA+\cD(a\circ p).
$$

\begin{lem}[Diameter of an arc]\label{deg:rec:annulus}
If $a=1$ on a nondegenerate proper closed arc $I\subset S^1$, then
\begin{equation}\label{rec:test-bound}
 \diam g(I)\le60\exp\{-2\pi/A_p(a)\}.
\end{equation}
\end{lem}

\begin{proof}
Let $V$ be the bounded side of $g(2S^1)$. By the area theorem,
writing $g(z)=z+\sum_{n\ge1}a_n z^{-n}$, we have
$$
 \sum n|a_n|^2\le1,\qquad
 |g(z)-z|\le\sqrt{\log(4/3)}\quad (|z|=2).
$$
In particular $V\subset B(0,5)$.

Take $G$ as in \lemref{en:lem:inverse-extension}. By
\eqref{en:inverse-energy}, $a\circ G\in W^{1,2}(V)$ and its gradient
vanishes almost everywhere on $\Gamma$, even if $\Gamma$ has positive
area. Extend it by zero outside $V$ and replace it on $W_+$ by
$P[a\circ p]\circ f^{-1}$. The difference $v$ belongs to $W^{1,2}(W_+)$
and is continuous up to the boundary with zero values there. The
functions $(v-\eps)_+-(-v-\eps)_+$ are compactly supported in $W_+$
and tend to $v$ in $W^{1,2}(W_+)$. Thus its extension by zero
belongs to $W^{1,2}(\CC)$. By conformal invariance the resulting continuous function $u$ has
energy $A_p(a)$. It equals one on $E=g(I)$ and vanishes outside $V$.

Take $x,y\in E$ with $|x-y|=d=\diam E$ and a conformal map
$\psi:\DD\to\riem\setminus E$ with $\psi(0)=\infty$.
Since $E$ is an arc, $\psi$ extends continuously to $S^1$.
The function $q=1/(\psi-x)$ vanishes at zero and omits $1/(y-x)$,
so $|q'(0)|\le4/d$ by the Koebe quarter theorem. If $\psi(\zeta)\in V$,
the growth theorem gives
$$
 \frac1{10}\le|q(\zeta)|\le\frac{4|\zeta|}{d(1-|\zeta|)^2},
 \qquad \frac1{|\zeta|}\le2+\frac{40}d-|\zeta|<\frac{60}d .
$$
Thus $u\circ\psi$ vanishes for $|\zeta|\le d/60$ and equals one on
$S^1$. Cauchy--Schwarz on almost every radius gives
$$
 \frac{2\pi}{\log(60/d)}
 \le\int_{\DD}|\nabla(u\circ\psi)|^2\,dA\le A_p(a).
$$
\end{proof}

Consider the following condition on $p$.
\begin{equation}\label{rec:small}
 \inf\{A_p(a):a=1\text{ in a neighbourhood of }\xi\}=0
 \qquad(\xi\in S^1).
\end{equation}
The infimum is over the Lipschitz functions specified above.

\begin{prop}\label{rec:cover}
If $\cD(p)<\infty$ and \eqref{rec:small} holds, then $h$ has a Jordan
realization. From $p$ and the value of $\cD(p)$ one computes a common
modulus of continuity of $g|_{S^1}$ for all realizations in the above
normalization.
\end{prop}
\begin{proof}
For a test $a$ with Lipschitz bound $B$, both
\begin{equation}\label{rec:two-integrals}
 \cD(a\circ p)\quad\text{and}\quad B^2\cD(p)-\cD(a\circ p)
\end{equation}
are integrals of nonnegative functions by Douglas' formula.
Hence both are lower semicontinuous in $p$ by Fatou's lemma.
If $p_j\to p$ uniformly and $\cD(p_j)\to\cD(p)<\infty$, their
sum converges, so each integral converges. In particular,
\begin{equation}\label{rec:test-limit}
 A_{p_j}(a)\longrightarrow A_p(a).
\end{equation}
Also, given $a,p$ and a rational $B$, both integrals are lower
semicomputable by integration off shrinking neighbourhoods of the
diagonal. Knowing their sum makes each computable.

\emph{Existence.} We can take $p_j$ to be smooth circle
diffeomorphisms. Write an increasing lift of $p$ as $t+v(t)$.
By comparison of angular and chordal increments on short arcs,
$v\in H^{1/2}(S^1)$. Let $v_r$ be its Poisson average at radius
$r<1$. Then $t+v_r(t)$ has strictly positive derivative, the Poisson
average of the positive measure $d(t+v(t))$. As $r\uparrow1$,
$v_r\to v$ uniformly and in $H^{1/2}$. The integrand in Douglas'
formula for $e^{i(t+v_r(t))}$ is bounded by that for
$2\cD(\operatorname{id})+2\cD(v_r)$. Applying Fatou's lemma to
the integrand and to the difference as above gives convergence of
the energies. Take any sequence $r_j\uparrow1$ and put
$p_j(e^{it})=e^{i(t+v_{r_j}(t))}$.

Weld $p_j^{-1}$ by the quasiconformal welding theorem, obtaining
$f_j,g_j$ in the normalization above. For each $\eps>0$,
\eqref{rec:small} gives finitely many closed arcs covering $S^1$ by
their interiors, with a test on each for which the right hand side of
\eqref{rec:test-bound} is $<\eps$. By \eqref{rec:test-limit} the same
tests work for all sufficiently large $j$. Thus $g_j|_{S^1}$ are
equicontinuous, and so are $f_j|_{S^1}=g_j\circ p_j$.
The area theorem gives uniform bounds as in \lemref{deg:rec:annulus}.

Pass to uniform limits on the circle along a subsequence. By the
maximum principle $f_j$ and $g_j(z)-z$ converge uniformly on the
respective closed disks. The coefficient of $z$ in the exterior map
is one, so neither limit map is constant by matching. Hurwitz's
theorem gives univalence. The open images remain disjoint, since
an interior preimage in each would persist under locally uniform
convergence. Now \lemref{jordan:common-boundary} gives the realization.

\emph{Computing the modulus.} Use continuous piecewise affine tests on
finite rational triangulations, with rational vertex values and support
in $B(0,2)$. Require the test to equal one on a rational open disk
of radius less than one meeting $S^1$. Such tests and disks can be enumerated.
For a rational Lipschitz bound take an upper bound for the largest
norm of a gradient on the triangles. The exterior integral is a
finite sum of squared gradient norms times the areas of the parts
of the triangles outside $\DD$. These areas are computable, for
instance by inscribed and circumscribed polygonal approximations to
the circle.

These tests suffice in \eqref{rec:small}. First mollify $a$, keeping
a smaller disk on which it is one. Interpolate the smooth function on
fine square grids divided into right triangles, rounding the vertex
values with error $o(\text{mesh})$ and preserving zeros and ones.
The approximations converge uniformly with bounded Lipschitz constants
and their gradients converge in $L^2$. For the trace term use dominated
convergence with a constant times the Douglas integrand of $p$.

Thus \eqref{rec:two-integrals} makes $A_p(a)$ computable for these
tests from $p$ and $\cD(p)$.
For each dyadic error search for a finite cover by these disks
with the right hand side of \eqref{rec:test-bound} strictly below the
error on the corresponding arcs. Shrink the radii by a common dyadic
amount so that the disks still cover $S^1$. This amount gives the
desired input scale.
\end{proof}

\subsection{Lehto divergence}
\label{deg:sec:welding}
Lehto's theorem \cite{Lehto1970}, in the form of
\cite[Theorem~2.1]{AJKS2011}, gives homeomorphic solutions of degenerate
Beltrami equations under an integral condition on the distortion.
We use the notation of the introduction.

For $K\ge1$ in $L^1_{\rm loc}(\CC)$, pointwise divergence on $S^1$ is
uniform. Indeed, for fixed $0<r<R$,
\begin{equation}\label{rec:uniform-divergence}
 |L_K(\xi,r,R)-L_K(\zeta,r,R)|
 \le\frac1{4\pi^2r^2}
 \int_{r<|w|<R}|K(\xi+w)-K(\zeta+w)|\,dA(w).
\end{equation}
Translation continuity gives continuity in the centre. Now use
compactness of $S^1$ and monotonicity in $r$.

For individual computability we may always take $R_0\le1$. If
$R_0>1$, fix an integer $C\ge\log R_0/(2\pi)$. Since $K\ge1$,
$\max\{0,\Lambda(r)-C\}$ is then a gauge with outer radius $1$.

\begin{proof}[Proof of \thmref{rec:holder-main}(ii)]
Let $H$ be the extension of $\varphi$ and $K=K_H$ in $\DD$,
$K=1$ elsewhere. First let $\varphi=k$. Then $\cD(p)<\infty$ by
\eqref{en:distortion-bound}. Applying the Dirichlet principle
to $a\circ H^{-1}$ and changing variables as in
\secref{en:preliminaries} gives
$$
 A_p(a)\le\int_{\CC}K|\nabla a|^2\,dA .
$$
One can first take smooth $a$ and then mollify a Lipschitz test, using
bounded gradients and dominated convergence on the right and lower
semicontinuity on the left.

Fix $\xi\in S^1$ and $0<r<R<1$. Put $L=L_K(\xi,r,R)>0$ and
$m(t)=\int_0^{2\pi}K(\xi+te^{i\theta})\,d\theta$. Use the radial test
$$
 a(w)=\frac1L\int_{|w-\xi|}^R\frac{dt}{t\,m(t)}
 \qquad(r<|w-\xi|<R),
$$
extended by one on the inner disk and by zero outside the outer disk.
It is Lipschitz since $m\ge2\pi$, and
$\int K|\nabla a|^2\,dA=1/L$. This proves \eqref{rec:small}.
Proposition~\ref{rec:cover} gives existence and, in (b), the exterior
modulus. In (a), \eqref{rec:test-bound} gives
\begin{equation}\label{rec:gauge-bound}
 \diam g(S^1\cap\ov{B(\xi,r)})\le60e^{-2\pi\Lambda(r)}
 \qquad(0<r<R_0)
\end{equation}
by letting $R\uparrow R_0$. Only the values of $\Lambda$ at dyadic
radii below the given lower bound for $R_0$ are needed. For error
$2^{-n}$ search in parallel for such an $r$ with
$60e^{-2\pi\Lambda(r)}<2^{-n}$. Any such $r$ is an input scale.

\emph{Normalization.} Write $g_+=f$, $g_-(z)=g(1/z)$ and denote the
boundary values by $U,V$. Let $\omega$ be the modulus just obtained
for $V$, and $\mu$ a common computable modulus for the identity,
$h$ and $h^{-1}$ in Euclidean distance on $S^1$, relative to the name
of $h$. Then $\omega\circ\mu$ works for both $U$ and $V$.

Put $b=g_+(0)$. Since $\widehat V(-1)=1$ and $b$ is the mean of $U$,
$$
 1\le\|V-b\|_\infty=\|U-b\|_\infty\le\diam U(S^1)\le10.
$$
By \eqref{jm:poisson}, for $1/2<s<1$,
$$
 \|g_+(s\,\cdot)-U\|_\infty
 \le \omega(\mu(\delta))+40(1-s)/\delta^2 .
$$
Choose a rational $\delta>0$ and then a rational $s$ so that the
right hand side is less than $1/2$. The growth theorem gives
$$
 \frac12\le\max_{|\zeta|=1}|g_+(s\zeta)-b|
 \le |g_+'(0)|\,\frac{s}{(1-s)^2}.
$$
Thus $d=(1-s)^2/(2s)$ is a common lower bound for $|g_+'(0)|$.
Postcomposition with $w\mapsto(w-b)/g_+'(0)$ gives
\eqref{rec:normalization} and the modulus $d^{-1}\omega\circ\mu$.

For $\varphi=k^{-1}$ apply the preceding argument to
$\tilde h=c\circ h^{-1}\circ c$, for which $\tilde h\circ c=k^{-1}$.
With $g_\pm,b$ now referring to this realization before normalization,
put $T(w)=1/\ov{(w-b)}$. Then
$$
 f_+=T\circ g_-\circ c,\qquad f_-=T\circ g_+\circ c
$$
realize $c\circ\tilde h^{-1}\circ c=h$, with $c$ denoting conjugation
on the disk. The residue of $g_-$ is one, so $f_+'(0)=1$.
By the Koebe quarter theorem, $\dist(b,g_+(S^1))\ge d/4$, and $T$ is
$16d^{-2}$-Lipschitz on this curve. This change of sides accounts
for every normalized pair, since it is reversible up to a common
M\"obius transformation and \eqref{rec:normalization} fixes that
transformation uniquely.

Consequently $16d^{-2}\omega\circ\mu$ works in both directions. In
case (a) all the bounds are independent of the direction.
Under removability apply \propref{rec:modulus}.
\end{proof}

The dependence on $h$ in the normalization is necessary.
For $H(z)=(z+a)/(1+az)$, $0<a<1$, the distortion is identically
one, but $g_+=H^{-1}$ and $g_+'(0)=1-a^2$. Without removability
\propref{deg:rec:basis} applies to the entire family of normalized
realizations.

\subsection{Curves with analytic arcs}

\begin{proof}[Proof of \thmref{rec:holder-main}(iii)]
Let $E$ be the set of points where $\Gamma$ is not locally a regular
analytic arc. Then $E$ is compact and $\HH^1(E)=0$. The complement
of $E$ in $\Gamma$ is covered by countably many compact analytic arcs.
Thus $\Gamma$ has $\sigma$-finite length and is removable
by \cite[Corollary~5.2]{You}.

Suppose first that $\cD(p)<\infty$. To prove \eqref{rec:small} at
$\xi\in S^1$, put $x=g(\xi)$ and choose $R$ with
$\ov{B(x,R)}\subset V$, where $V$ is as in \lemref{deg:rec:annulus}.
Choose a smooth $0\le\chi\le1$ compactly supported in
$(0,R)\setminus\{|y-x|:y\in E\}$ with $L=\int_0^R\chi(t)\,dt/t$
arbitrarily large. Indeed, $y\mapsto |y-x|$ is $1$-Lipschitz, so the excluded
radii form a compact null set. Their complement in $(0,R)$ has
infinite logarithmic measure. Put
$$
 u(z)=\frac1L\int_{|z-x|}^{\infty}\chi(t)\,\frac{dt}t ,
 \qquad \int_{\CC}|\nabla u|^2\,dA\le\frac{2\pi}L .
$$
This function is one near $x$ and locally constant near every point of
$E$. Thus $a=u\circ g$ on $\ov{\DD^*}$ is smooth up to the circle,
by reflection at the regular analytic arcs. It vanishes near $2S^1$
and beyond. Extend it across $S^1$ by reflection in the circle,
putting $a(0)=0$. This gives a Lipschitz test equal to one near $\xi$.
Since $a\circ p=u\circ f$ on $S^1$, the Dirichlet principle gives
$$
 A_p(a)\le\int_{W_-}|\nabla u|^2\,dA+
              \int_{W_+}|\nabla u|^2\,dA\le2\pi/L .
$$
The argument works in either direction, since the hypothesis on
$\Gamma$ is preserved by the changes of coordinates above.
Proposition~\ref{rec:cover}, the normalization in the proof of
(ii) and \propref{rec:modulus} give the assertion for a specified
energy.

Given only $M=E(h)$, run both searches of
\propref{rec:cover} at each accuracy, using $M$ for the energy in
\eqref{rec:two-integrals}. More precisely, subtract lower sums for
the second integral there from $B^2M$ to test the upper bound for
the first. At the same time we discard a direction if one of the
truncated integrals described after \eqref{en:douglas} exceeds $M$.
We wait until each direction has yielded a positive dyadic scale
or has been discarded. Every direction of energy $M$
yields a valid scale, and every larger energy is eventually detected.
Take the smaller of the available scales. An incorrect answer can
only decrease a valid scale. Use the common normalization bound
for both directions and apply \propref{rec:modulus}.
\end{proof}

\begin{cor}[Stability under convergence of the energy]
\label{deg:rec:energy-stability}
Suppose $h_j\to h$ uniformly, where $h_j$ are Jordan weldings and
$h$ has a conformally removable realization $(\Gamma,f_+,f_-)$.
Write $\varphi=h\circ c$ or $\varphi=(h\circ c)^{-1}$ and use the
same choice for $\varphi_j$. Assume one of the following.
\begin{enumerate}
\item In one direction $\varphi$ admits an extension as in
\thmref{rec:holder-main}(ii) with divergent Lehto integral at every
point of $S^1$, and $\cD(\varphi_j^{-1})\to\cD(\varphi^{-1})<\infty$.
\item $\Gamma$ is locally a regular analytic arc off a set of zero
length and $E(h_j)\to E(h)<\infty$.
\end{enumerate}
Then both normalized boundary maps converge uniformly to those of
$h$ for any choice of realizations of $h_j$.
\end{cor}

\begin{proof}
In (2) pass to a subsequence on which $E(h_j)=\cD(\varphi_j^{-1})$
for a fixed choice of direction. Then
$$
 E(h)\le\cD(\varphi^{-1})\le\liminf_j\cD(\varphi_j^{-1})=E(h)
$$
by lower semicontinuity. Thus in both cases we have convergence of
the energy in one direction and \eqref{rec:small} for $p=\varphi^{-1}$,
interchanging the sides if necessary.

By \eqref{rec:test-limit} the finite covers in \propref{rec:cover}
give equicontinuity of the exterior boundary maps. Since $h_j$ and
$h_j^{-1}$ are equicontinuous, the normalization in the proof of
\thmref{rec:holder-main}(ii) gives a common modulus in
\eqref{rec:normalization}. Apply \propref{rec:classical-stability}.
In (2) every subsequence admits such a further subsequence.
\end{proof}

\subsection{David and quasisymmetric weldings}

Exponentially integrable distortion satisfies Lehto's condition at every
point \cite[Section~3]{RSY2012}. The following estimate gives
a computable rate.

\begin{lem}\label{deg:rec:david-gauge}
Let $K\ge1$ on $\CC$, $K=1$ outside $\DD$ and
$\int_\DD e^{pK}\,dA\le M$ for some $p>0$. Put $b=\log(M/\pi)\ge p$.
For $z\in S^1$ and $0<r<1$,
$$
 L_K(z,r,1)\ge\frac p{2\pi}
 \max\left\{0,\log\frac{\log(1/r)+b}{b+1/2}\right\}.
$$
\end{lem}

\begin{proof}
Put $q_z(t)=(2\pi)^{-1}\int_0^{2\pi}K(z+te^{i\theta})\,d\theta$.
On the outward semicircle $K=1$. Jensen's inequality on the inward
semicircle $E_z$ gives
$$
 e^{2p q_z(t)}
 \le\frac{e^p}{\pi}\int_{E_z}e^{pK(z+te^{i\theta})}\,d\theta.
$$
The inward half of $B(z,1)$ has area $\pi/2$, and the integral
of $e^{pK}-e^p$ there is at most $M-\pi e^p$. Hence
$$
 \int_0^\infty e^{2p q_z(e^{-s})-2s}\,ds
 \le e^{p+b}-\tfrac12e^{2p}\le\tfrac12e^{2b}.
$$
Thus $T=\{s>0:pq_z(e^{-s})>s+b\}$ has length at most $1/2$.
For $S=\log(1/r)\ge1/2$,
$$
 2\pi L_K(z,r,1)
 \ge p\int_{(0,S)\setminus T}\frac{ds}{s+b}
 \ge p\int_{1/2}^S\frac{ds}{s+b}
 =p\log\frac{S+b}{b+1/2}.
$$
\end{proof}

For an orientation-preserving circle homeomorphism $\varphi$, let
$\rho^c_\varphi(\theta,t)$ be the larger of the two ratios of the
lengths of the images of the adjacent arcs of angular length
$t\in(0,\pi/2)$ meeting at $e^{i\theta}$. Put
$\rho_\varphi(t)=\sup_\theta\rho^c_\varphi(\theta,t)$.

\begin{cor}[David weldings]
\label{deg:rec:david}
Let $X\subseteq\mathbb N$ be any oracle, and let $h$ be an $X$-computable
orientation-reversing circle homeomorphism. Suppose that $h\circ c$ or
its inverse has a David extension $H$ to $\DD$. Then $h$ is a
welding with a conformally removable Jordan realization, and the
normalization \eqref{rec:normalization} has $X$-computable boundary
Riemann maps. The computation is uniform given $h$, a positive
rational lower bound for $p$ and a rational upper bound for
$\int_\DD e^{pK_H}\,dA$. For the individual assertion it suffices
that for $\varphi=h\circ c$ or $(h\circ c)^{-1}$,
\begin{equation}\label{rec:david-integral}
 \int_0^{2\pi}\int_0^{\pi/2} e^{q\rho^c_\varphi(\theta,t)}\,dt\,d\theta
 <\infty\qquad\text{for some }q>0.
\end{equation}
In particular, it suffices that $\rho_\varphi(t)=O(\log(1/t))$ as
$t\to0$.
\end{cor}

\begin{proof}
Use the rational bounds in \lemref{deg:rec:david-gauge} to obtain
a computable Lehto gauge on $S^1$. Apply \thmref{rec:holder-main}(ii),
interchanging the sides if necessary. As in the proof of
\lemref{en:lem:inverse-extension}, we glue $f\circ H$ on $\DD$ to
$g$ on $\DD^*$. The resulting sphere homeomorphism $F$ has
distortion $K_H$ in $\DD$ and one outside, and hence is a David
homeomorphism.
Its image of $S^1$ is removable by \cite[Theorem~2.13]{LMMN}, since
$\DD$ is a John domain. Reflection preserves removability.

Under \eqref{rec:david-integral} a David extension exists by
Karafyllia and Ntalampekos \cite[Theorem~1.2]{KarafylliaNtalampekos2022}.
The logarithmic bound implies \eqref{rec:david-integral} for small
$q>0$. For this case see also
\cite[Theorem~3]{CCH1996}, \cite[Theorem~3.1]{Zakeri2008}
and \cite[Theorem~2.3]{LMMN}.
\end{proof}

Normalize the homeomorphism $F$ constructed in the proof by
$F(z)=z+o(1)$ at infinity. By \eqref{rec:gauge-bound} and
\lemref{deg:rec:david-gauge}, with $b$ as in that lemma, we have
$$
 |F(z)-F(w)|\le60
 \left(\frac{b+1/2}{\log(1/|z-w|)+b}\right)^p,
 \qquad z,w\in S^1,\quad 0<|z-w|\le1/2.
$$
The exponent $p$ uses the fact that $K=1$ outside $\DD$.
Compare the general exponent $p/2$ in
\cite[Theorem~1]{OnninenZhong2005}.

\begin{cor}[Quasisymmetric weldings]
\label{deg:rec:qs}
Let $X\subseteq\mathbb N$ be any oracle, and let $h$ be an $X$-computable
quasisymmetric orientation-reversing circle homeomorphism. Then $h$ is
the welding of a quasicircle, and the normalization
\eqref{rec:normalization} has $X$-computable boundary Riemann maps.
\end{cor}

\begin{proof}
The map $h\circ c$ is quasisymmetric, so its Beurling--Ahlfors extension
is $K$-quasiconformal for some $K$ \cite{LehtoVirtanen1973}. Take a rational upper bound for $K$.
At any $z\in S^1$ the outward semicircle has distortion one,
so the circular mean is at most $(K+1)/2$ for a.e. radius.
With $R_0=1$ we may therefore take
$$
 \Lambda(r)=\frac{\log(1/r)}{\pi(K+1)} .
$$
Now \thmref{rec:holder-main}(ii) applies, and the resulting
quasicircle is conformally removable. In hydrodynamic coordinates
\eqref{rec:gauge-bound} gives the bound $60|z-w|^{2/(K+1)}$ for
$|z-w|<1$.
\end{proof}

\begin{rem}[Random weldings]
\label{deg:rec:ajks}
Identify $S^1$ with $\RR/\mathbb Z$. Let $\tau$ be the Gaussian
multiplicative chaos measure with parameter $\beta$, $\beta^2<2$,
constructed in \cite{AJKS2011}. The random circle homeomorphism of
Astala, Jones, Kupiainen and Saksman is given by
$$
 \varphi(t)=\frac{\tau([0,t])}{\tau([0,1])},\qquad 0\le t\le1.
$$
The exterior boundary map is almost surely H\"older
\cite[end of the proof of Theorem~5.2]{AJKS2011}.
Hence \thmref{rec:holder-main}(i) makes both normalized boundary maps
computable relative to every oracle computing $h=\varphi\circ c$.
\end{rem}

\section{Recovery from compact geometry and finite energy}
\label{en:recovery}

An upper bound for $E(h)$ gives a modulus of continuity for the
inverse of one of the two boundary maps. We try the bound on both
sides and discard a side if we find a violation of the estimate.

All computations are relative to a fixed oracle $X$.
For this section write
$$
 f:\DD\longrightarrow W_+,\qquad
 g:\DD^*\longrightarrow W_-,\qquad
 \DD^*=\{z:|z|>1\}\cup\{\infty\},
$$
with $f(0)=z_+$, $f'(0)>0$, $g(\infty)=\infty$, and
$\lim_{z\to\infty}g(z)/z>0$. With this choice of phase
$g(z)=f_-(1/z)$, and the increasing welding is
$k=f^{-1}\circ g|_{S^1}=h\circ c$. Composing a circle map with
$c(z)=\ov z$ on either side preserves its Douglas energy.

\subsection{An inverse boundary modulus}

\begin{lem}\label{en:lem:oscillation}
Suppose $\cD(k^{-1})\le M<\infty$. Let $G,V$ be as in
\lemref{en:lem:inverse-extension} and put $E=M+6\pi$.
If $0<d<\dist(\Gamma,\partial V)$, then
\begin{equation}\label{en:inverse-modulus}
 |G(x)-G(y)|\le\omega_{d,E}(|x-y|)
 \quad(x\in\Gamma,\ y\in V),
\end{equation}
where $\omega_{d,E}(0)=0$ and
$$
 \omega_{d,E}(t)=
 \min\left\{4,\sqrt{\frac{\pi E}{2\log(1+d/(2t))}}\right\},
 \qquad t>0.
$$
\end{lem}

\begin{proof}
If $\ov{B(x,R)}\subset V$, $0<s=|x-y|<R$, and $L(t)$ is the length
of $G(\partial B(x,t))$, then for almost every $s<t<R$,
$$
 |G(x)-G(y)|^2\le \frac{L(t)^2}{4}
 \le \frac{\pi t}{2}\int_{\partial B(x,t)}|DG|^2\,|dz|.
$$
Indeed, the diameter of $G(\ov{B(x,t)})$ is attained on its boundary.
The shorter of the two boundary arcs joining a diametral pair has
length at most $L(t)/2$. Integrating with respect to $dt/t$ gives
\begin{equation}\label{en:log-estimate}
 |G(x)-G(y)|^2\le
 \frac{\pi\int_V|DG|^2\,dA}{2\log(R/|x-y|)}.
\end{equation}
For $x\in\Gamma$ take $R=d$. If $0<s<d/2$, then
$\log(1+d/(2s))\le\log(d/s)$, so \eqref{en:log-estimate} and
$|G|\le2$ imply \eqref{en:inverse-modulus}. For $s\ge d/2$,
we have $\omega_{d,E}(s)=4$ since $E\ge6\pi$ and
$\pi E/(2\log 2)>16$.
\end{proof}

Florincescu, Martin and Yao \cite[Theorem~1]{FlorincescuMartinYao2026}
obtain a modulus of order $1/\sqrt{\log(1/t)}$ for an orientation-preserving
circle homeomorphism of mean zero, with a constant depending on
its Douglas energy and the distortion of its harmonic extension at zero.
Here we need to compare the values of the inverse Riemann map at a
point of $\Gamma$ and at a nearby point of the domain.

\subsection{Uniform recovery without a choice of side}

Put
$$
 D_-=\cD(h^{-1}),\qquad D_+=\cD(h),\qquad
 T_-=\operatorname{id},\qquad T_+(z)=1/(z-z_+).
$$
The maps of the disk onto the bounded and unbounded sides of
$T_+(\Gamma)$ are $T_+\circ f_-$ and $T_+\circ f_+$, with poles
$0$ and $\infty$, respectively. Thus the welding is $h^{-1}$
and the increasing welding is $c\circ k^{-1}\circ c$, up to rotations.
Its inverse energy is $D_+$.

Let $g_s$ be the normalized exterior Riemann map of $T_s(\Gamma)$,
and write
$$
 \psi_s=g_s^{-1}\circ T_s\quad\hbox{on }W_s,\qquad
 b_s=\psi_s|_\Gamma,\qquad s\in\{-,+\}.
$$
Each $b_s$ is a homeomorphism onto $S^1$. From $\Gamma,z_+$ we can
compute the open domains $W_s$ and the maps $g_s,g_s^{-1}$ in their
open domains (\remref{inv:free-interior}). In particular,
$g_s(2S^1)$ is computable.

Fix a rational $M>0$.
For each $s$ compute a positive rational
$d_s<\dist(T_s(\Gamma),g_s(2S^1))$ and a rational Lipschitz bound
$L_s$ for $T_s$ on a closed $\rho_s$-neighbourhood of $\Gamma$.
For instance, if $0<b<\dist(z_+,\Gamma)$ is rational, take $L_-=1$,
$L_+=4/b^2$ and $0<\rho_s<\min\{b/2,d_s/L_s\}$ rational.
Put $\omega_s(t)=\omega_{d_s,E}(L_st)$, with $E=M+6\pi$. Both
functions are computable from $\Gamma,z_+$ and $M$.
If $D_s\le M$, then by \eqref{en:inverse-modulus}
\begin{equation}\label{en:candidate-bounds}
 |b_s(x)-\psi_s(q)|\le\omega_s(|x-q|)
 \quad(x\in\Gamma,\ q\in W_s,\ |x-q|<\rho_s).
\end{equation}
Indeed, $T_s(q)$ is within $d_s$ of $T_s(\Gamma)$, hence in the
domain $V$ of \lemref{en:lem:inverse-extension} for $T_s(\Gamma)$.

On each side search for rational points $q,q'\in W_s$ distinct
from the pole and a rational $0<\eta<\rho_s$ such that
\begin{equation}\label{en:candidate-tests}
 \Gamma\cap B(q,\eta)\cap B(q',\eta)\ne\varnothing,\qquad
 |\psi_s(q)-\psi_s(q')|>2\omega_s(\eta).
\end{equation}
These are open tests. Discard $s$ if the search succeeds.
By \eqref{en:candidate-bounds} we never discard a side with $D_s\le M$.

In parallel, given $x\in\Gamma$ and $j$, choose a rational
$0<\eta<\rho_s$ with $2\omega_s(\eta)<2^{-j-1}$ and a rational
$q\in W_s$ with $|q-x|<\eta$. Approximate $b_s(x)$ by $\psi_s(q)$
computed to within $2^{-j-1}$. If $s$ is never discarded, then
$|b_s(x)-\psi_s(q)|\le2\omega_s(\eta)$. Indeed, for rational
$q'\in W_s$ tending to $x$, the first condition in
\eqref{en:candidate-tests} eventually holds, so the second fails.
Now use continuity up to $\Gamma$. Thus every side never discarded
gives a name of $b_s$.

\begin{prop}\label{en:prop:lower}
Both $\cD(h)$ and $\cD(h^{-1})$ are lower semicomputable uniformly
from the compact curve $\Gamma$ and the pole $z_+$. In particular
they are lower semicontinuous in these data.
\end{prop}
\begin{proof}
Both energies are positive. To semidecide $D_s>M$ for rational
$M>0$, we run the test \eqref{en:candidate-tests}. In parallel we
use the proposed parametrization $b_s^{-1}$ to compute the welding
at the given poles with fixed computable phases (\thmref{welding-comp}).
We accept if $s$ is discarded or if one of the truncations of $D_s$
described after \eqref{en:douglas} exceeds $M$.

If $s$ is discarded, then $D_s>M$. Otherwise the parametrization is
correct and the integrals increase to $D_s$, possibly infinite.
Rotations do not affect either energy.
\end{proof}

\begin{proof}[Proof of \thmref{energy:main}]
The first assertion follows from \propref{en:prop:lower}. For the
second we proceed as at the end of the proof of \thmref{rec:holder-main}(iii).
On each side we compute $b_s^{-1}$ from the proposed name of $b_s$
by \propref{ca:operations} and use \propref{inj-to-lc} to find a
positive dyadic scale for the error $2^{-j}$. We wait until each
side has either produced such a scale or been discarded. The wait
is finite, since on every side never discarded the name is correct.

We take the smallest positive scale returned. At least one side
has $D_s\le M$ and gives a correct scale. An incorrect answer from
the other side can only decrease it. We obtain a modulus of local
connectivity by interpolation as in \secref{sec:moduli} and a
homeomorphic parametrization by $(2)\Rightarrow(4)$ of
\thmref{jordan-equiv}. For the individual assertion we can fix
any rational upper bound for $E(h)$.
\end{proof}

\subsection{Fr\'echet convergence under energy bounds}

In both parts of \thmref{stability:main} it suffices to prove
Fr\'echet convergence. We can then choose homeomorphic parametrizations
of $\Gamma_n$ converging uniformly to one of $\Gamma$.
With fixed phases the boundary maps and the weldings in both
directions converge uniformly by \remref{jm:dependence}. Apply the
maximum principle to the interior maps and to the exterior maps
composed on the left with $z\mapsto1/(z-z_+)$.

If $z_-\ne\infty$, the map $z\mapsto1/(z-z_-)$ is uniformly
bi-Lipschitz near the curves and preserves the weldings up to
rotations, so we may assume $z_-=\infty$ in both parts.

\begin{proof}[Proof of \thmref{stability:main}(i)]
Fix a rational $M>\sup_n E(h_n)$. By \propref{en:prop:lower}
we also have $E(h)\le M$. On this sublevel set we can compute
a homeomorphic parametrization uniformly from $\Gamma,z_+$ by
\thmref{energy:main}, and hence the interior boundary map with
fixed phase by \secref{ssec:welding}. The parametrization may depend
on the name of the curve, but the normalized boundary map depends
only on $\Gamma,z_+$. It is therefore continuous as a function of
these data (\secref{sec:computability}). Uniform convergence of the
boundary maps gives Fr\'echet convergence.
\end{proof}

\subsection{Extensions of finite distortion}\label{en:sec:finitedist}

\begin{cor}\label{en:cor:lehto}
Let $\Gamma$ be an $X$-computable compact Jordan curve and let $h$
be a welding with poles $z_+,\infty$, where $z_+$ is $X$-computable.
Suppose $k=h\circ c$ or $k^{-1}$ extends to a homeomorphism $H$ of
$\ov\DD$ of finite distortion in $\DD$, and
$$
 \int_\DD K_H\,dA\le M.
$$
Uniformly from $\Gamma,z_+$ and a rational bound $M$ one computes
a modulus of local connectivity and a homeomorphic parametrization
of $\Gamma$. This includes locally quasiconformal extensions of
integrable distortion. For a David extension one can use instead
a rational bound $\int_\DD e^{pK_H}\,dA\le M$ and a rational
$0<p_0\le p$.
\end{cor}

\begin{proof}
By \eqref{en:distortion-bound} we have
$$
 E(h)\le\cD\bigl((H|_{S^1})^{-1}\bigr)\le2M.
$$
Apply \thmref{energy:main}. In the David case use $p_0 K_H\le e^{pK_H}$
and take $2M/p_0$ as the energy bound.
\end{proof}

\begin{rem}
If $k$ has a $K_0$-quasiconformal extension $H$, then
$\int_\DD K_H\,dA\le\pi K_0$. Thus \corref{en:cor:lehto} gives
computable parametrizations of computable compact quasicircles.
\end{rem}

\section{Matched folds and the construction of the examples}
\label{sec:inverse}

\begin{figure}[tbp]
\centering
\begin{tikzpicture}[x=1.08cm,y=1.08cm,font=\normalsize,line cap=round,line join=round]
  \begin{scope}[shift={(1.9,0)}]
    \node at (0,1.58) {(a) Two adjacent leaves};
    \draw[gray,thin] (0,0) circle (1.08);
    \pgfmathsetmacro{\radgeo}{1.08/tan(14)}
    \draw[very thick] (256:1.08)
       arc[start angle=-14,end angle=14,radius=\radgeo]
       arc[start angle=104,end angle=76,radius=1.08]
       arc[start angle=166,end angle=194,radius=\radgeo];
    \fill (256:1.08) circle (1.45pt) (284:1.08) circle (1.45pt);
    \node[below left] at (256:1.08) {$x_n$};
    \node[below right] at (284:1.08) {$y_n$};
    \fill (-1.08,0) circle (1pt) (1.08,0) circle (1pt);
    \node[left] at (-1.08,0) {$a$};
    \node[right] at (1.08,0) {$b$};
  \end{scope}
  \begin{scope}[shift={(7.5,0)}]
    \node at (0,1.58) {(b) A bent leaf};
    \draw[gray,thin] (0,0) ellipse (2.05 and 0.42);
    \draw[very thick] plot[domain=-1:1,samples=101]
      ({2.05*0.9*\x*(1-\x*\x)},{0.42*\x});
    \fill (0,0.42) circle (1.45pt) (0,-0.42) circle (1.45pt);
    \node[above] at (0,0.44) {$p_\eta$};
    \node[below] at (0,-0.44) {$q_\eta$};
    \fill (-2.05,0) circle (1pt) (2.05,0) circle (1pt);
    \node[left] at (-2.05,0) {$a$};
    \node[right] at (2.05,0) {$b$};
  \end{scope}
\end{tikzpicture}
\caption{Two long returns. In (a) the endpoints lie on the bank
opposite the connector between the two middle leaves. In (b) they
lie on opposite banks of the ellipse. In both cases the other joining
arc, omitted here, contains the attachment points $a,b$.}
\label{fig:obstructions}
\end{figure}
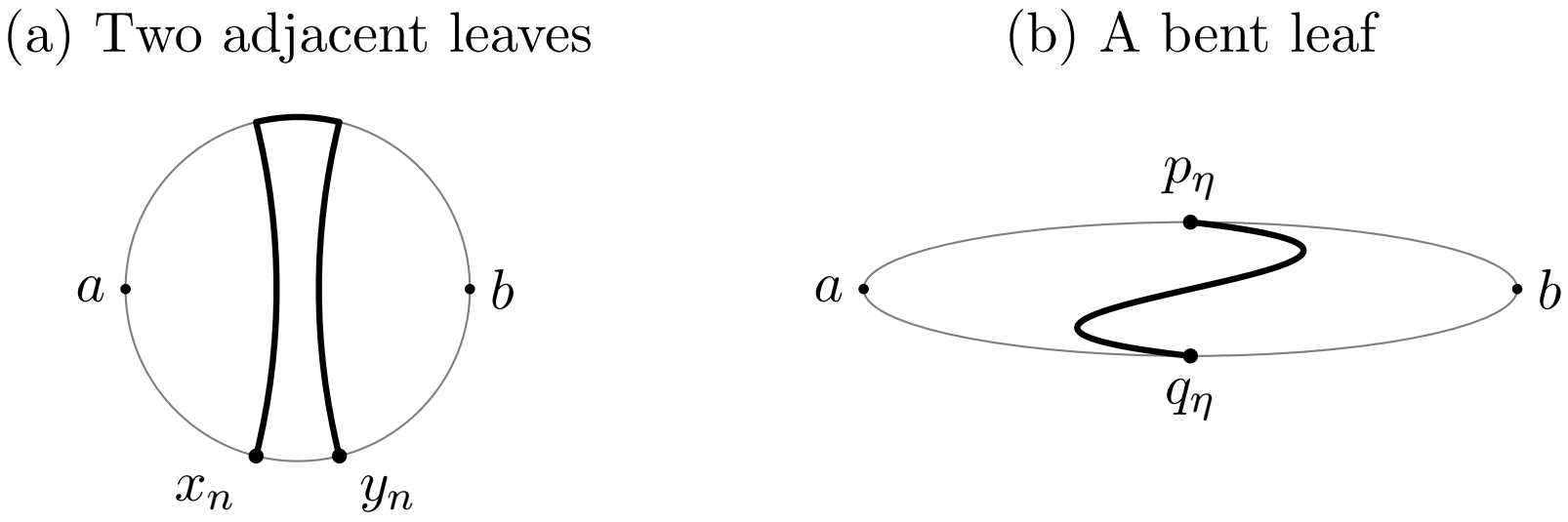

Both examples in \thmref{density:main} have long returns with the
endpoints arbitrarily close together (\figref{fig:obstructions}).
A modulus of local connectivity will recover a prescribed set from
these returns.

We open a boundary arc, which we call a \emph{gate}, and join
corresponding points on its two banks by crosscuts. The new curve
traverses the selected crosscuts in alternating directions. Collapsing
each crosscut to the original point gives convergence of both harmonic
measures in the original coordinates.

In the first example the folds become dense in a round disk as the
mesh tends to zero. We transport the poles and fix a boundary mark.
The limiting interior pole need not be computable. In the second
example we fold inside a thin ellipse and keep the poles $q,\infty$
fixed, with $q$ computable and $f_+'(0)>0$, $\lim_{z\to0}zf_-(z)>0$.
As before, computability is relative to a fixed oracle $X$.

In the second example the welding is $X$-computable for every
$X$-computable choice of poles and phases. By \remref{inv:free-interior}
and computable local inversion, the changes of disk coordinates have
computable parameters.

\begin{cor}[Boundary moduli]\label{inv:conformal-holder}
No boundary Riemann map of either curve in \thmref{density:main}
admits an $X$-computable modulus of continuity. In particular none
is H\"older of positive order. This holds for every M\"obius
representative and every choice of conformal parametrizations.
\end{cor}
\begin{proof}
Otherwise \corref{rec:holder-equivalence} relative to $X$ would
give an $X$-computable homeomorphic parametrization of a M\"obius
representative, since both curves are removable and have
$X$-computable weldings. This contradicts \thmref{density:main}.
\end{proof}

\subsection{Matched folds and harmonic measure}
\label{sec:matched-folds}

\subsubsection{Opening a gate and matching its banks}

Let $\Gamma_0$ be a Jordan curve with complementary domains $W^0_\pm$,
$\infty\in W^0_-$. Let $K=\sigma([0,1])$ be a proper simple subarc of
$\Gamma_0$. For the effective constructions $K$ is computably
parametrized and piecewise analytic. An opening is a conformal bijection
$$
 G:\riem\setminus K\longrightarrow\riem\setminus D,\qquad G(\infty)=\infty,
$$
where $D$ is a closed Jordan disk. Its two bank parametrizations are
$\alpha(t)=G(\sigma(t)^+)$ and $\beta(t)=G(\sigma(t)^-)$, where
$\sigma(t)^\pm$ are the prime ends of $\riem\setminus K$ corresponding
to approach from $W^0_\pm$, respectively. At either tip they coincide.
Both banks run from the attachment point $a$ to $b$.
The map $G^{-1}$ takes the value $\sigma(t)$
at both $\alpha(t)$ and $\beta(t)$. Set
$$
 R=\ov{G(\Gamma_0\setminus K)},\qquad E=R\cup D,
 \qquad \Omega_\pm=G(W^0_\pm).
$$
The arc $R$ is outside $D$ except at $a,b$. The two components of
$\riem\setminus E$ are $\Omega_+$ and $\Omega_-$, each bounded by $R$
and one bank.

Suppose $D$ is foliated continuously by pairwise disjoint crosscuts $L_t$
joining $\alpha(t)$ to $\beta(t)$, with the leaves at $t=0,1$ reduced to
$a,b$. More precisely, the leaf parametrization is a homeomorphism from
a rectangle with its two end edges collapsed onto $D$. It defines a
continuous collapse
\begin{equation}
\label{fold:collapse}
 \pi:E\longrightarrow\Gamma_0,\qquad
 \pi|_R=G^{-1},\qquad \pi(L_t)=\{\sigma(t)\}.
\end{equation}
For a round disk the straight chords joining matched bank points give
such a foliation. For $s<t$ their endpoints have circular order
$\alpha(s),\alpha(t),\beta(t),\beta(s)$, so the chords do not cross.
The continuous chord parametrization is injective on the collapsed
rectangle and maps its boundary onto the circle, hence fills the disk.

For the first example we use hyperbolic geodesics in the round
disk. They give a foliation by the same argument. For a straight
gate and the round opening below, normalize the omitted disk to
$\DD$ with attachments $-1,1$. The coordinate
\begin{equation}
\label{fold:geodesic-coordinate}
 \zeta=\log\frac{1+w}{1-w}=u+iv,
 \qquad -\pi/2<v<\pi/2,
\end{equation}
sends the matched geodesics to the vertical segments $u=\mathrm{const}$.
The inverse Joukowski projection has old slit coordinate $x=\tanh u$.
Thus a mesh of size $\Delta$ on $[-L,L]$, together with its two terminal
bank arcs, has old-parameter mesh at most
$C(\Delta+e^{-2L})$. Refining this mesh keeps the foliation fixed, as
required by \lemref{fold:convergence}.

For a partition $0=t_0<t_1<\cdots<t_N=1$, follow the first bank from $a$
to $\alpha(t_1)$, cross along $L_{t_1}$, follow the second bank to
$\beta(t_2)$, cross back along $L_{t_2}$, and continue in this way to $b$.
We can equally well start on the second bank.
Call the resulting simple arc $P_N$ and put $\Gamma_N=R\cup P_N$.
The cells between consecutive selected leaves belong alternately to the
two complementary domains $\Omega_{N,\pm}$, and
\begin{equation}
\label{fold:inclusion}
 \Omega_\pm\subset\Omega_{N,\pm},\qquad
 d_H(\Gamma_N,E)\longrightarrow0
\end{equation}
as the partition mesh tends to zero. The second assertion follows from
uniform continuity of the leaf parametrization. On $\Gamma_N$, $\pi$ is
a degree-one monotone surjection in the physical orientation. It is
constant on selected leaves and advances along bank connectors.

\begin{figure}[tbp]
\centering
\begin{tikzpicture}[x=1cm,y=1cm,font=\small,line cap=round,line join=round]
  \begin{scope}[shift={(1.4,0)}]
    \draw[thin] (0,0) circle (1.1);
    \foreach \x in {-0.85,-0.55,0,0.55,0.85} {
      \pgfmathsetmacro{\yy}{sqrt(1.21-\x*\x)}
      \draw[gray] (\x,-\yy)--(\x,\yy);
    }
    \draw[thick] (0,-1.1)--(0,1.1);
    \fill (0,1.1) circle (1pt) (0,-1.1) circle (1pt);
    \node[above] at (0,1.13) {$\alpha(t)$};
    \node[below] at (0,-1.13) {$\beta(t)$};
    \node[right,fill=white,inner sep=1pt] at (0,0.2) {$L_t$};
    \node[left] at (-1.1,0) {$a$};
    \node[right] at (1.1,0) {$b$};
    \node at (0,1.95) {(a) Matched banks};
  \end{scope}
  \begin{scope}[shift={(5.4,0)}]
    \draw[gray,densely dotted] (0,0) circle (1.1);
    \draw[thick] (180:1.1) arc (180:150:1.1)
      --(210:1.1) arc (210:240:1.1)
      --(120:1.1) arc (120:90:1.1)
      --(270:1.1) arc (270:300:1.1)
      --(60:1.1) arc (60:30:1.1)
      --(330:1.1) arc (330:360:1.1);
    \node[left] at (-1.1,0) {$a$};
    \node[right] at (1.1,0) {$b$};
    \node at (0,1.95) {(b) The folded arc $P_N$};
  \end{scope}
  \draw[->] (7.0,0)--(8.1,0) node[midway,above] {$\pi$};
  \begin{scope}[shift={(9.8,0)}]
    \draw[thick] (-1.05,0)--(1.05,0);
    \fill (0,0) circle (1.2pt);
    \node[below] at (0,-0.05) {$\sigma(t)$};
    \node[above] at (0,0.08) {$K$};
    \node at (0,1.95) {(c) The collapsed gate};
  \end{scope}
\end{tikzpicture}
\caption{The banks share the gate parameter $t$. The folded arc
traverses successive leaves in alternating directions. The map
$\pi$ collapses each leaf to $\sigma(t)$ and advances along the
connectors. The outside arc $R$ is omitted.}
\label{fig:matched-folds}
\end{figure}
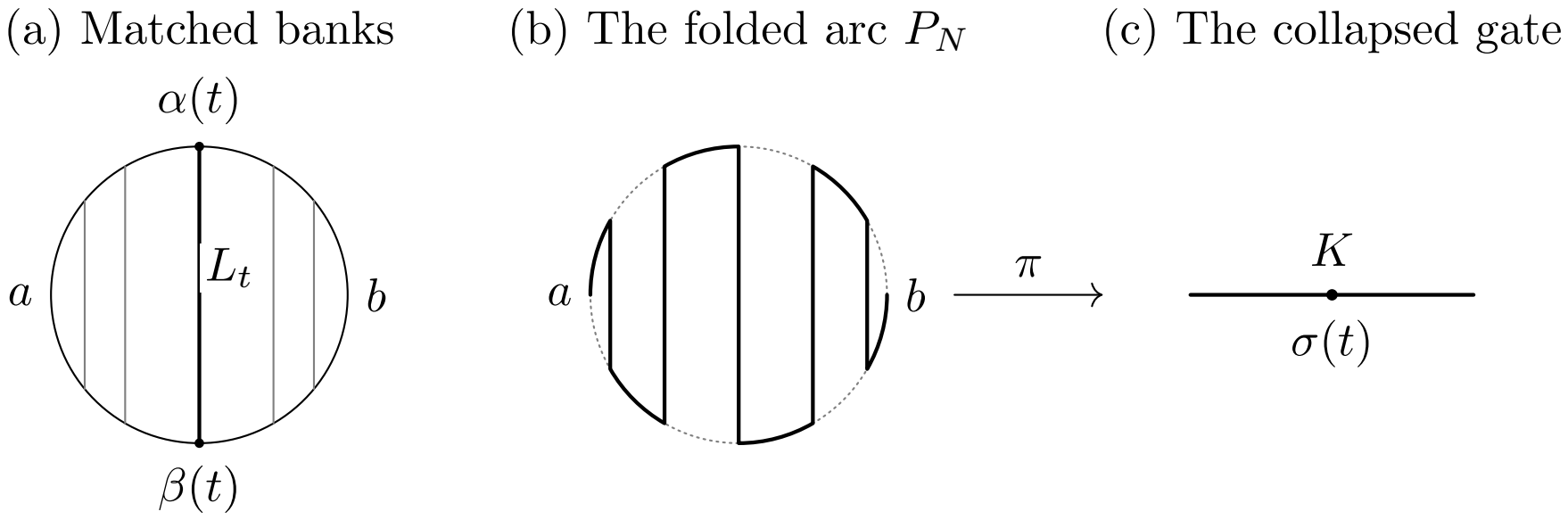

\subsubsection{Convergence of the weldings}

Fix poles $z_\pm\in W^0_\pm$ and a point $p_0\in\Gamma_0\setminus K$.
Prescribing the two preimages of $p_0$ on $S^1$ fixes the phases of
the Riemann maps. We call the resulting welding the \emph{marked
welding}. Transport the poles and the mark by $G$, keeping the two
circle coordinates of the mark fixed.

\begin{lem}[Matched-fold convergence]
\label{fold:convergence}
For any fixed opening and foliation as above, the marked weldings
$h_N$ of $\Gamma_N$ satisfy $d_{\rm w}(h_N,h_0)\to0$ as the mesh
tends to zero, where $h_0$ is the marked welding of $\Gamma_0$.
Write $f_{0,\pm}$ and $f_{N,\pm}$ for the corresponding disk maps,
with the mark at the same circle coordinates at every stage. Then
$$
 \psi_{N,\pm}=f_{N,\pm}^{-1}\circ G\circ f_{0,\pm}
 \longrightarrow\mathrm{id}
$$
locally uniformly on $\DD$ and in $C^1$ on every compact boundary
arc disjoint from $f_{0,\pm}^{-1}(K)$. The conclusions hold also
if a fixed homeomorphism of $D$ fixing $\partial D$ pointwise is
applied to the foliation.
\end{lem}
\begin{proof}
Inclusion gives eventual containment of compact subsets of
$(\Omega_\pm,G(z_\pm))$. No subsequential kernel meets $E$, since
a small closed ball about a point of $E$ meets every sufficiently
fine $\Gamma_N$ by \eqref{fold:inclusion}. Connectedness and the pole
therefore identify the kernel as $\Omega_\pm$, proving
Carath\'eodory convergence on both sides.

By \cite[Theorem~2.3]{BRY2019}, Carath\'eodory convergence of simply
connected pointed domains implies weak convergence of their harmonic
measures as measures on the sphere. Write $\mu_N,\nu_N$ for the two
harmonic measures of $\Gamma_N$, and $\mu_0,\nu_0$ for those of
$\Gamma_0$. The measures $\mu_N,\nu_N$ are supported on the fixed
compact set $E$. Continuity of \eqref{fold:collapse} and conformal invariance give
\begin{equation}
\label{fold:weak}
 \pi_*\mu_N\Rightarrow\mu_0,\qquad
 \pi_*\nu_N\Rightarrow\nu_0.
\end{equation}

Put $Q_{N,\pm}=f_{0,\pm}^{-1}\circ\pi\circ f_{N,\pm}$ on $S^1$ and
let $m$ be normalized arclength. These monotone maps of degree one
fix the respective coordinates of the mark. By \eqref{fold:weak},
$(Q_{N,\pm})_*m\Rightarrow m$. Cut at the mark and write $Q$ for
either map on $[0,1]$. The distribution function $F$ of $Q_*m$
satisfies
$$
 F(Q(t)-)\le t\le F(Q(t)).
$$
By monotonicity, convergence of the distribution functions to the
identity is uniform, as is seen by taking a finite partition of small
mesh. Thus $Q_{N,\pm}\to\mathrm{id}$ uniformly. Now
$$
 Q_{N,+}\circ h_N=h_0\circ Q_{N,-},
$$
which gives uniform convergence of the weldings and their inverses.

For either sign put $\psi=\psi_{N,\pm}$ and $I=f_{0,\pm}^{-1}(K)$.
By \eqref{fold:inclusion}, $\psi$ is a univalent self-map of $\DD$
fixing zero. Its boundary values are nonzero everywhere and unimodular
off $I$. Thus
$$
 U(z)=-\log|\psi(z)/z|,\qquad U(0)=-\log|\psi'(0)|
$$
is nonnegative and harmonic in $\DD$, continuous on $\ov\DD$, with boundary
values supported on $I$. By the Poisson formula,
$$
 \psi(z)=\lambda z\exp\left(-\int_I\frac{\xi+z}{\xi-z}U(\xi)\,dm(\xi)\right),
 \qquad |\lambda|=1.
$$
By kernel convergence, $|\psi'(0)|\to1$. Hence $\int_I U\,dm=U(0)\to0$.
Since $\psi$ fixes the coordinate of the mark, which lies off $I$,
we have $\lambda\to1$.
This proves the asserted convergence, including that of the derivatives
off $I$. In particular $f_{N,\pm}\to G\circ f_{0,\pm}$ locally uniformly
in the disk.

We record for later use the derivative of the angular lift of $\psi$.
Differentiating the preceding formula gives
\begin{equation}\label{fold:angular-derivative}
 \psi'_{\rm ang}(\zeta)-1
 =2\int_I\frac{U(\xi)}{|\xi-\zeta|^2}\,dm(\xi)
 \qquad(\zeta\in S^1\setminus I).
\end{equation}

A fixed deformation $B$ of the stated kind simply replaces the
collapse on $D$ by $\pi\circ B^{-1}$.
\end{proof}

\begin{rem}
\label{fold:classical}
For a fixed round opening, the marked weldings tend to the original
welding while the Hausdorff limit is $E=R\cup D$. The physical harmonic
measures tend to those of the opened domains. The collapse identifies
the two copies of each gate point and gives the original measures.
\end{rem}

\subsubsection{Round and elliptic openings}

For $K=[b-\ell,b+\ell]$ and $0<\eta\le1$ put
\begin{equation}
\label{fold:ellipse}
 V_\eta(z)=b+
 \frac{z-b+\eta\sqrt{(z-b)^2-\ell^2}}{1+\eta},
 \qquad \sqrt{(z-b)^2-\ell^2}\sim z-b.
\end{equation}
This opening is hydrodynamically normalized, $V_\eta(z)=z+O(1/z)$
at infinity. Indeed, writing $z=b+\ell(\xi+\xi^{-1})/2$ for $|\xi|>1$ gives
$$
 V_\eta(z)=b+\frac{\ell}{2}\left(\xi+
 \frac{1-\eta}{1+\eta}\xi^{-1}\right).
$$
It maps the slit complement conformally onto the exterior of the
closed ellipse with semiaxes $\ell/(1+\eta)$ and $\eta\ell/(1+\eta)$.
The two bank values at $b+\ell x$ are
$b+\ell(x\pm i\eta\sqrt{1-x^2})/(1+\eta)$.
For $\eta=1$ the omitted disk has radius $\ell/2$ and the inverse is
$\phi(w)=w+\ell^2/(4(w-b))$. As $\eta\downarrow0$, the openings tend
uniformly to the identity on the old curve, including both bank values,
and locally with derivatives off $K$.

In the first example we use the round opening and the matched
geodesics of \eqref{fold:geodesic-coordinate}. For the second
example we start with the vertical chords of $\ov\DD$ and bend
them by the map
\begin{equation}\label{m2:bend}
 (u,v)\longmapsto \left(u+\tfrac9{10}v(1-u^2-v^2),v\right).
\end{equation}
This map fixes the boundary pointwise. Its horizontal derivative
$1-\tfrac95uv$ is at least $1/10$, so it is a diffeomorphism of the
closed disk. The real affine map
$$
 (u,v)\longmapsto b+\frac{\ell}{1+\eta}(u+i\eta v)
$$
takes the bent leaves to a matched foliation of the ellipse.
In particular, every nondegenerate leaf is transverse to the banks.

\begin{lem}[Finite search]
\label{fold:effective}
Given computable finite-stage data, including the parametrized curve,
gate, opening with its boundary values up to both tips, matched
foliation, poles and mark, one can find a finite partition giving
$d_{\rm w}(h_N,h_0)<\eps$ for any prescribed rational $\eps>0$.
One may retain a finite list of distinct interior leaves with
computable parameters and impose further
strict inequalities between computable quantities which hold for all
sufficiently fine partitions.
\end{lem}
\begin{proof}
Subdivide the intervals between the prescribed parameters and the
endpoints. Each candidate is computably parametrized by concatenating
the image of the remaining arc with the finite path of leaves and bank
arcs. In \eqref{fold:ellipse} the square root is computable off the
slit and tends effectively to zero at the tips. Theorem~\ref{welding-comp}
computes the welding and its inverse. Search over successive
subdivisions as in \secref{sec:computability}. Lemma~\ref{fold:convergence}
gives termination.
\end{proof}

\begin{lem}[Fixed poles for thin openings]
\label{fold:phases}
Let $q\in W^0_+$ and fix a boundary mark off $K$. For the openings
\eqref{fold:ellipse} followed by affine maps tending to the identity
as $\eta\downarrow0$, the folded curves approximate the old welding
arbitrarily well in $d_{\rm w}$ with poles fixed at $q,\infty$ and
phases $f_+'(0)>0$, $\lim_{z\to0}zf_-(z)>0$.
First take $\eta$ sufficiently small, then refine any fixed matched
foliation of the corresponding omitted disk.
\end{lem}
\begin{proof}
Write $G_\eta$ for the adjusted opening. For small $\eta$,
$q\in G_\eta(W^0_+)$ and $G_\eta^{-1}(q)\to q$. Start with the old
maps $f_{0,\pm}$ in the prescribed phases and keep the circle coordinates
of the mark fixed while transporting the poles. At fixed $\eta$,
Lemma~\ref{fold:convergence} gives uniform convergence of the marked
weldings and their inverses to the old ones, and local convergence
$f_{N,\pm}\to G_\eta\circ f_{0,\pm}$.

To restore the fixed poles and phases, precompose $f_{N,+}$ with
the disk automorphism taking $0$ to $f_{N,+}^{-1}(q)$ and making
the derivative of the composition positive. For $f_{N,-}$ use the
rotation making the residue positive. The preimages, derivatives and
residues converge to the corresponding data of $G_\eta\circ f_{0,\pm}$.
As $\eta\downarrow0$ these in turn tend to the original data. Thus
in this iterated limit both automorphisms and their inverses tend
uniformly to the identity on $\ov\DD$. The conclusion follows by
composing the marked weldings with these changes of coordinates.
\end{proof}

\subsection{Separated gates and the geometric limit}
\label{sec:gate-assembly}

\subsubsection{The initial configuration and normalization}

Fix a computably parametrized Jordan polygon whose boundary agrees
with the real line in a neighbourhood of $[0,1]$. Choose a computable
interior pole $q$ away from this edge. Put
\begin{equation}
\label{gate:sites}
 p_*=0,\qquad t_n=c_n=2^{-n},\qquad
 r_n=a t_n^2,\qquad V_n=D(c_n,100r_n),\quad n\ge1.
\end{equation}
Here $a>0$ is a sufficiently small fixed rational, at most $2^{-20}$.
Use the material gates $K_n^0=[t_n-r_n,t_n+r_n]$, with straight
enlargements $E_n^0=[t_n-40r_n,t_n+40r_n]$. Write $\Gamma_0$
for the polygon. Take $a$ so small that in each $\ov V_n$ the polygon
coincides with the real line.

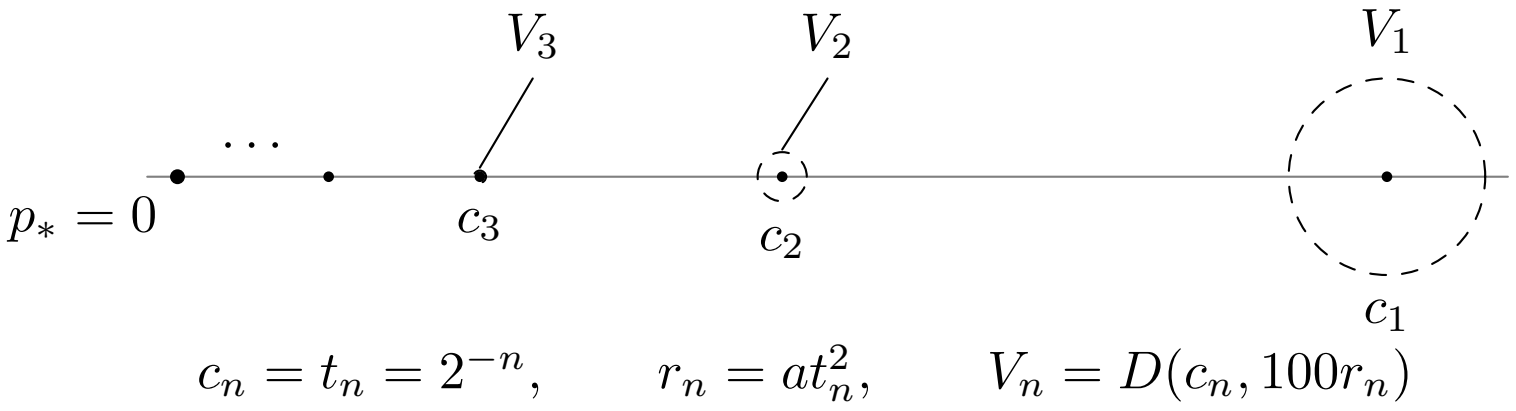
\begin{figure}[tbp]
\centering
\begin{tikzpicture}[x=1cm,y=1cm,font=\small,line cap=round]
  \draw[gray] (-0.2,0)--(8.8,0);
  \fill (0,0) circle (1.4pt);
  \node[below left] at (0,0) {$p_*=0$};
  \foreach \n/\tt/\rr in {1/0.5/0.65,2/0.25/0.1625,3/0.125/0.040625,4/0.0625/0.010156} {
    \pgfmathsetmacro{\xx}{16*\tt}
    \coordinate (c\n) at (\xx,0);
    \draw[dashed] (c\n) circle (\rr);
    \fill (c\n) circle (1pt);
  }
  \node[below] at (8,-0.68) {$c_1$};
  \node[above] at (8,0.68) {$V_1$};
  \draw[thin] (4,0.18)--(4.30,0.65);
  \node[above] at (4.30,0.65) {$V_2$};
  \node[below] at (4,-0.20) {$c_2$};
  \draw[thin] (2.0,0.06)--(2.35,0.65);
  \node[above] at (2.35,0.65) {$V_3$};
  \node[below] at (2.0,-0.08) {$c_3$};
  \node at (0.52,0.20) {$\cdots$};
  \node[align=center] at (4.15,-1.30)
    {$c_n=t_n=2^{-n},\qquad r_n=a t_n^2,\qquad V_n=D(c_n,100r_n)$};
\end{tikzpicture}
\caption{The gates accumulate at $p_*$ with sizes proportional to the
square of their distance from $p_*$. The disks $V_n$ are shown in
their initial positions, with radii enlarged for visibility.}
\label{fig:separated-sites}
\end{figure}

Activate each site at most once, in any order. At a current gate
$K_m=[b_m-\ell,b_m+\ell]$ use the opening \eqref{fold:ellipse}
translated to fix $p_*=0$,
\begin{equation}
\label{gate:normalization}
 G(z)=V_\eta(z)-V_\eta(0).
\end{equation}
Translate the omitted disk and its folds by the same amount.
On the gate parameter interval choose a homeomorphic parametrization
of the folded path in the order of traversal, computably at every
finite stage of our constructions as in \lemref{fold:effective}. Elsewhere compose the
old parametrization with $G$. We call the resulting parametrizations
$\gamma_s$ \emph{compatible}. A material point $x=\gamma_0(t)$
has position $z_s(x)=\gamma_s(t)$ at stage $s$.

\begin{lem}[Straight gates]\label{m1e:real}
Inactive gates and their straight enlargements remain real intervals.
\end{lem}
\begin{proof}
The opening commutes with conjugation and is increasing on both real
rays outside the slit. The translation is real.
\end{proof}

\begin{lem}[Interaction estimates]\label{gate:interaction}
For small $a$ the opening at $m$ moves each material point by at most
$6r_m$, and $|z_s(x)-x|\le Ca|x|$ at every stage. The compositions of
the other openings on $V_n$ before the activation of $n$, and on the
omitted disk and its folds thereafter, change distances by factors
$1+O(a^2)$, in particular between $1/2$ and $2$. Just before activation
the gate has half-length $(1+O(a^2))r_n$ and the old curve is real
in $D(b_n,69r_n)$. The estimates are uniform in the order of activation,
$\eta$ and the choice of folds.
\end{lem}
\begin{proof}
Write $z=b_m+\ell(\xi_z+\xi_z^{-1})/2$, $|\xi_z|>1$, and
$\lambda=(1-\eta)/(1+\eta)$. By \eqref{fold:ellipse},
\begin{equation}
\label{gate:quotient}
 |V_\eta(z)-z|\le\ell,\qquad
 \frac{G(z)-G(w)}{z-w}
 =\frac{1-\lambda/(\xi_z\xi_w)}{1-1/(\xi_z\xi_w)}.
\end{equation}
If $\ell\le2r_m$ and $|z-b_m|,|w-b_m|\ge c t_m$ for a fixed $c>0$,
the quotient is $1+O(a^2t_m^2)$, since $|\xi_z|\ge |z-b_m|/\ell$.
Every point moves by at most $3\ell$, including those on the gate,
since the omitted ellipse has semiaxes at most $\ell$ and the
translation has length at most $\ell$.

We prove by induction that $|z_s(x)-x|\le |x|/10$ and that all
inactive half-lengths are at most $2r_n$. Track also the points of
$\ov V_n$ by the same openings up to activation, using the first
bound for these points as well. Suppose both bounds hold through the
preceding stage. At each step so far, including the present one, the
active midpoint satisfies $|b_m-t_m|\le 0.11t_m$ by the estimates
on the endpoints. For fixed $x\ne0$ there are at most three indices
with $|x|/2\le t_m\le2|x|$. The corresponding displacements sum to
$O(a)|x|$. At every other step the current position of $x$ is at
distance at least $ct_m$ from $b_m$. Taking $w=0$ in
\eqref{gate:quotient} and using $G(0)=0$ bounds the total displacement
at these steps by $Ca^2|x|\sum_m t_m^2$. This proves the stronger
bound $Ca|x|$.

For $m\ne n$, $|t_m-t_n|\ge\max(t_m,t_n)/2$. Thus every point of
the transported $\ov V_n$ before activation is at distance at least
$c\max(t_m,t_n)$ from the active midpoint $b_m$. Multiplication of
\eqref{gate:quotient} gives $1+O(a^2)$ for all difference quotients
on $\ov V_n$, since $\sum_m t_m^2=1/3$. In particular the inactive
half-lengths are $(1+O(a^2))r_n$, closing the induction. At activation
the translated omitted disk lies within $4r_n$ of $b_n$. Since
$|b_n-t_n|\le Ca t_n$, the displacement induction for its points
can start here, using $t_n$ as reference point and an initial error
$O(a)t_n$. They therefore stay within $O(a)t_n$ of $t_n$, so the
same separation and product estimates apply thereafter.

The image of $t_n$ differs from the midpoint $b_n$ by $O(a^2 r_n)$
by the difference quotient estimate. The transported circle of
initial radius $70r_n$ about $t_n$ therefore surrounds
$D(b_n,69r_n)$. Other openings are univalent on and inside this
circle and place their folds outside its image. The old curve inside
remains real by the argument of \lemref{m1e:real}.
\end{proof}

Each opening moves the transported interior pole by $O(a^2t_m^2)$.
Indeed, on a fixed small disk about the initial pole, away from
$[0,1]$, apply \eqref{gate:quotient} with $w=0$. The sum of the
bounds keeps the pole in that disk if $a$ is small. Since the curves
move by at most $6\sum_m r_m=2a$ in all, the fixed and transported
poles stay a positive distance from the curves.

\subsubsection{The Jordan property}

\begin{lem}[Geometric limit]
\label{gate:jordan}
In both constructions the compatible maps $\gamma_s$ converge
uniformly to a homeomorphism $\gamma:S^1\to\Gamma$.
Every compact subarc of $\Gamma$ omitting $p_*$ is a conformal image
of a finite-stage arc and has finite length. In particular $\Gamma$
has $\sigma$-finite length and is conformally removable.
The finite-stage weldings converge in $d_{\rm w}$ to the welding
of $\Gamma$, both for transported poles and a boundary mark and
for fixed admissible poles and prescribed phases.
\end{lem}
\begin{proof}
Uniform convergence follows from \lemref{gate:interaction} and
$\sum_m r_m=a/3$. For two distinct material points only finitely
many activations are exceptional for either point in the proof of \lemref{gate:interaction}.
After the last such activation the distance ratios have a positive
product by \eqref{gate:quotient}. This also holds when
one point is $0$, which is fixed, so the limit is injective.

Let $J$ be a compact parameter arc with $0\notin\gamma_0(J)$ and put
$d=\dist(0,\gamma_0(J))$. The images $\gamma_s(J)$ stay outside
$D(0,3d/4)$. After a sufficiently late stage all subsequent gates
lie in $D(0,d/4)$ and the remaining displacement bound is less than
$d/8$. On $\{|z|>d/2\}$ the remaining compositions are therefore
univalent and converge locally uniformly. Their limit is univalent
by \eqref{gate:quotient}, which bounds the product of the distance
ratios away from zero. Hence $\gamma(J)$ is the conformal image of
a rectifiable finite-stage arc. Exhausting the punctured parameter
circle by such arcs gives $\sigma$-finite length and removability
by \cite[Corollary~5.2]{You}.

The poles converge and stay away from the boundary by the estimates
following \lemref{gate:interaction}, and the mark $p_*$ is fixed.
The assertion about the weldings follows from \remref{jm:dependence}.
\end{proof}

\subsubsection{Long returns and local connectivity}

Let $\cA\subset\NN_{\ge1}$ be computably enumerable relative to $X$.
Enumerate it with at most one new element per stage, activating gate
$n$ when $n$ appears and leaving the curve unchanged at empty stages.
In both examples we will arrange that a late activation forces a
long arc to return very close to its starting point.

\begin{lem}\label{gate:deadline}
Suppose the compatible parametrizations $\gamma_s$ are uniformly
$X$-computable in $s$. Then $\gamma$ is computable relative to
$X\oplus\cA$. Suppose further that for an $X$-computable sequence
$\ell_n>0$, whenever $n$ enters $\cA$ at stage $s$ there are two
points of $\Gamma$ at distance less than $2^{-s}$ with both joining
arcs of diameter greater than $\ell_n$.
For every oracle $Y\ge_T X$ the following are equivalent.
\begin{enumerate}
\item $\cA\le_T Y$.
\item Some M\"obius image of $\Gamma$ has a $Y$-computable
homeomorphic parametrization.
\item Some M\"obius image of $\Gamma$ has a $Y$-computable modulus
of local connectivity.
\end{enumerate}
\end{lem}
\begin{proof}
With $X\oplus\cA$ we can wait until all members of $\cA$ up to $N$
have appeared. By \lemref{gate:interaction} the remaining uniform
error is at most $6\sum_{m>N}r_m$. This proves the first assertion
and $(1)\Rightarrow(2)$. The implication $(2)\Rightarrow(3)$ follows
from effective uniform continuity of a parametrization and its inverse.

Use an integer modulus $g:\NN\to\NN$ with the convention
\begin{equation}
\label{m2:lc}
 |x-y|<2^{-g(k)}
 \ \Longrightarrow\
 \text{some connected subset containing $x,y$ has diameter $<2^{-k}$.}
\end{equation}
In the spherical metric take $2^b$ bounding the Lipschitz constants
of a fixed M\"obius map and its inverse. A modulus $g$ on the image
gives $k\mapsto g(k+b)+b$ on the original curve. The same argument
compares the spherical and Euclidean metrics on a bounded curve.
The integer bounds are fixed constants, so no computability of the
M\"obius map is needed.

Thus (3) gives a $Y$-computable $g$ on $\Gamma$. Choose $k_n$ with
$2^{-k_n}<\ell_n$ effectively in $X$. If $n$ enters at a stage
$s>g(k_n)$, the two points contradict \eqref{m2:lc}, since every
connected subset of a Jordan curve containing them contains one
of their joining arcs. Consequently
$$
 n\in\cA\quad\Longleftrightarrow\quad
 n\text{ appears by stage }g(k_n).
$$
This gives (1), as in \cite[Section~6.4]{Binder_Rojas_Yampolsky_2014}.
\end{proof}

\subsubsection{Local regularity}

\begin{prop}\label{gate:local-qs}
Each limit curve in \lemref{gate:jordan} is locally a regular
analytic arc except at countably many points. For every welding
$h=u^{-1}\circ v$ of either curve, the maps $h$ and $h^{-1}$ are absolutely continuous.
They are locally quasisymmetric off $v^{-1}(p_*)$ and $u^{-1}(p_*)$,
respectively.
\end{prop}
\begin{proof}
Away from $p_*$ the curve is locally a conformal image of a
finite-stage arc. These arcs are piecewise regular analytic without
cusps. The geodesics meet the circular banks orthogonally. In the
ellipse the diffeomorphism \eqref{m2:bend} preserves transversality
of the leaves to the banks. At the slit tips the outside arc meets
the bank at right angles. Thus, except at countably many points,
$\Gamma$ is locally a regular analytic arc. By Schwarz reflection
both welding directions are real analytic there in their respective
circle coordinates. The exceptional sets are countable, so both
maps take sets of length zero to sets of length zero. Monotonicity
gives absolute continuity.

At any point other than $p_*$ choose a small disk meeting $\Gamma$
in a single arc transverse to the bounding circle at both endpoints.
Complete the arc by one of the two circular arcs. The resulting
piecewise smooth Jordan curve without cusps satisfies Ahlfors'
three-point condition, so its welding is quasisymmetric
\cite{LehtoVirtanen1973}. Match the two sides locally and denote
the auxiliary Riemann maps by $\tilde f_\pm$. On the common open
arc the changes of disk coordinates $f_\pm^{-1}\circ\tilde f_\pm$
extend across the circle by Schwarz reflection. They are locally
injective since the reflected and original interiors map to opposite
sides of the circle and the boundary values are injective. Hence
on smaller arcs the changes are bi-Lipschitz, giving the asserted
local quasisymmetry.
\end{proof}

\section{A computable welding with no computable compact realization}
\label{sec:m1}

The two middle leaves of each fold give the long return needed
in \lemref{gate:deadline}. To apply \thmref{energy:main} we estimate
the contribution of each replacement to the two Douglas energies,
uniformly in the number of leaves.

\begin{thm}\label{m1:strong}
Fix an oracle $X$. There is an $X$-computable Jordan welding $h$ whose
realizing curve $\Gamma$ has $\sigma$-finite length and is conformally
removable, while no M\"obius image of $\Gamma$ is an $X$-computable
compact set. Both $\cD(h)$ and $\cD(h^{-1})$ are finite. Writing
$c(z)=\bar z$, each of the increasing maps $h\circ c$ and
$(h\circ c)^{-1}$ has a locally quasiconformal disk extension with
integrable distortion and pointwise Lehto divergence at every point
of the circle. Both extensions admit uniform Lehto gauges, but neither
admits an $X$-computable one.

The construction may start from any $X$-computable Jordan polygon,
with a chosen edge, an $X$-computable interior pole and an
$X$-computable mark in the relative interior of the edge.
The curve can be kept arbitrarily close to the polygon in
Fr\'echet distance, and the marked welding and its inverse arbitrarily
close to the initial ones, both uniformly and in $H^{1/2}$.
\end{thm}

\subsection{Rectangular folds}
After a computable similarity, the chosen edge contains a fixed
neighbourhood of $[0,1]$, and the mark is $p_*=0$.
Use the gates and enlargements of \eqref{gate:sites}, with
sufficiently small rational $a>0$. Transport the interior pole
$p_0$ and the exterior pole $\infty$, and choose the phases so
that both boundary maps take $1$ to the mark. Constants may
depend on the polygon, poles and fixed ratios defining the patches
and collars. They are independent of the site, activation order,
enumeration time and mesh.

Let $\cA\subset\NN_{\ge1}$ be computably enumerable relative to $X$
but not $X$-computable. Enumerate $\cA$ relative to $X$ with at most
one new index per stage, activating its site when it appears.

Rescale the omitted round disk to $\DD$, with attachments $-1,1$. In
the coordinate $\zeta=\log T(w)$ of \eqref{fold:geodesic-coordinate},
where $T(w)=(1+w)/(1-w)$, choose the leaves
$$
 u=-L+j\Delta,\qquad 0\le j\le 2L/\Delta,
 \qquad 2L/\Delta\ \text{odd}.
$$
Starting on the lower bank, traverse the first leaf upwards and
alternate directions. Both terminal tails lie on the lower bank.
The interior fingers are rectangles of width $\Delta$ and height
$\pi$, with boundary angles $\pi/2$ and $3\pi/2$.

Suppose site $n$ is activated at stage $s$. Require $\Delta\le2^{-s-2}$.
Take the endpoints of the two middle leaves $u=\pm\Delta/2$ on
the bank opposite their common connector (\figref{fig:obstructions}(a)).
The bank values in the unit disk are $\tanh u\pm i\operatorname{sech}u$.
Thus if $R$ is the radius of the opened disk, the distance between
the two chosen points and the span of either leaf are respectively
\begin{equation}\label{m1:return}
 2R\tanh(\Delta/2)\le R\Delta,\qquad 2R\operatorname{sech}(\Delta/2).
\end{equation}
One joining arc traverses both leaves. The other contains the two
attachment points, at distance $2R$ from one another.
By \lemref{gate:interaction}, $R=(1+O(a^2))r_n/2$ and subsequent
openings change distances on the replacement by factors between
$1/2$ and $2$. In the limit the distance is less than $2^{-s}$
and both arcs have diameter greater than $r_n/16$.

\subsubsection{The two patches}
Write $I_\pm=f_{\rm old,\pm}^{-1}(K_n)$ for the two circle intervals
of the active gate. Choose common outer and inner
physical patches with material endpoints $t_n\pm8r_n$ and
$t_n\pm4r_n$, transported while site $n$ is inactive. Their intervals
in harmonic coordinates are $J_\pm$ and $J_\pm^{\rm in}$. Both
pairs correspond under $h_{\rm old}$. We call the intervals between
the inner and outer endpoints the buffers.

We estimate the energy of the correspondence on the outer patch
after folding.

\subsubsection{Coordinates on the two sides}
On the lower face choose the logarithm with $\operatorname{Im}\zeta=-\pi/2$
on the bank and $-\pi$ on the outside real rays, and put
$z=\zeta+i\pi/2=u+iy$.
On the upper face the corresponding values are $\pi/2,\pi$, and
reflection gives $z=\ov\zeta+i\pi/2$.
Near the left and right endpoints we use $q=e^{\zeta+L}$ and
$q=e^{L-\ov\zeta}$, respectively.

Write $r=r_n$. In the $z$ coordinate let $D_0$ be the image of
the opened domain on the chosen side and $D$ that of the folded
domain on the same side. In $|u|<L$ we adjoin to $D_0$ alternating
fingers of width $\Delta$ and height $H_+=\pi$. Their mouths start
at $u=-L+2j\Delta$ on the lower face and at $u=-L+(2j+1)\Delta$
on the reflected upper face.

Fix $\eta>0$, $H_->2\eta$ and $P>0$. We assume that
$$
 \{-2\eta<y<0\}\subset D_0\subset\{y<0\},\qquad
 D_0\subset D\subset\{-H_-<y<H_+\},
$$
and that $D$ agrees with $D_0$ below $y=-\eta$. The pole satisfies
$|u|\le P$, $y<-\eta$ and stays outside the enlarged neighbourhoods
of the boundary used below. Take $0<\Delta<\Delta_0<\min(\eta,H_+)/100$.
The constants in the estimates are independent of $r,L,\Delta$.

A unit consists of an upward leaf, its upper connector, a downward
leaf and the following lower connector, both connectors of length
$\Delta$. It contains a retained bank connector on each face.
Write $u_j$ for the midpoint of the horizontal projection of the
$j$th unit. An interior block consists of one or two consecutive
units with at least two more units available at each end.

In the left $q$ coordinate the lower bank lies on the negative
imaginary ray and the outside real ray on the negative real ray.
A terminal block follows $[-b,0]$, then $[0,-i]$, then a fixed
number of units starting with the leaf
$\{|q|=1,\ \operatorname{Re}q\ge0\}$, where $b>1$ is fixed.
At the right endpoint use the reflected block. We allow enlargements
by a fixed number of units and a fixed logarithmic length on the
real ray.

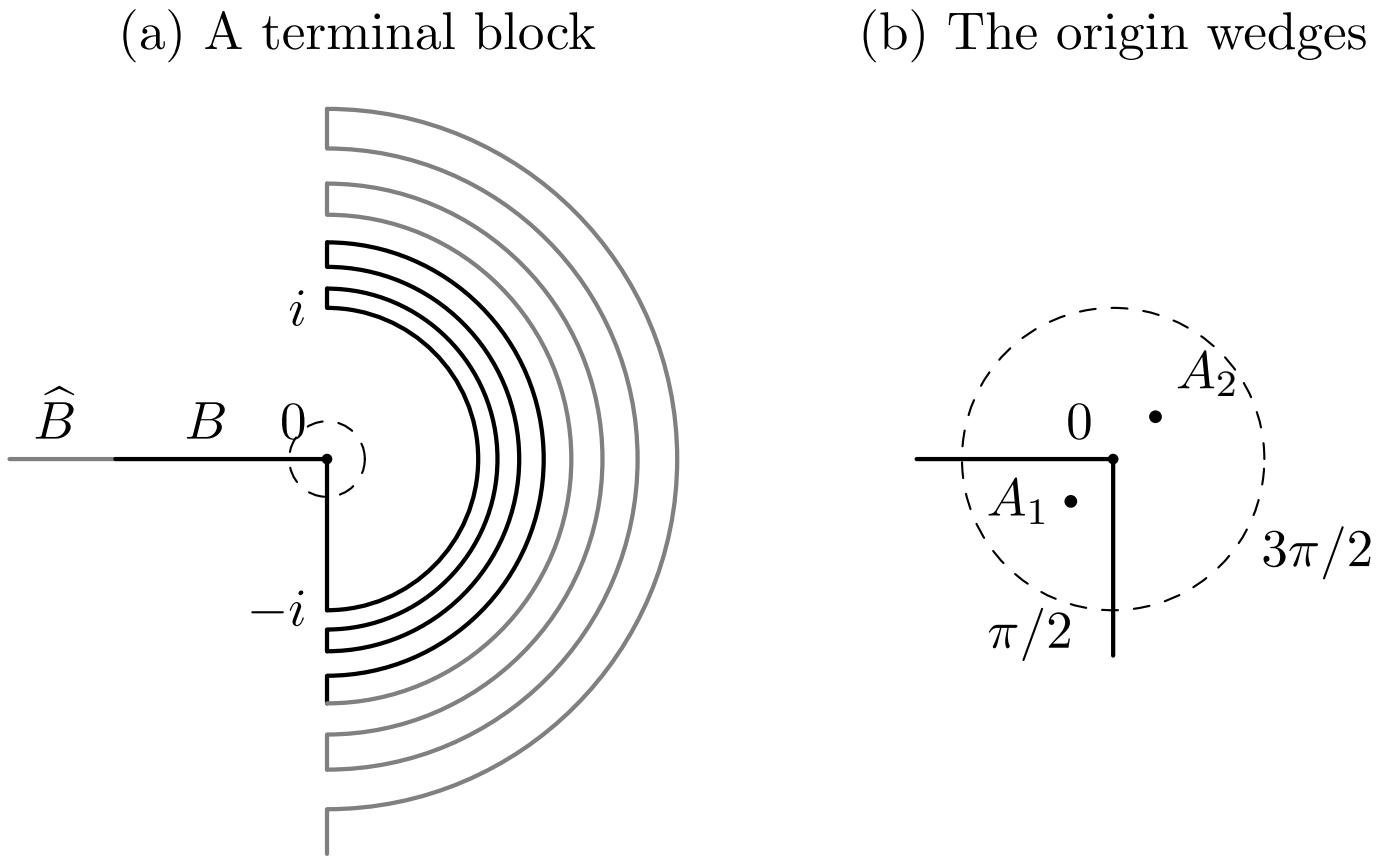
\begin{figure}[tbp]
\centering
\begin{tikzpicture}[x=1cm,y=1cm,font=\small,line cap=round,line join=round]
  \begin{scope}[shift={(2.3,0)}]
    \draw[thick,gray] (-2.1,0)--(-1.4,0);
    \draw[thick] (-1.4,0)--(0,0)--(0,-1);
    \foreach \j in {0,...,7} {
      \pgfmathsetmacro{\rr}{exp(0.12*\j)}
      \pgfmathsetmacro{\rrnext}{exp(0.12*(\j+1))}
      \ifnum\j<4\def\terminalcolor{black}\else\def\terminalcolor{gray}\fi
      \ifodd\j
        \draw[thick,draw=\terminalcolor] (0,\rr)
          arc[start angle=90,end angle=-90,radius=\rr]
          --(0,-\rrnext);
      \else
        \draw[thick,draw=\terminalcolor] (0,-\rr)
          arc[start angle=-90,end angle=90,radius=\rr]
          --(0,\rrnext);
      \fi
    }
    \draw[dashed] (0,0) circle (0.25);
    \fill (0,0) circle (1pt);
    \node[above left] at (0,0) {$0$};
    \node[left] at (0,-1) {$-i$};
    \node[left] at (0,1) {$i$};
    \node[above] at (-0.8,0) {$B$};
    \node[above] at (-1.8,0) {$\widehat B$};
    \node at (0.2,2.8) {(a) A terminal block};
  \end{scope}
  \begin{scope}[shift={(7.5,0)}]
    \draw[thick] (-1.3,0)--(0,0)--(0,-1.3);
    \draw[dashed] (0,0) circle (1);
    \fill (0,0) circle (1pt);
    \node[above left] at (0,0) {$0$};
    \fill (-0.28,-0.28) circle (1.2pt);
    \node[left] at (-0.28,-0.28) {$A_1$};
    \fill (0.28,0.28) circle (1.2pt);
    \node[above right] at (0.28,0.28) {$A_2$};
    \node at (-0.55,-1.16) {$\pi/2$};
    \node at (1.35,-0.62) {$3\pi/2$};
    \node at (0,2.8) {(b) The origin wedges};
  \end{scope}
\end{tikzpicture}
\caption{A terminal block $B$ in the $q$ coordinate, with its enlargement $\widehat B$
in grey. Inside the dashed circle the two straight boundary rays
separate the wedges containing the reference points $A_1$ and $A_2$. The mesh is
enlarged for visibility.}
\label{fig:terminal-blocks}
\end{figure}

\subsection{Two elementary energy bounds}
For an increasing function $f$ on $I=[0,T]$ write
$$
 \cE_I(f)=\iint_{I^2}
 \frac{|f(s)-f(t)|^2}{|s-t|^2}\,ds\,dt,\qquad
 m_f(t)=\sup_{0\le x\le T-t}(f(x+t)-f(x)).
$$
\begin{lem}\label{m1e:holder}
If $f(T)-f(0)=\sigma$, then
$$
 \cE_I(f)\le2\sigma\int_0^T m_f(t)\,\frac{dt}{t}.
$$
In particular, for $m_f(t)\le \sigma L(t/T)^\gamma$,
$L\ge1$, $\gamma>0$, we have
$\cE_I(f)\le 2\sigma^2(1+\log L)/\gamma$.
\end{lem}
\begin{proof}
Monotonicity gives
$\int_0^{T-t}(f(x+t)-f(x))\,dx\le\sigma t$.
Bound one factor in the squared increment by $m_f(t)$ and integrate
against $2\,dt/t^2$. For the last assertion split the integral at
$TL^{-1/\gamma}$ and use $m_f\le\sigma$ above this point.
\end{proof}

\begin{lem}[Sewing supported changes]\label{m1e:sew}
Let $w$ be a periodic function supported on disjoint intervals
$I_n$ of $\RR/\mathbb Z$. Then
$$
 [w]_{H^{1/2}}^2\le C\sum_n\left(
 \iint_{I_n^2}\frac{|w(x)-w(y)|^2}{|x-y|^2}\,dx\,dy
 +\int_{I_n}\frac{|w(x)|^2}{\dist(x,\partial I_n)}\,dx
 \right),
$$
where we use circular distance.
\end{lem}
\begin{proof}
For pairs outside $\bigcup_n I_n^2$ we use
$|w(x)-w(y)|^2\le2|w(x)|^2+2|w(y)|^2$. For $x\in I_n$ the integral
of the kernel over the complement of $I_n$ is at most
$C/\dist(x,\partial I_n)$. The first term accounts for pairs
in the same interval.
\end{proof}

\subsection{Uniform energy of a rectangular site}\label{m1e:energy}
\begin{lem}[Comparison on a block]\label{m1e:terminal-block}
Let $B$ be an interior or a terminal block. For either harmonic
measure $\mu$, put $\nu_B=\mu|_B/\mu(B)$. Let $d$ be the arclength of
a subarc $S\subset B$ in the $z$ coordinate for interior blocks
and the $q$ coordinate for terminal blocks. Then
\begin{equation}\label{m1e:terminal-flux}
 e^{-C/\Delta}\min\{d^2,1\}\le\nu_B(S)\le
 \min\{1,e^{C/\Delta}d^{2/3}\}.
\end{equation}
Consequently the two normalized measures on $B$ satisfy
\begin{equation}\label{m1e:terminal-holder}
 \nu_{B,\mp}(S)\le
 \min\{1,e^{C/\Delta}\nu_{B,\pm}(S)^{1/3}\}.
\end{equation}
The constants are independent of $r$, $L$ and $\Delta$ for $L\ge L_0$.
\end{lem}
\begin{proof}
Let $U$ be the Green function with the prescribed pole on the chosen
face. We use the normal derivative formula for harmonic measure
\cite[Lemma~II.2.4 and Corollary~II.2.6]{GM}. Both types of block
have bounded length and a bounded number of vertices.

On a terminal block the two faces in $|q|<1/4$ are wedges of angles
$\pi/2$ and $3\pi/2$. The pole has $|q|\asymp e^L$. Choose $A$ on
the bisector at a fixed radius less than $1/4$. For a wedge of angle
$\theta$ the half-disk Poisson kernel in the coordinate $q^{\pi/\theta}$,
after rotation, gives on either ray near zero
$$
 \frac{d\mu}{ds}\asymp U(A)s^{\pi/\theta-1},
$$
where $s$ is distance from zero. In particular, a fixed subinterval
of the ray has mass comparable to $U(A)$.

Away from a smaller fixed disk about zero the local logarithm
straightens the leaves and connectors with bounded distortion of
lengths. On an interior block they are straight to begin with.
Here choose $A$ at distance $c\Delta$ from the middle of a leaf.
On either type of block the gaps are at least $c\Delta$. Use flat
and corner neighbourhoods of radius $c\Delta$ and estimate the
density on smaller concentric neighbourhoods. If $A'$ is a reference
point at distance comparable to $\Delta$ from the boundary, the
half-disk estimate gives density comparable to $U(A')/\Delta$ on a
flat piece. At a corner there is the additional factor
$(s/\Delta)^{\pi/\theta-1}$, with $s$ measured from the vertex.
In particular, on an interior block an arc of length $c\Delta$
opposite $A$ has mass comparable to $U(A)$.

On each face one can join $A'$ to $A$ along the middle of a finger
and the bank collar, continuing into the wedge for a terminal block.
These paths have bounded length and clearance at least $c\Delta$.
Thus $O(1/\Delta)$ Harnack balls compare $U(A')$ and $U(A)$ within
a factor $e^{C/\Delta}$. Let $\rho$ be the minimum of one and the
arclength to the nearest vertex. Absorbing powers of $\Delta$ into
the exponential, we obtain almost everywhere on $B$
$$
 e^{-C/\Delta}U(A)\rho
 \le\frac{d\mu}{ds}\le
 e^{C/\Delta}U(A)\rho^{-1/3}.
$$
For $d\le1$, discarding intervals of radius $cd$ about the vertices
gives $\int_S\rho\,ds\ge cd^2$. Integrating the singularities gives
$\int_S\rho^{-1/3}\,ds\le Cd^{2/3}$. Also
$cU(A)\le\mu(B)\le e^{C/\Delta}U(A)$ by the reference arcs and the
upper bound. This proves \eqref{m1e:terminal-flux} for $d\le1$.
For $d>1$ use a unit-length subarc for the lower bound and total
mass for the upper bound. Eliminating $d$ between the two faces
gives \eqref{m1e:terminal-holder}.
\end{proof}

On each face let $\omega_{\rm bank}$ and $\omega_{\rm old,R}$ be
the restrictions of harmonic measure in $D_0$ to the bank and to
the two outside real rays in the patch, respectively. In the $u$
coordinate we will assume that
\begin{equation}\label{m1e:bank}
 d\omega_{\rm bank}\asymp r_n\operatorname{sech}^2u\,du,
 \qquad
 d\omega_{\rm old,R}\asymp r_n\operatorname{csch}^2u\,du,
 \qquad \omega_{\rm bank}(\RR)\asymp r_n.
\end{equation}

Divide the part of each real ray between the terminal block and
the end of the patch into intervals of logarithmic length between
$\delta$ and $2\delta$, with $\delta>0$ fixed and small.
By a collar of such an interval we mean a neighbourhood of fixed
width missing the poles and meeting the boundary only along the ray.

\begin{prop}[Uniform local energy]\label{m1e:site}
Choose $r_0<1$ so that both angular patch lengths are less than
$1/2$ for $r<r_0$.
Consider a rectangular fold as above, with $0<r<r_0$ and
$0<\Delta<\Delta_0<\min(\eta,H_+)/100$. On each face assume the following.
\begin{enumerate}
\item The open strip $-2\eta<y<0$ lies in $D_0\subset\{y<0\}$.
We have $D_0\subset D\subset\{-H_-<y<H_+\}$, and $D$ agrees
with $D_0$ below $y=-\eta$.
\item The pole satisfies $|u|\le P$, $y<-\eta$ and stays outside
the enlarged neighbourhoods used in the block and ray estimates.
\item On the straight enlargement the old physical harmonic density
is bounded above and below by fixed positive constants.
The estimates \eqref{m1e:bank} and the collar bounds on the rays
hold. The folded patch has harmonic measure at most $C_0r$.
\end{enumerate}
For sufficiently small $\Delta_0$ there are constants $c,C>0$ and an
integer $K$, depending only on these
fixed bounds and the patch geometry, such that the following holds
whenever $2L/\Delta$ is odd and
\begin{equation}\label{m1e:cutoff}
 K\bigl(1+\log(1/\Delta)\bigr)<L.
\end{equation}
For either source face, let $\varphi:I\to J$ be the increasing
harmonic-measure correspondence on the paired patch. Then
\begin{equation}\label{m1e:target}
 cr^2\le
 \iint_{\substack{s,t\in I\\ |s-t|\le Cr\Delta}}
 \frac{|\varphi(s)-\varphi(t)|^2}{|s-t|^2}\,ds\,dt
 \le\cE_I(\varphi)\le Cr^2 .
\end{equation}
The bounds hold, with a change of constants, after uniformly
bi-Lipschitz increasing changes of the two angular coordinates.
\end{prop}
\begin{proof}
\emph{Harmonic measure of the ends.}
Stop Brownian motion from the pole $p$ at its first hit on
$\ell=\{y=-\eta\}$ before exit. Its subprobability law $\nu$ is
the same in $D$ and $D_0$. From $(u,-\eta)$ the probability of
hitting the old bank within horizontal distance one before leaving
the collar is bounded below. Indeed, one may stop on the boundary
of the rectangle $(u-1,u+1)\times(-2\eta,0)$.
The strong Markov property in $D_0$ and \eqref{m1e:bank} give
$$
 \nu(\ell)\le Cr,\qquad
 \nu\{|u|>U\}\le Cr e^{-2U}\qquad(U\ge1).
$$

In a strip of height $H$ with midline $y=m$, the probability of
travelling horizontal distance $d$ from $u_0$ before exit is at
most $Ce^{-\lambda d}$, where $\lambda=\pi/(2H)$. Use the harmonic
majorant
$$
 \sqrt{2}\cos(\lambda(y-m))
 \frac{\cosh(\lambda(u-u_0))}{\cosh(\lambda d)}.
$$
A path exiting on the patch at $|u|>U$ after hitting $\ell$ either
first hits it at $|u|>U/2$ or travels at least $U/2$ horizontally
in the strip containing $D$. Exits before hitting $\ell$ are on
the old rays and their mass is bounded by \eqref{m1e:bank}.
Using the patch mass bound for small $U$, we obtain on either face
\begin{equation}\label{m1e:tail}
 \omega_D^p\{\text{points of the patch with }|u|>U\}
 \le Cr e^{-cU}\qquad(U\ge0).
\end{equation}

\emph{Mass of a unit.}
Continue the fingers periodically in both directions with the same
mouths and height $H_+$, and take the full lower half-plane below
them. In this domain let $v_j$ be harmonic measure of the $j$th
period, consisting of the two walls of a finger, its top and the
following gap. For $z\in\ell$ and $|2m\Delta|\le\eta/4$, periodicity
and Harnack's inequality in $B(z,\eta/2)$ give
$$
 v_{j-m}(z)=v_j(z+2m\Delta)\ge c v_j(z).
$$
Summing over $m$ gives $v_j(z)\le C\Delta$. An interior unit lies in at most
two periods on either face. Until reaching $u=\pm L$ or exiting $D$,
a path starting in $D\cap\{|u|<L\}$ stays in the periodic domain.
From $\ell$ with $|u|\le L/2$ the probability of reaching either
cut before exit is at most $Ce^{-cL}$ by the strip estimate.
Integration against $\nu$, using its tail outside $|u|\le L/2$,
bounds each interior unit's mass by $Cr(\Delta+e^{-cL})$.
Each terminal block lies in
$|u|\ge L-C$ and has mass at most $Cr e^{-cL}$ by \eqref{m1e:tail}.
Choose $K$ in \eqref{m1e:cutoff} so that $e^{-cL}\le\Delta$.
On each face a unit also contains a retained bank connector. Thus by
domain monotonicity and \eqref{m1e:bank},
\begin{equation}\label{m1e:periodmass}
 cr\Delta e^{-C|u_j|}\le\omega_D^p(\text{unit }j)\le Cr\Delta .
\end{equation}

\emph{Two bounds on the increments.}
Divide both angular coordinates by $r$. Write $t<1$ for the source
mass of a subarc in these coordinates and $m$ for its target mass.
Cover the patch by two terminal blocks with three units each, the
intervening interior units and the intervals on the two remaining
real rays described above. The overlap is bounded. On a ray interval
the correspondence normalized to unit source and target mass is
uniformly bi-Lipschitz by the flat boundary estimate in the proof of
\lemref{m1e:terminal-block}.

Fix $U>0$. The blocks and ray intervals missing $|u|\le U$ together
have target mass at most $Ce^{-cU}$ by \eqref{m1e:tail}.
For each of the others write $\tau,\sigma$ for its source and target
masses. We have $\tau\ge c\Delta e^{-CU}$ by \eqref{m1e:periodmass}
and the ray estimate in \eqref{m1e:bank}. Since $D_0\subset D$ and the
rays are common boundary arcs, their harmonic measure can only increase.
A terminal block
meeting $|u|\le U$ has $L\le U+C$ and contains a fixed logarithmic
length of real ray at $|u|=L+O(1)$. Its source mass is therefore
at least $ce^{-2L}$. By \eqref{m1e:terminal-holder} and the flat
estimate, the part of our subarc in each such block or interval has
target mass at most $\sigma e^{C/\Delta}(t/\tau)^{1/3}$. Summing
and using $\sum\sigma\le C$, we get
$$
 m\le Ce^{-cU}+Ce^{C/\Delta}(e^{CU}t/\Delta)^{1/3}.
$$
Alternatively, discard both terminal blocks and at most two partially
covered interior units at cost $C\Delta$. For a whole unit meeting $|u|\le U$,
the ratio $\sigma/\tau$ is at most $Ce^{CU}$. By the flat estimate
the same bound holds for any part of a ray interval meeting this strip.
Hence
$$
 m\le C(e^{-cU}+\Delta+e^{CU}t).
$$
Taking $U=\eps\log(1/t)$ for a sufficiently small fixed $\eps>0$
and combining the estimates gives, for some $\beta>0$,
$$
 m\le C\left(t^\beta+\min\{\Delta,e^{C/\Delta}t^\beta\}\right).
$$
The integral of the minimum against $dt/t$ on $(0,1)$ is
$\Delta(1+C/\Delta+\log(1/\Delta))/\beta$. For $t\ge1$ use the
bounded lengths of the rescaled intervals. By \lemref{m1e:holder}
the rescaled energy is bounded. Scaling back gives the upper
bound in \eqref{m1e:target}.

\emph{Energy at small scales.}
Consider the fingers in $|u|<1$ on the source face. In the original
angular coordinates the top of each has target mass at least
$cr\Delta$, being a retained bank connector on the other face.
Its source mass satisfies $\tau\le Cr e^{-c/\Delta}$. Indeed,
to reach the top a path must first hit $\ell$ and then the horizontal
midline of the finger. From this midline it must hit a horizontal
end before either vertical wall, even if it later reenters the
finger. The strip estimate after rotation gives the bound.

Take source intervals of length $b=c_0r\Delta$ immediately on
both sides of each top. For small fixed $c_0$ all these intervals
are disjoint by the lower bound on the intervening retained
connectors in \eqref{m1e:bank}. Across each pair the increment
is at least $cr\Delta$. For sufficiently small $\Delta$ the
contribution is at least
$$
 c(r\Delta)^2\int_0^b\int_0^b\frac{dx\,dy}{(\tau+x+y)^2}
 =c(r\Delta)^2\log\frac{(\tau+b)^2}{\tau(\tau+2b)}
 \ge c' r^2\Delta.
$$
There are $\asymp1/\Delta$ such fingers and all the pairs have
separation at most $Cr\Delta$. This proves the lower bound.
The assertion about changes of coordinates follows by substitution.
\end{proof}

\subsection{Control of the other gates}
We now verify the hypotheses of \propref{m1e:site} at each
activation. As before, $m$ is normalized arclength on $S^1$ and
$|J|=m(J)$.

\begin{prop}[A test at the origin]\label{m1e:search}
Put $\psi_\pm=f_{\rm new,\pm}^{-1}\circ G\circ f_{\rm old,\pm}$
and denote by $J_{\pm,\rm new}$ the intervals corresponding to the
new outer patches. For either sign put
$$
 d_\pm=\dist(I_\pm,S^1\setminus J_\pm^{\rm in}),\qquad
 U_\pm(0)=-\log|\psi_\pm'(0)|,
$$
using Euclidean distance. Given rational $\varepsilon>0$, the test
\begin{equation}\label{m1e:mesh-test}
 2U_\pm(0)<\varepsilon |J_\pm|d_\pm^2
\end{equation}
is semidecidable and succeeds for all sufficiently fine partitions.
It implies
$$
 1\le\psi_\pm'{}_{\rm ang}<1+\varepsilon
 \quad\text{off }J^{\rm in}_\pm,\qquad
 1-\varepsilon<\frac{|J_{\pm,\rm new}|}{|J_\pm|}\le1.
$$
\end{prop}
\begin{proof}
Omit the sign. The old intervals and $\psi'(0)$ are computable
by the proof of \thmref{welding-comp} and Cauchy's formula. By
\lemref{fold:convergence}, $U(0)\to0$. Off $J^{\rm in}$,
\eqref{fold:angular-derivative} gives
$$
 0\le\psi'_{\rm ang}-1\le 2U(0)/d^2<\varepsilon |J|.
$$
Since $\psi$ maps the complement of $J$ onto the complement of
$J_{\rm new}$, integration gives
$$
 0\le |J|-|J_{\rm new}|=
 \int_{S^1\setminus J}(\psi'_{\rm ang}-1)\,dm<\varepsilon |J|.
$$
\end{proof}

\begin{lem}[Uniform geometry and inactive densities]\label{m1e:invariant}
Assume that \eqref{m1e:mesh-test} holds on both sides at all
preceding activations with $0<\varepsilon_s\le2^{-s-12}$.
On each transported inactive interval $E_n^0$ both physical harmonic
densities are bounded above and below by fixed positive constants.
The hypotheses on the geometry and harmonic measures in
\propref{m1e:site} hold uniformly at each opening.
\end{lem}
\begin{proof}
By Lemmas~\ref{m1e:real} and~\ref{gate:interaction} the inactive
enlargements are straight, with pairwise distances changed by factors
$1+O(a^2)$. The old curve is real in the disk of radius $69r_n$
about the current midpoint of the gate.
Let $\theta_{s,\pm}$ be the angular coordinate on the inactive
interval after stage $s$ and put $\rho_{s,\pm}=|d\theta_{s,\pm}/dx|$.
At the activation of $m\ne n$ at stage $s$ we have, in angular coordinates,
$$
 \theta_{s,\pm}(G_m x)
       =\psi_{s,\pm}(\theta_{s-1,\pm}(x)).
$$
Differentiating in absolute angular coordinates gives
\begin{equation}\label{m1e:density-induction}
 \rho_{s,\pm}(G_mx)G_m'(x)
       =\psi_{s,\pm}'{}_{\rm ang}(\theta_{s-1,\pm}(x))
           \rho_{s-1,\pm}(x).
\end{equation}
The whole inactive enlargement is outside the other site's inner
patch. By \propref{m1e:search} the angular factor is between
$1$ and $1+\varepsilon_s$, where $\sum_s\varepsilon_s<\infty$.
The initial densities are positive and analytic on a fixed
neighbourhood of the gates in the straight edge. Multiplying
\eqref{m1e:density-induction} and using the derivative bounds on
the transported interval proves
$c\le\rho_{s,\pm}\le C$ on every inactive enlargement.
Thus all buffers have harmonic lengths comparable to $r_n$,
as do the gates themselves.

The slit opening omits a round disk of radius comparable to $r_n$.
In the unit disk coordinate, the outside arc is real locally and its
nonreal part lies in $|w|\ge100$. Hence
$|T(w)+1|\le2/7$ on its nonreal part. On the lower face, after shifting
the bank to height zero, one may use
$$
 \{-\pi/4<y<0\}\subset D_0\subset\{-\pi<y<0\},
 \qquad D\subset\{-\pi<y<\pi\}.
$$
On this face choose the logarithm with argument near $-\pi$ on the
outside boundary, and shift by $i\pi/2$. That boundary then has height
near $-\pi/2$, with error less than $0.3$, while the bank is at height
zero. Jordan separation gives the full strip inclusion.
After reflection the same bounds hold on the upper face, so we may
take the collar parameter $\pi/8$ and strip bounds $H_-=H_+=\pi$.
Adjoining the alternating fingers across their mouths and the terminal
strips gives the required inclusions between opened and folded domains.

By \lemref{gate:interaction} the total displacement of the interior
pole is $O(a)$ and it stays a fixed distance from the gates.
In the unit disk coordinate the pole satisfies
$|w|\ge c/r_n$, so $T(w)=-1+O(r_n)$. Its shifted logarithmic coordinate
has real part $O(r_n)$ and height near $-\pi/2$. In particular, the
horizontal pole bound $|u|\le P$ in Proposition~\ref{m1e:site} is uniform
as $r_n$ decreases. The exterior pole has $T(\infty)=-1$, hence $u=0$
and the same shifted height. Both poles avoid the bank collars and
cell chains, and have terminal coordinates $|q|\asymp e^L$.
At each transported support endpoint the unit disk coordinate satisfies
$14\le |w|\le18$, hence $0.11<|u|<0.15$. On the nonreal part of the outside arc,
$|u|\le\log(101/99)<0.021$. We may thus take $\delta=0.005$ in
the subdivision of the rays, with fixed smaller collars and
enlargements in $|u|\ge0.08$. They avoid both the poles and every other
boundary portion. The corresponding old coordinates satisfy
$|\coth u|<13$ and lie inside the tracked $40r_n$ enlargement.
The inverse Joukowski map gives the coordinates $\tanh u$ on
the bank and $\coth u$ on the rays in the old slit scaled to
$[-1,1]$. Differentiating and using the old density bounds gives
\eqref{m1e:bank}. Finally, $|J_\pm|\asymp r_n$ and
$|J_{\pm,\rm new}|\le |J_\pm|$ by \eqref{fold:angular-derivative},
independently of the mesh.
Thus (1)--(3) of \propref{m1e:site} hold on both faces with
$\eta=\pi/8$ and $H_-=H_+=\pi$.
\end{proof}

\subsection{The choice of the mesh}
\begin{lem}[Joint finite search]\label{m1e:joint-search}
At the stage $s$ activating gate $n$, one can effectively satisfy
$\Delta\le2^{-s-2}$, \eqref{m1e:mesh-test} on both sides with any
prescribed rational $0<\varepsilon_s\le2^{-s-12}$, the cutoff
\eqref{m1e:cutoff} and $d_{\rm w}(h_s,h_{s-1})<\beta_s$ for any
positive $X$-computable $\beta_s$.
\end{lem}
\begin{proof}
Fix a positive integer $K$ as in \propref{m1e:site} and
a rational upper bound for the mesh small enough for its hypotheses.
Put
$$
 \Delta_k=2^{-k},\qquad L_k=K(1+k)+\Delta_k/2 .
$$
Then $2L_k/\Delta_k$ is odd and the lower bound in \eqref{m1e:cutoff}
holds. By \eqref{fold:geodesic-coordinate} the mesh in the original
slit coordinate is $O(\Delta_k+e^{-2L_k})$ and tends to zero.
Lemma~\ref{fold:convergence} and Proposition~\ref{m1e:search} give
the required estimates for all large $k$. Apply \lemref{fold:effective}
with $k\ge s+2$ and meshes below the fixed upper bound.
\end{proof}

Choose $\varepsilon_s$ and $\beta_s$ with computably summable tails,
for instance $\varepsilon_s=\delta 2^{-s-12}$ and $\beta_s=\delta 2^{-s}$
for a rational $0<\delta\le1$. At empty stages leave the curve
and the welding unchanged. Thus $h_s$ and $h_s^{-1}$ converge
effectively and uniformly to $h$ and $h^{-1}$, where $h$ is
the welding of the limiting curve by \lemref{gate:jordan}.

\subsection{Fixed intervals in harmonic coordinates}
We absorb the changes outside the active patch into bi-Lipschitz circle
coordinates. In these coordinates, later activations leave earlier
patch correspondences unchanged.
Fill $J_\pm$ linearly in angular coordinates between its new endpoint
images and use $\psi_\pm$ on its complement. Denote the resulting
circle maps by $a_{s,\pm}$, taking the identity at empty stages.
\begin{lem}[Fixed supports]
\label{m1e:support-global}
Let $a_{s,\pm}$ be the preceding linear fills and put
$A_{s,\pm}=a_{s,\pm}\circ\cdots\circ a_{1,\pm}$.
These maps converge effectively, with their inverses, to computable
bi-Lipschitz circle maps $A_\pm$. The orientation-reversing circle map
$$
 q_s=A_{s,+}^{-1}\circ h_s\circ A_{s,-}
$$
changes only on the fixed initial patch of the site activated at $s$.
Its restriction to an activated patch is unchanged by every later
activation. The same holds in the limit
$q=A_+^{-1}\circ h\circ A_-$.
\end{lem}
\begin{proof}
Let $J_{n,\pm}^s$ be the paired harmonic-coordinate intervals of the
patch at $n$ after stage $s$. When $m\ne n$ is activated, this patch
lies outside the active patch, where $a_{s,\pm}=\psi_{s,\pm}$. At
the activation of $n$ the endpoint images still agree. Induction gives
$$
 J_{n,\pm}^s=A_{s,\pm}(J_{n,\pm}^0).
$$
Outside the active patch the common physical change gives
$h_s\psi_{s,-}=\psi_{s,+}h_{s-1}$ on boundary coordinates.
Substitution proves $q_s=q_{s-1}$ off $J_{n,-}^0$, and pairing gives
$q_s(J_{n,-}^0)=J_{n,+}^0$. The initial intervals are disjoint, so the
restriction on any previously activated interval is fixed.

By \propref{m1e:search} both the outer derivatives and the linear
slope are between $1-\varepsilon_s$ and $1+\varepsilon_s$.
Since $a_{s,\pm}(1)=1$, their products have
common bi-Lipschitz bounds. Also
$\|a_{s,\pm}-\mathrm{id}\|_\infty\le C\varepsilon_s$, so both
the compositions and their inverses have computable Cauchy tails.
Uniform convergence of $h_s$ and these maps proves the limiting
identities. At unactivated patches $q=h_0$, and every patch has the
same endpoint values as $h_0$.
\end{proof}

To pass to increasing correspondences, put $c(z)=\bar z$ and
$$
 k_s=h_s\circ c,\qquad q_{c,s}=q_s\circ c,\qquad
 B_{s,-}=c\circ A_{s,-}\circ c.
$$
Then $q_{c,s}=A_{s,+}^{-1}\circ k_s\circ B_{s,-}$.
The fixed input supports are $c(J_{n,-}^0)$ for $q_{c,s}$ and
$J_{n,+}^0$ for its inverse. We use these increasing maps and their
degree-one angular lifts in the energy estimates. Their limits are
denoted by $k,q_c,B_-$.

\subsection{Global energy and inverse distortion}
\begin{cor}[Uniform energy bounds]\label{m1e:global-energy}
The finite-stage weldings satisfy
$$
 \sup_s\bigl(\cD(h_s)+\cD(h_s^{-1})\bigr)
 \le C_0+C\sum_n r_n^2<\infty .
$$
Both limiting energies are finite. As $a$ and $\sum_s\varepsilon_s$
tend to zero, $h$ and $h^{-1}$ tend to $h_0$ and $h_0^{-1}$,
respectively, uniformly and strongly in $H^{1/2}$.
\end{cor}
\begin{proof}
By Lemmas~\ref{m1e:invariant} and~\ref{m1e:joint-search},
\propref{m1e:site} applies on each activated patch. Pullback by
$A_{s,\pm}$ changes only the constants and \lemref{m1e:support-global}
fixes the correspondence there.

On each outer buffer the old correspondence has bounded derivative
by the inactive density bounds. The transition derivatives are
$1+O(\varepsilon_s)$ there, so in the fixed coordinates we still
have a buffer of length at least $cr_n$ at each end on which the
new correspondence is uniformly Lipschitz in both directions.
Put $k_0=h_0\circ c$. In based angular lifts $q_{c,s}-k_0$ vanishes
linearly at the ends and is bounded by $Cr_n$ on the patch. Hence
the second integral in \lemref{m1e:sew} is $O(r_n^2)$. The first
has the same bound by \eqref{m1e:target} and the Lipschitz bound for
$k_0$ there. Applying the lemma also to the inverse gives
$$
 [q_{c,s}-k_0]_{H^{1/2}}^2+
 [q_{c,s}^{-1}-k_0^{-1}]_{H^{1/2}}^2\le C\sum_n r_n^2 .
$$
The same holds in the limit by Fatou's lemma. Both initial lifts
have displacements in $H^{1/2}$. Near each corner the correspondence
is a positive power in smooth coordinates, so \lemref{m1e:holder}
applies on a finite cover.

The maps $A_{s,\pm}$ and their inverses are uniformly bi-Lipschitz.
Thus composing on either side preserves the uniform energy bounds,
using lifts on arcs of length at most $1/2$, where the linear part
has bounded energy. This proves the first two assertions.

As $\sum_s\varepsilon_s\to0$, the Lipschitz constants of the
displacements of $A_\pm$ and their inverses tend to zero by the
product bounds in \lemref{m1e:support-global}. These maps fix $1$.
The error from postcomposition is bounded in seminorm by the
Lipschitz constant of the displacement times the seminorm of the
lift on short arcs. Precomposition by uniformly bi-Lipschitz maps
tending uniformly to the identity converges strongly on $H^{1/2}$
by smooth approximation and change of variables. Apply this to the
periodic displacements, adding the displacement of the argument.
Since $\|q_c-k_0\|_\infty=O(a)$ and likewise for the inverse, we have
both uniform and strong convergence of the lifts on short arcs.
Exponentiation preserves this convergence. Indeed, the squares of
the difference quotients are uniformly integrable by strong $L^2$
convergence and dominate the corresponding squares after
exponentiation up to a fixed factor.
\end{proof}

\begin{rem}\label{m1e:single-gate}
Fix one small gate of half-length $r$ in the initial polygon and
let the mesh tend to zero as in \lemref{m1e:joint-search}. The
marked weldings $h_\Delta$ converge to $h_0$ in $d_{\rm w}$ by
\lemref{fold:convergence}. Both energies stay bounded by the preceding
proof applied to one replacement. Nevertheless,
$$
 \liminf_{\Delta\to0}\cD(h_\Delta)\ge\cD(h_0)+cr^2,
$$
and likewise for the inverses. Indeed, for pairs at distance greater
than $\eps$ in Douglas' formula the integrals converge by uniform
convergence. For small $\Delta$ the pairs at angular distance at most
$Cr\Delta$ in \eqref{m1e:target} are disjoint from these and contribute
at least $cr^2$, since angular and Euclidean distances are comparable
on both patches. Let $\eps\downarrow0$.
\end{rem}

Let $\varphi$ be the lift fixing zero of either $h\circ c$ or
$(h\circ c)^{-1}$. For its Beurling--Ahlfors extension $F$ in the upper
half-plane,
$$
 \|DF(x,y)\|_{\rm op}\le\frac C y
       (\varphi(x+y)-\varphi(x-y)).
$$
Write $\varphi(x)=x+v(x)$. Since $v\in H^{1/2}(S^1)$ by the proof
of \corref{m1e:global-energy}, for $0<y_0<1/4$ we have
$$
 \int_0^{y_0}\!\int_0^1
 \frac{|\varphi(x+y)-\varphi(x-y)|^2}{y^2}
 \,dx\,dy\le C(1+[v]_{H^{1/2}(S^1)}^2)<\infty.
$$
Use the periodic continuation of \cite[Section~2.4, (20)--(25)]{AJKS2011},
which agrees with $F$ near the real line and descends under
$z\mapsto e^{2\pi iz}$ to the identity near the disk centre. Denote
the resulting disk map also by $F$. The preceding estimate gives
$\int |DF|^2<\infty$ in a collar of the boundary, since the change of
coordinates there is conformal with bounded derivative and inverse
derivative. The distortion is bounded on compact subdisks. Hence $F^{-1}$
has integrable distortion by change of variables and the identity
$$
 K_{F^{-1}}(F(z))J_F(z)=\|DF(z)\|_{\rm op}^2
 \quad\text{almost everywhere}.
$$

\subsection{Lehto divergence at the accumulation point}
With $q_c=q\circ c$ and $B_-=c\circ A_-\circ c$ as above, take
$$
 \varphi=(h\circ c)^{-1}
       =B_-\circ q_c^{-1}\circ A_+^{-1},\qquad
 g=B_-\circ(h_0\circ c)^{-1}\circ A_+^{-1}.
$$
The input intervals are $I_n=A_+(J_{n,+}^0)$, and their image
intervals are
$$
 \varphi(I_n)=g(I_n)=cA_-(J_{n,-}^0).
$$
Thus $\varphi=g$ off the activated $I_n$, with matching endpoint values.
Both maps fix the accumulation point, near which $g$ is bi-Lipschitz
since the initial welding is analytic with nonzero derivative and
$A_\pm,B_-$ are bi-Lipschitz. The inverse of the extension of $\varphi$
extends $h\circ c$. For the other direction use $\varphi^{-1},g^{-1}$
and the image intervals. In angular coordinates put the accumulation
point at zero and use the same notation for the lifts.
Write $I_n$ with centre $b_n$ and length $\ell_n$. Then
$$
 \ell_n\asymp r_n,\qquad |b_n|\asymp t_n,
 \qquad \ell_n/|b_n|\longrightarrow0.
$$

We claim that for small $t>0$
\begin{equation}\label{m1e:lift-local}
 \iint_{[-2t,2t]^2}\frac{|\varphi(u)-\varphi(v)|^2}{|u-v|^2}
 \,du\,dv\le Ct^2.
\end{equation}
The contribution of $g$ is $O(t^2)$. For $\varphi-g$ we retain each
interval $I_n$ meeting $[-2t,2t]$ in its entirety. As in the proof
of \corref{m1e:global-energy}, the patch and buffer estimates give
$O(r_n^2)$ for both terms in \lemref{m1e:sew}, also after the
uniformly bi-Lipschitz changes of coordinates. Since $t_n\le Ct$
for the intervals retained, their total contribution is at most
$C\sum_{t_n\le Ct}r_n^2=O(t^4)$.

By \eqref{m1e:lift-local} and the derivative estimate for $F$, with
$u=x-y$, $v=x+y$, we have
$$
 \int_{-t}^t\int_0^t\|DF(x,y)\|_{\rm op}^2\,dy\,dx\le Ct^2.
$$
Near zero, $|\varphi(x)|\asymp |x|$ by monotonicity, the matching
endpoint values and $\ell_n=o(|b_n|)$. Write $F=U+iV$. For $x\ge0$
we have
$$
 U(x,y)+V(x,y)/2=\int_0^1\varphi(x+sy)\,ds\ge c(x+y).
$$
For $x\le0$ use the average $U-V/2$ on $[x-y,x]$. Hence
$|F(x,y)|\ge c(|x|+y)$ near zero. By continuity of the inverse, the
preimage of a sufficiently small half-disk about zero of radius $t$
lies in $[-Ct,Ct]\times[0,Ct]$.

In disk coordinates put $H=F^{-1}$ and extend $K_H$ by one off $\DD$.
Since the exponential coordinate is bi-Lipschitz near zero, the
change of variables above gives
\begin{equation}\label{m1e:ball}
 \int_{D(1,t)}K_H\,dA\le Ct^2 .
\end{equation}
Put $m(s)=\int_0^{2\pi}K_H(1+se^{i\theta})\,d\theta$. Then
$\int_{t/2}^t m(s)\,ds/s\le4C$, so by Cauchy--Schwarz
$$
 L_{K_H}(1,t/2,t)\ge\frac{(\log 2)^2}{4C}.
$$
Summing over dyadic annuli gives divergence at $1$.

Away from $1$ the welding is locally quasisymmetric by
\propref{gate:local-qs}. The distortion of the Beurling--Ahlfors
extension is therefore locally bounded by
\cite[Theorem~2.6, (28)--(30)]{AJKS2011}, and so is that of its inverse
at the corresponding points. This proves pointwise Lehto divergence
for both extensions, hence uniform divergence by
\eqref{rec:uniform-divergence} and compactness.

\begin{proof}[Completion of the proof of \thmref{m1:strong}]
By Lemmas~\ref{gate:jordan} and~\ref{m1e:joint-search}, the limit
is a removable Jordan curve of $\sigma$-finite length with an
$X$-computable welding $h$.
The estimates following \eqref{m1:return} allow us to apply
\lemref{gate:deadline} with $\ell_n=r_n/16$. Thus $X\oplus\cA$
computes a homeomorphic parametrization. For every $Y\ge_T X$,
some M\"obius representative has a $Y$-computable homeomorphic
parametrization if and only if $\cA\le_T Y$.

The same equivalence holds for computability as a compact set.
Indeed, both energies are finite by \corref{m1e:global-energy} and
remain finite under changes of disk coordinates and interchange
of sides. In a bounded computable chart fix a rational interior pole
and an integer energy bound. By \thmref{energy:main} the compact
name gives a homeomorphic parametrization. The choice of chart,
pole and bound is nonuniform. In particular no representative is
$X$-computable as a compact set.

The preceding construction gives the two Lehto extensions. An
$X$-computable uniform gauge for either would give an $X$-computable
compact realization by \thmref{rec:holder-main}(ii).
Finally the compatible parametrizations change by at most
$C\sum_n r_n=O(a)$ by \lemref{gate:jordan}. The approximation
assertions now follow from \corref{m1e:global-energy}.
\end{proof}

\begin{prop}[The degrees of the energies]\label{m1e:degree}
Take $\cA=X'$ in this construction. For any $X$-computable disk
automorphisms $U,V$ put $p=U\circ h\circ V$. Then
$$
 X\oplus\cD(p)\equiv_T X\oplus\cD(p^{-1})
 \equiv_T X\oplus E(p)\equiv_T X'.
$$
\end{prop}
\begin{proof}
Let $M$ be either energy or their minimum. Since $p,p^{-1}$ are
$X$-computable, $M$ is lower semicomputable relative to $X$
(see the observation following \eqref{en:douglas}). Thus $X'$ computes $M$.

Conversely, by \propref{gate:local-qs} the curve satisfies the
hypothesis of \thmref{rec:holder-main}(iii). Thus $X\oplus M$
computes a homeomorphic parametrization of a M\"obius image of
$\Gamma$. By \lemref{gate:deadline} it computes $\cA=X'$.
\end{proof}

\section[The second example and local density]%
{A computable compact curve and welding without a computable parametrization}
\label{sec:m2}

For the second example in \thmref{density:main} we bend the leaves
in a thin ellipse.
The endpoints of one leaf approach each other while both joining arcs
have diameter bounded below by a fixed multiple of the length of the
original interval. The Hausdorff change can be arbitrarily small.

\subsection{Long returns inside a thin ellipse}

For $K=[-1,1]$ and $0<\eta\le1$, the opening $V_\eta$ in
\eqref{fold:ellipse} omits the ellipse
$D_\eta=\{(Au,Bv):u^2+v^2\le1\}$, where
$A=(1+\eta)^{-1}$ and $B=\eta(1+\eta)^{-1}$.
The paired bank points of $x\in[-1,1]$ are
$(Ax,\pm B\sqrt{1-x^2})$. Apply \eqref{m2:bend} to the vertical
chords of the unit disk and then apply $(u,v)\mapsto(Au,Bv)$.
The central leaf becomes
$$
 C_\eta(v)=\left(\tfrac9{10}Av(1-v^2),Bv\right),\qquad -1\le v\le1.
$$
Retain this leaf in every partition. Its endpoints $p_\eta=(0,B)$
and $q_\eta=(0,-B)$ satisfy, for $0<\eta\le1/4$,
\begin{equation}\label{m2:explicit-witness}
 |p_\eta-q_\eta|=2B\longrightarrow0,\qquad
 \diam C_\eta\ge\frac{27}{40}A>\frac12 .
\end{equation}
For the second inequality take $v=\pm1/2$. The complementary arc
contains both attachment points, which are $2A$ apart
(\figref{fig:obstructions}(b)).

Every folded path remains in the ellipse and joins its left and right
tips. Its horizontal projection contains $[-A,A]$, so
$$
 d_H(P_N,[-1,1])\le\max\{B,1-A\}=B,
$$
independently of the fold count. For points of $[-A,A]$ use a path
point with the same horizontal coordinate. For the two remaining
intervals use the corresponding tip.
For $z=(\xi+\xi^{-1})/2$, $|\xi|>1$, we have
$V_\eta(z)-z=-B/\xi$, so the outside arc also moves by at most
$B$ and $d_H(\Gamma_N,\Gamma_0)\le B$.
For each fixed $\eta$, the preserved endpoint
pairing allows \lemref{fold:convergence} on the deformed foliation,
giving arbitrarily accurate welding approximation.

\begin{cor}[Hausdorff and welding convergence without Fr\'echet convergence]
\label{m2:classical}
Let $\Gamma_0$ be a Jordan polygon containing $[-1,1]$ as a proper
boundary arc, and fix complementary poles and a boundary mark off
that arc. There are rectifiable Jordan curves $\Gamma_n$ with
weldings $h_n$ such that
$$
 d_H(\Gamma_n,\Gamma_0)\longrightarrow0,\qquad
 d_{\mathrm w}(h_n,h_0)\longrightarrow0,
$$
but $\liminf_n d_{\mathrm F}(\Gamma_n,\Gamma_0)>0$.
Here $h_0$ is the marked welding of $\Gamma_0$, and the poles and mark
for $h_n$ are transported by the opening $V_{\eta_n}$.
The same conclusion holds with the original poles fixed.
\end{cor}
\begin{proof}
Take $\eta_n\downarrow0$. For each fixed $\eta_n$, retain the central
leaf and refine the bent foliation until $d_{\mathrm w}(h_n,h_0)<1/n$, using \lemref{fold:convergence}. The preceding
Hausdorff estimate is independent of the number of folds and tends
to zero. All finite curves are rectifiable.

The transported poles tend to the original ones, which stay a
positive distance from the curves. As in the proof of \lemref{fold:phases},
we can restore the original poles by disk automorphisms tending
uniformly to the identity on $\ov\DD$. Thus the weldings and their
inverses still converge uniformly.

The points $p_{\eta_n},q_{\eta_n}$ tend to the same interior point of
the old gate, while both of their joining arcs on $\Gamma_n$ have
diameter greater than $1/2$, by \eqref{m2:explicit-witness}.
If a subsequence converged in Fr\'echet distance, choose
parametrizations converging uniformly to a fixed Jordan
parametrization of $\Gamma_0$. The parameters of these two points
would approach each other by continuity of its inverse. The new arc
on the shorter parameter interval would then have diameter tending
to zero, a contradiction. This proves the positive lower limit.
\end{proof}

\subsection{The local replacement}

\begin{lem}[Thin replacement with a long return]
\label{m2:local}
Let $\Gamma_0$ be a Jordan curve with a computable homeomorphic
parametrization and a computable interior point $q$. Let
$K=[b-\ell,b+\ell]$ be a proper straight boundary arc disjoint from
the boundary normalization point $p_*=0$, where $b,\ell$ are computable
reals and $\ell>0$. For any positive rational $\eps,\delta,\tau$,
one can effectively find a finite replacement such that the whole
curve changes by less than $\eps$ in Hausdorff distance, its fixed-pole
welding and inverse change by less than $\tau$, and one selected leaf
has endpoints at distance less than $\delta$, with both joining arcs
of diameter greater than $\ell/2$. The poles are $q,\infty$, with
positive phases. The replacement is computably parametrized and its
new path has finite length.
\end{lem}
\begin{proof}
Scale the preceding bent foliation by $z\mapsto b+\ell z$ and apply
\eqref{gate:normalization} to the opening, ellipse and leaves.
This translation tends to the identity as $\eta\downarrow0$.
The Hausdorff bound is independent of the partition, and the central
endpoint gap tends to zero. By \eqref{m2:explicit-witness}, the central
leaf has diameter greater than $\ell/2$ for small $\eta$.
For the complementary arc require the distance between the two
ellipse tips to exceed $\ell/2$, which also holds for small $\eta$.
Retain the central leaf in every refinement.

By \lemref{fold:phases}, for sufficiently small rational $\eta$ all
sufficiently fine partitions of the bent foliation give the required
fixed-pole welding approximation. The geometric tests are strict
inequalities between computable quantities. Before computing a
candidate's welding, certify that
$q$ lies in its bounded component by a positive distance bound and the
winding-number test from \thmref{welding-comp}. For small $\eta$ the
opened interior contains $q$, and hence so do the folded interiors.
Dovetail these tests and the test in $d_{\mathrm w}$ over $\eta$ and the
partitions, as in \lemref{fold:effective}. Every resulting finite path
is rectifiable.
\end{proof}

\subsection{The effective limit}

We use the polygon, sites and enumeration of \secref{sec:gate-assembly}
with $\cA$ not $X$-computable. At every stage we take the poles
$q,\infty$ and the prescribed positive phases. By the displacement
estimate following \lemref{gate:interaction}, for sufficiently small
rational $a$ the straight homotopies from $\gamma_0$ to each $\gamma_s$
and to $\gamma$ miss $q$. Thus $q$ remains an interior point.
Inactive gates remain straight by \lemref{m1e:real}.

If $n$ enters at stage $s$, use \lemref{m2:local} to impose
\begin{align}
\label{m2:set-budget}
 d_H(\Gamma_s,\Gamma_{s-1})&<2^{-s-4},\\
\label{m2:welding-budget}
 d_{\mathrm w}(h_s,h_{s-1})&<2^{-s-4}.
\end{align}
Choose the endpoints of the central leaf at distance less than
$2^{-s-2}$. By \lemref{gate:interaction}, the gate has half-length at
least $r_n/2$ at activation, and the subsequent openings together have
bi-Lipschitz bounds $1/2$ and $2$ on the omitted ellipse. The central
leaf has diameter greater than $r_n/4$, and the two attachment points
on the complementary arc are separated by more than $r_n/4$. These
estimates persist up to a factor of two. Indeed, later openings preserve
the parameter interval of the leaf and their compositions converge to
a univalent map on its neighbourhood. The two attachment points
remain on the complementary arc. With $\ell_n=r_n/16$, the limiting
endpoints $x_n,y_n$ therefore satisfy
\begin{equation}
\label{m2:witness}
 |x_n-y_n|<2^{-s},\qquad
 \diam A_n>\ell_n,\qquad \diam A_n^*>\ell_n,
\end{equation}
where $A_n,A_n^*$ are their two joining arcs in the limiting curve.

Since empty stages leave the curve unchanged, the sum of the changes
after stage $S$ in each of \eqref{m2:set-budget} and
\eqref{m2:welding-budget} is at most $2^{-S-4}$. This gives
$X$-computability of the compact limit $\Gamma$ and the uniform
limits $h,h^{-1}$. By \lemref{gate:jordan}, $\Gamma$ is a removable
Jordan curve and $h$ is its welding with the stated fixed poles and
phases. Its Jordan realization is unique up to M\"obius equivalence.

The compatible maps $\gamma_s$ are uniformly $X$-computable in $s$.
By \lemref{gate:deadline} and \eqref{m2:witness}, no M\"obius
representative admits an $X$-computable homeomorphic parametrization.
Both Douglas energies are therefore infinite by \thmref{energy:main}.

\subsection{Local density of the two examples}
\label{sec:local-density}

\begin{proof}[Proof of \thmref{density:main}]
First choose Jordan polygons $P_j$ with dyadic vertices and computable
homeomorphic parametrizations $\pi_j$ tending uniformly to $\gamma$.
The sequence need not be computable.
Let $f$ be an interior Riemann map and write
$\gamma=f\circ\theta$ on $S^1$, where $\theta$ is a circle
homeomorphism. Then $f(r\theta(\cdot))\to\gamma$ uniformly as
$r\uparrow1$. For fixed $0<r<1$ the curve $f(rS^1)$ is regular analytic
and simple. Sufficiently fine polygonal interpolants are simple since
tangent projection is locally strictly monotone and compactness separates
distant parameter arcs. Use rational angular subdivisions and perturb
the vertices to dyadic points, preserving simplicity. Approximate
$\theta$ in angular coordinates by piecewise linear circle homeomorphisms
with rational data. Take them orientation preserving or reversing
according to the orientation of $\theta$.
Composing the polygonal parametrizations with these homeomorphisms gives
computable embeddings $\pi_j$ converging uniformly to $\gamma$.

Fix $j$. By a computable direct similarity take the midpoint of
an edge of $P_j$ to zero so that the edge contains $[0,1]$ in its
relative interior. Choose a computable interior pole. Apply
\thmref{m1:strong} and the construction above with $\cA=X'$.
By \lemref{gate:jordan} the compatible parametrizations change by at
most $C\sum_n r_n=Ca/3$. Undoing the similarity multiplies this bound
by a constant depending on $P_j$. We may thus choose a sufficiently
small rational $a$ so that the resulting parametrizations
$\gamma_{i,j}$ satisfy
$$
 \|\gamma_{i,j}-\pi_j\|_\infty<1/j,\qquad i=1,2.
$$
Write $h_{i,j}$ for the corresponding $X$-computable weldings.

Now take the poles and phases of the prescribed welding $h$.
For large $j$ the poles are on the required sides by invariance of
the winding number. Since $\gamma_{i,j}\to\gamma$ uniformly, the
weldings with these poles and phases tend to $h$ in $d_{\mathrm w}$
by \remref{jm:dependence}. For each $i,j$ such a welding has the form
$A\circ h_{i,j}\circ B$ with disk automorphisms $A,B$. Approximate
$A,B$ by computable disk automorphisms $A_0,B_0$ so that
$$
 d_{\mathrm w}(A_0\circ h_{i,j}\circ B_0,A\circ h_{i,j}\circ B)<1/j.
$$
This is possible by uniform continuity in both directions. The choice
of $A_0,B_0$ need not be uniform in $i,j$.

For sufficiently large $j$ take $\gamma_i=\gamma_{i,j}$ and
$h_i=A_0\circ h_{i,j}\circ B_0$ with the corresponding automorphisms.
All three approximation inequalities hold. The obstructions hold for
every M\"obius representative. The degree assertions in (1) follow
from \propref{m1e:degree}, and both energies in (2) remain infinite.

The extensions in \thmref{m1:strong} change to $U\circ H\circ V$
with disk automorphisms $U,V$. Indeed,
$h_1\circ c=A_0\circ(h_{1,j}\circ c)\circ(c\circ B_0\circ c)$.
Since $V$ is bi-Lipschitz on $\ov\DD$, the new distortion $K_H\circ V$
is integrable and \eqref{m1e:ball} holds at $V^{-1}(1)$
with a change of constant. Elsewhere the distortion is locally bounded
near the circle. This proves the assertion on Lehto divergence
following \thmref{rec:holder-main}.

Both curves are locally regular analytic arcs off countable sets
by \propref{gate:local-qs}.
\end{proof}

Let $p_i$ be the accumulation point of the gates on $\Gamma_i$ and
let $h=u^{-1}\circ v$ be any welding of $\Gamma_i$.
By the same proposition, $h$ is locally quasisymmetric off
$v^{-1}(p_i)$ and $h^{-1}$ off $u^{-1}(p_i)$.

Neither $h\circ c$ nor its inverse admits a David extension. Indeed,
disk automorphisms preserve the David property
\cite[Proposition~2.5(i),(ii)]{LMMN}. Thus the same extension property
would hold in the corresponding direction for the $X$-computable
welding $h_i$. By \corref{deg:rec:david} and removability, a
M\"obius image of $\Gamma_i$ would have an $X$-computable homeomorphic
parametrization, contrary to (1) or (2) of \thmref{density:main}.

For $\varphi=h\circ c$ or $(h\circ c)^{-1}$ the integral in
\eqref{rec:david-integral} is therefore infinite for every $q>0$.
This holds even if we restrict $e^{i\theta}$ to any neighbourhood
of $c(v^{-1}(p_i))$ or $u^{-1}(p_i)$, respectively, and $t$ to
$(0,\delta)$, $0<\delta<\pi/2$. Indeed, off the neighbourhood local
quasisymmetry and compactness bound the ratios uniformly for small $t$,
since chordal and arclength distances are comparable on short arcs
and their images. For $t$ bounded away from zero the ratios are
bounded by compactness. Thus $h$ is quasisymmetric on no open arc
containing $v^{-1}(p_i)$.

By \thmref{rec:holder-main}(ii), neither $h_i\circ c$ nor its
inverse admits an extension of integrable distortion with an
$X$-computable uniform Lehto gauge.

\begin{cor}\label{density:minimum}
For $\gamma(z)=z$ and $h(z)=\ov z$, the curves and weldings of
\thmref{density:main} can be chosen with
$$
 2\pi<\cD(h_1),\,\cD(h_1^{-1})<2\pi+\eps.
$$
\end{cor}
\begin{proof}
The harmonic extension $q$ of a circle homeomorphism is a disk
diffeomorphism. Its Dirichlet integral is at least twice the area of
the disk by $|Dq|^2\ge2|J_q|$, with equality only for a conformal
or anticonformal disk automorphism.

Take regular inscribed $N$-gons with poles $0,\infty$ and mark the
midpoint of the edge facing $1$. Their radial parametrizations tend
uniformly to the identity. By \remref{jm:dependence} the weldings
based at these marks tend to $c$ in $d_{\mathrm w}$.
Write $\rho_N(t)$ for the radial function of the polygon.
The plane homeomorphism $re^{it}\mapsto r\rho_N(t)e^{it}$ has
dilatation $K_N\to1$, since in orthonormal polar frames its
differential, up to a scalar, is
$$
 \begin{pmatrix}1&(\log\rho_N)'\\0&1\end{pmatrix},
 \qquad |(\log\rho_N)'|\le\tan(\pi/N)\quad\text{a.e.}
$$
Postcomposing the interior and exterior maps with its inverse gives
$K_N$-quasiconformal self-maps of the disk and the exterior disk.
Reflect the exterior self-map into the disk and compose with the
inverse of the interior one. This extends the increasing welding
with dilatation at most $K_N^2$. Its inverse has the same bound.
By \eqref{en:distortion-bound} applied to the extension and its
inverse, both energies are at most $2\pi K_N^2$.

Fix a sufficiently large $N$. After a computable similarity taking
the mark to zero, apply \thmref{m1:strong} with $\cA=X'$ and then
undo the similarity. A compatible parametrization is uniformly close to the
radial parametrization by \lemref{gate:interaction}. Strong
$H^{1/2}$ approximation in both directions gives the upper bounds.
Equality for either energy would make $h_1$ a circle welding, whose
realizing curve has a computable M\"obius representative. This contradicts
\thmref{m1:strong}, so both lower inequalities are strict.
The second example can be chosen independently.
\end{proof}

\section{The sharp rate of growth of the energies}
\label{en:sharp-rate}

\begin{proof}[Proof of \thmref{stability:main}(ii)]
As in \secref{en:recovery}, we may assume $z_-=\infty$ and it
suffices to prove Fr\'echet convergence. Put $M_n=E(h_n)$.
Suppose that $\delta_n M_n\to0$ along the indices with $\delta_n>0$,
but along a subsequence the Fr\'echet distances stay bounded away
from zero. Passing to a further subsequence
we may assume $M_n<\infty$ and that the same side $s$ gives the
minimum for all $n$. Write $\psi_n,b_n$ for the maps $\psi_s,b_s$
of \secref{en:recovery} for $\Gamma_n$, and $\psi,b$ for those of
$\Gamma$.

We have kernel convergence on both sides. Any compact subset
of a limiting domain lies in a connected compact subset containing
its pole, which eventually misses $\Gamma_n$. No point of $\Gamma$
can be interior to the kernel. Thus the Riemann maps and their
inverses converge locally uniformly \cite{Pommerenke1992}.
In particular, the images of $2S^1$ under the exterior maps of
$T_s(\Gamma_n)$ stay uniformly away from $T_s(\Gamma)$. By
\lemref{en:lem:inverse-extension} and conformal invariance of the
Dirichlet integral, $\psi_n$ extends across $\Gamma_n$ to a continuous
map $G_n$ on a fixed neighbourhood $U$ of $\Gamma$, with
\begin{equation}\label{en:collar-energy}
 G_n\in W^{1,2}(U),\quad
 \int_U |DG_n|^2\,dA\le M_n+6\pi,\quad
 \int_{U\cap W_{n,s}}|D\psi_n|^2\,dA\le 6\pi.
\end{equation}
Here we take $U$ so small that $\psi_n$ maps $U\cap W_{n,s}$
into $1<|w|<2$ for all large $n$.

Suppose along a subsequence $x_n\in\Gamma_n$ tend to $x$ but
$b_n(x_n)\to\zeta\ne b(x)$.
Take a closed arc $I$ about $\zeta$ and a small closed ball $B$ about
$x$ such that $I$ misses $b(\Gamma\cap B)$. The arc $b_n^{-1}(I)$
must leave $B$. Its harmonic measure is the normalized length of $I$,
whereas by weak convergence \cite[Theorem~2.3]{BRY2019} the upper
limit of the harmonic measures of $B$ is at most the limiting
harmonic measure of $B$, smaller than this length after shrinking $B$.
Follow $b_n^{-1}(I)$ from $x_n$ to first contact with $\partial B$
and denote the resulting subarc by $K_n$.
Along a subsequence $K_n$ converges in Hausdorff distance to a compact
connected subset $K$ of $\Gamma\cap B$ meeting both $x$ and $\partial B$.
Thus $K$ is a nontrivial proper arc.

\smallskip\noindent\emph{Transverse segments.}
On a rectifiable subarc in the relative interior of $K$ choose a
compact set $E$ of positive length, a unit vector $\nu$ and $c,t_0>0$
such that
\begin{equation}\label{en:cone}
 \dist(y+t\nu,\Gamma)\ge c|t|
 \quad(y\in E,\ |t|\le t_0),\qquad
 y+t\nu\in W_s\quad(0<t\le t_0).
\end{equation}
We may take the segments in $U$, with the orthogonal projection of
$E$ onto $\nu^\perp$ one-to-one and of positive length.

Indeed, at almost every point of an arclength parametrization the
derivative exists and has length one. All sufficiently short secants
based at such a point make a small angle with the tangent line.
The rest of the Jordan curve stays away from the point. A line close
to the normal meets the curve there only once locally and crosses it,
since the two local branches lie on opposite sides of the line.
This gives \eqref{en:cone} with a suitable sign. Choose a common
direction from a countable dense set and common rational bounds on a
set of positive length. Take a compact subset of positive length and
diameter less than $t_0$. For $y,y'\in E$ apply \eqref{en:cone} with
$t=(y'-y)\cdot\nu$ to see that the projection is bi-Lipschitz there.

For all sufficiently large $n$ and every $y\in E$, $K_n$ meets
the line $y+\RR\nu$ at some $y+t_n\nu$, $|t_n|\le\delta_n/c$.
To see this, extend a homeomorphism $K\to[0,1]$ continuously to the plane
by Tietze's theorem. Fix $y\in E$. Choose two interior points of $K$
on opposite sides of the line with the intervening arc in $B(y,t_0/2)$.
Since $K_n\to K$ and $K_n$ is connected, both corresponding values
are attained on $K_n$ for all large $n$. Take a subarc of $K_n$
joining these levels and meeting neither level in its interior.
Its endpoints converge to the two chosen points and all its limit
points belong to the intervening arc. Thus for $y'\in E$ sufficiently
close to $y$ and all large $n$ the subarc lies in $B(y',t_0)$ and
crosses $y'+\RR\nu$. Apply \eqref{en:cone} at the crossing and use
compactness of $E$.

\smallskip\noindent\emph{Energy on the segments.}
Put $a=\dist(b(E),I)/3>0$. For every sufficiently small fixed
$\tau>0$ and all large $n$ depending on $\tau$,
$$
 \dist(\psi_n(y+\tau\nu),I)\ge a\qquad(y\in E)
$$
by continuity of $\psi$ up to $\Gamma$ and kernel convergence on
$E+\tau\nu$. Put $r_n=2\delta_n/c$. For $r_n\le t\le\tau$,
\eqref{en:cone} gives $\dist(y+t\nu,\Gamma_n)\ge ct/2$, so this
part of the segment lies in $W_{n,s}$.

Let $P$ be the orthogonal projection of $E$ onto $\nu^\perp$.
At the crossing $G_n(y+t_n\nu)\in I$. On almost every line over
$P$, absolute continuity and Cauchy--Schwarz on the two parts
of the segment give
$$
 a^2\le \frac{6\delta_n}{c}
 \int_{-r_n}^{r_n}|DG_n(y+t\nu)|^2\,dt
 +2\tau\int_{r_n}^{\tau}|D\psi_n(y+t\nu)|^2\,dt.
$$
Integrating over $P$ and using \eqref{en:collar-energy}, we get
$$
 a^2|P|\le \frac{6\delta_n}{c}(M_n+6\pi)+12\pi\tau.
$$
Letting $n\to\infty$ and then $\tau\to0$ gives a contradiction.
Thus $b_n(x_n)\to b(x)$ whenever $x_n\in\Gamma_n$ tend to $x$.
By compactness $b_n^{-1}\to b^{-1}$ uniformly, contrary to our
assumption on the Fr\'echet distances.

\smallskip\noindent\emph{Sharpness.}
We construct polygons $\Gamma_n$ tending in Hausdorff distance to a
rectangle $\Gamma$ for which
\begin{equation}\label{en:sharp}
 \liminf_n d_{\mathrm F}(\Gamma_n,\Gamma)>0,\qquad
 \max\{\cD(h_n),\cD(h_n^{-1})\}=O(1/\delta_n).
\end{equation}
Take the rectangle $[-1,2]\times[-1,0]$ with poles
$(1/2,-1/2),\infty$. For $0<d<1/16$ replace $[0,1]$ on the
top edge by the polygonal arc through
$$
 (0,0),\ (0,d),\ (3/4,d),\ (3/4,2d),\ (1/4,2d),\
 (1/4,3d),\ (1,3d),\ (1,0).
$$
Let $d\downarrow0$. The Hausdorff error
is $3d$. The points $(1/4,d)$ and $(1/4,2d)$ approach one another
while both joining arcs have diameter at least $1/2$. This excludes
Fr\'echet convergence along any subsequence, as in
\corref{m2:classical}.

Apply the flat and corner estimates of \lemref{m1e:terminal-block}
to the whole polygon. There are boundedly many corners, of angles
$\pi/2$ and $3\pi/2$. On either face the reference points can be
joined along the edges and around the corners at clearance at least
$c d$ by paths of bounded length, using $O(1/d)$ Harnack balls.
Thus for either harmonic measure $\mu$ and a subarc $J$ of length
$\ell\le1$,
$$
 e^{-C/d}\ell^2\le\mu(J)\le e^{C/d}\ell^{2/3}.
$$
Here the normalization uses $\mu(\Gamma_n)=1$, as in the block
estimate. For longer arcs use a unit subarc for the lower bound.
Eliminating $\ell$ gives a H\"older bound of order $1/3$ with
constant $e^{C/d}$ for either increasing harmonic correspondence.
For either correspondence we take an increasing angular lift on two
consecutive periods. Each pair of points has representatives there
at distance at most half a period, so the circle energy is bounded
by a fixed multiple of the interval energy. By \lemref{m1e:holder}
with $\gamma=1/3$ and $L=e^{C/d}$ we obtain the bound
$C(1+\log L)=O(1/d)$, as required in \eqref{en:sharp}.
\end{proof}

\begin{cor}[Divergence of the energies of the approximating weldings]
\label{en:cor:gamma2}
If $(h_j)$ is either the sequence of weldings at the finite stages
of the construction in \secref{sec:m2} or the sequence in
\corref{m2:classical}, then
$$
 \cD(h_j)\longrightarrow\infty,\qquad
 \cD(h_j^{-1})\longrightarrow\infty.
$$
In the second case $\liminf_j\delta_j M_j>0$, where
$\delta_j=d_H(\Gamma_j,\Gamma_0)$ and $M_j=E(h_j)$.
\end{cor}
\begin{proof}
In the first case use \propref{en:prop:lower} and the two infinite
energies in \thmref{density:main}. In the second case a subsequence
with $\delta_j M_j\to0$ would contradict \thmref{stability:main}(ii).
For transported poles the changes of disk coordinates in the proof
of \corref{m2:classical} are uniformly bi-Lipschitz on $S^1$,
so Douglas' formula gives comparable energies in each direction.
\end{proof}

\section{Computable realizations of flexible weldings}
\label{sec:flexible}

For an orientation-reversing circle homeomorphism $h$ let
$\mathcal R_h$ be the set of boundary pairs of its realizations
normalized by \eqref{rec:normalization}. As observed after
\propref{rec:modulus}, this is a closed subset of $C(S^1,\CC)^2$.
We use the maximum of the two uniform norms.

For log-singular $h$ we will show how to recognize the open balls
which meet $\mathcal R_h$. We use the exterior disk
$\DD^*=\riem\setminus\ov\DD$ and put $p=k^{-1}=c\circ h^{-1}$.
Then $p$ preserves orientation and is computable from $h$. It is
log-singular whenever $h$ is. With $f(z)=f_+(z)$ and $g(z)=f_-(1/z)$
the matching is $f=g\circ p$ on $S^1$.

\subsection{Connecting arcs}
Call $(F,G)$ an \emph{analytic pair} if the maps extend as conformal
embeddings across their closed source disks, have disjoint closed
images, and satisfy
\begin{equation}\label{flex:normalization}
 F(0)=0,\qquad F'(0)=1,\qquad G(\infty)=\infty.
\end{equation}
Their complement is a bounded annulus
$$
 A(F,G)=\riem\setminus
 \bigl(F(\ov\DD)\cup G(\ov{\DD^*})\bigr).
$$
Choose a continuous lift of the matching between its two boundary
components. This choice includes an integer winding number. For each
$x\in S^1$, let $\gamma(x)$ be the hyperbolic geodesic in the specified
homotopy class joining $F(x)$ to $G(p(x))$.

To see that these arcs foliate the annulus, lift it to a strip and
map the strip onto the upper half-plane, with its ends at $0,\infty$.
The lifted endpoints are $-a,b$ with $a,b>0$. As the lifted parameter
increases, both $a$ and $b$ increase continuously from zero to infinity,
since the matching preserves orientation. The semicircles on $[-a,b]$
are strictly nested and sweep out the upper half-plane. A deck
transformation multiplies both $a$ and $b$ by the same positive factor.
Hence the semicircles descend to a continuous foliation for each
choice of lift. On a compact fundamental interval the projected arcs
vary continuously in $C^1$ and have uniformly bounded length, since
the covering extends conformally across the boundary away from the
two ends.

\begin{lem}[Diameter of a connecting geodesic]
\label{flex:shadowing}
Let $A$ be a bounded annulus with analytic Jordan boundary components.
Let $c$ be a crosscut joining the two components and $\gamma$ the
hyperbolic geodesic homotopic to $c$ relative to its endpoints. Then
\begin{equation}\label{flex:shadow-constant}
 \diam\gamma\le 2(1+\sqrt2)^2\diam c<12\diam c.
\end{equation}
\end{lem}

\begin{proof}
Lift $c$ and $\gamma$ to the covering strip with the same endpoints.
At any interior point of the lifted geodesic the two boundary arcs
between the endpoints have harmonic measure $1/2$ each. Indeed,
a conformal map sending the geodesic to the imaginary axis of the
upper half-plane sends these arcs to the two real half-lines.
To exit through the arc on the other side of the lifted crosscut,
Brownian motion must hit that crosscut. Projecting to $A$ gives
\begin{equation}\label{flex:travel}
 \mathbb P_z\{\text{hit }c\text{ before leaving }A\}\ge\tfrac12
 \qquad(z\in\gamma\cap A).
\end{equation}

Let $q$ be the endpoint on the outer boundary and put $a=\diam c$.
If $|z-q|>a$, hitting $c$ requires reaching $\partial D(q,a)$
while avoiding the unbounded complementary component containing $q$.
Under $\zeta=a/(w-q)$ this component contains an arc from zero
to the unit circle. Rotate so that $z$ goes to $t=a/|z-q|$.
By Beurling's projection theorem \cite[Theorem~III.9.2]{GM},
the probability in \eqref{flex:travel} is at most the harmonic
measure of $S^1$ in $\DD\setminus(-1,0]$ at $t$. The map
$\zeta\mapsto(1+i\sqrt\zeta)/(1-i\sqrt\zeta)$ takes the slit disk
onto the first quadrant and $S^1\setminus\{-1\}$ onto the positive
imaginary axis.
Thus
$$
 \tfrac12\le\frac4\pi\arctan\sqrt t,
 \qquad |z-q|\le(1+\sqrt2)^2a.
$$
The latter bound holds on all of $\gamma$ and gives
\eqref{flex:shadow-constant}.
\end{proof}

\subsection{Bishop's construction}

\begin{lem}[Localized exact realizations]
\label{flex:bishop-input}
Let $p$ be orientation preserving and log-singular and let $(F,G)$ be
an analytic pair with a continuous lift of the matching and connecting
geodesics $\gamma(x)$.
For every $\eta>0$ there are a Jordan curve $K$ and conformal maps
$f:\DD\to\Omega$, $g:\DD^*\to\Omega^*$ onto its bounded and unbounded
complementary components, normalized by \eqref{flex:normalization},
such that $f=g\circ p$ on $S^1$ and
\begin{equation}\label{flex:localization}
 \dist\bigl(f(x),\gamma(x)\bigr)\le\eta\qquad(x\in S^1).
\end{equation}
\end{lem}

\begin{proof}
In the proof of \cite[Theorem~25, pp.~640--642]{Bishop2007} take
Bishop's $h$ equal to $p$ and start with $(F,G)$. For the initial
foliation $\mathcal C_0$ take the geodesics $\gamma(x)$ corresponding
to the chosen lift. The images already have disjoint closures and
analytic boundaries, so we can omit the initial shrinking on p.~642.
The length bound there holds for each lift. The quadrilaterals on pp.~645--647 use
the order of the leaves, their orthogonality to the boundary and a
smooth curve cutting each leaf approximately in half. For the
localization in \cite[Lemma~29, pp.~648--649]{Bishop2007} we use
that, given $\eps>0$, any two leaves
at sufficiently small distance have Hausdorff distance less than
$\eps$. This follows from compactness, continuity and disjointness.

For the smooth curve on p.~646 we give a detail, since the matching
is only a homeomorphism. Parametrize the semicircles above by
$u=\log a+\log b$. Both logarithms are increasing and $1$-Lipschitz.
The arclength midpoints of the projected leaves form a periodic
Lipschitz curve $M(u)$, since the fraction of arclength along the
projected arc depends smoothly on $a,b$ and the angle $\theta$ on
the semicircle and has nonzero angular derivative. At the lifted
midpoint the outward normal component of the velocity is
$$
 \tfrac12\bigl(a'(u)(1-\cos\theta)+b'(u)(1+\cos\theta)\bigr)
$$
almost everywhere, by differentiating
$(b-a)/2+(a+b)e^{i\theta}/2$. This component is bounded below by a
positive constant on a fundamental interval, since
$a'/a+b'/b=1$ almost everywhere and $\theta$ stays away from $0,\pi$.
The same holds after projection, with the continuous unit normal
field to the leaves induced by the outward normals. The leaf parameter
modulo its period and the fraction of arclength along a leaf identify
the closed annulus with $S^1\times[0,1]$, with $M$ corresponding
to $S^1\times\{1/2\}$.

Smooth $M$ by periodic convolution with a nonnegative approximate
identity of small support. The normal component of its derivative
remains positive by uniform continuity of the normal field and
boundedness of $M'$. The smoothed curve crosses every leaf exactly
once, since all crossings have the same sign and the algebraic
intersection number has absolute value one by homotopy to $M$. The crossing points
are uniformly close in arclength to the midpoints by continuity of
the arclength coordinates. Since each leaf has length at least the
distance between the boundary components, we can make both pieces
shorter than $7/12$ of the leaf and still absorb the arbitrarily
small errors on p.~647 in the contraction factor $2/3$.
In Lemma~28 on p.~647 the shortest path is taken in the union
of the transverse curve and the slits at the next step. The path
constructed just before that lemma gives an upper bound for its
length for every choice of the initial lift.

Take $r=1/2$ in Theorem~25 and let the approximation errors there
and in Lemma~29 tend to zero. We obtain conformal pairs
$(\hat f,\hat g)$ realizing $p$, with $\hat f\to F$ uniformly on
$|z|\le1/2$ and $\hat g(\infty)\to\infty$ in the spherical metric.
Taking radial limits in Lemma~29 gives
$$
 \sup_{x\in S^1}\dist\bigl(\hat f(x),\gamma(x)\bigr)\longrightarrow0 .
$$
Put $\alpha=1/\hat g(\infty)$, with $1/\infty=0$, and
$S(z)=z/(1-\alpha z)$. Then $S\circ\hat g$ fixes infinity and
$S$ tends uniformly to the identity on every fixed bounded disk.
By Cauchy's formula $a=(S\circ\hat f)(0)\to0$ and
$b=(S\circ\hat f)'(0)\to1$. Postcompose both maps with
$T(z)=(S(z)-a)/b$. Their boundary values stay in a fixed bounded
neighbourhood of the leaves, where $T$ tends uniformly to the identity.
The normalized maps therefore satisfy \eqref{flex:localization}
for sufficiently small initial errors.
\end{proof}

Write $[P,Q]$ for the pair $x\mapsto(P(x),Q(1/x))$ on $S^1$.
We make the following observation. Let $h$ be log-singular, $(P,Q)$
an analytic pair and $0<d<1$. Suppose that for each $x\in S^1$
there is a crosscut of $A(P,Q)$ joining $P(x)$ to $Q(p(x))$ of
diameter less than $d/12$. Then some $[f,g]\in\mathcal R_h$ satisfies
$$
 \|[f,g]-[P,Q]\|<d.
$$

Indeed, by the Koebe quarter theorem $|P(x)|\ge1/4$.
Thus each of the indicated crosscuts lies in the half-plane
$\operatorname{Re}(z/P(x))>0$. Its change of argument is the principal
argument of $Q(p(x))/P(x)$, continuous in $x$. Since winding about
zero distinguishes the homotopy classes, these crosscuts specify
one continuous lift of the matching. By \eqref{flex:shadow-constant} the
corresponding geodesics have diameters at most $Cd/12$, where
$C=2(1+\sqrt2)^2<12$. Apply \lemref{flex:bishop-input} with
$\eta<d(1-C/12)$. Both endpoints of $\gamma(x)$ are then within
$d$ of $f(x)=g(p(x))$, which gives the assertion since $p$ is onto.

\subsection{Approximation of a given realization}
We call an analytic pair $(P,Q)$ rational if $P$ is a polynomial,
$Q(z)=bz+b_0+\cdots+b_mz^{-m}$ and all coefficients are rational
complex numbers.

\begin{lem}\label{flex:approximation-pair}
Let $(u,v)$ be the normalized boundary maps of a welding $h$.
For every $\eps>0$ there are a rational analytic pair $(P,Q)$
and a $\delta>0$ such that
$$
 \|[P,Q]-(u,v)\|<\eps
$$
and for every orientation-reversing circle homeomorphism $\tilde h$
with $\|\tilde h-h\|_\infty<\delta$ and every $x\in S^1$ there is a
crosscut of $A(P,Q)$ joining $P(x)$ to $Q(\tilde p(x))$ of diameter
less than $\eps$, where $\tilde p=c\circ\tilde h^{-1}$.
\end{lem}

\begin{proof}
Write $(u,v)=[f,g]$. For $0<\rho<1$ put
$$
 P_0(z)=f(\rho z)/\rho,\qquad Q_0(z)=g(z/\rho)/\rho .
$$
These maps form an analytic pair. The arcs
$$
 \rho^{-1}f([\rho,1]x),\qquad
 \rho^{-1}g([1,1/\rho]p(x))
$$
meet only at $f(x)/\rho$ and form a crosscut. As $\rho\to1$,
$[P_0,Q_0]\to(u,v)$ uniformly and the diameters of the crosscuts
tend uniformly to zero. Choose $\rho$ so that both the approximation
error and the diameters are less than $\eps$.

Fix a rational $1<r<1/\rho$. The enlarged disks still have disjoint
images under $P_0,Q_0$. The part of the crosscut between $P_0(rx)$
and $Q_0(p(x)/r)$ is a compact path in $A(P_0,Q_0)$. Replace it by
a polygonal path in this annulus with the same endpoints and rational
internal vertices, keeping the diameter of the union with
$$
 P_0([1,r]x),\qquad Q_0([1/r,1]p(x))
$$
less than $\eps$. For each list of internal vertices these conditions
are open in $x$. By compactness finitely many lists suffice, and they
still suffice under small uniform perturbations of $p$ and of the
maps on the enlarged disks, in the spherical metric for $Q_0$.

Approximate $P_0(z)$ and $zQ_0(1/z)$ on a closed disk of radius
strictly between $r$ and $1/\rho$ by polynomials $P(z)$ and $zQ(1/z)$
with rational complex coefficients, keeping $P(0)=0$, $P'(0)=1$.
Since $zQ_0(1/z)$ has no zeros there, Cauchy's estimate gives uniform
convergence of the divided differences of $P(z)$ and $1/Q(1/z)$
on $|z|\le r$. Thus sufficiently close approximations preserve
univalence and disjointness on the enlarged disks and satisfy
$\|[P,Q]-(u,v)\|<\eps$. Since $\tilde h\to h$ uniformly implies
$\tilde p\to p$ uniformly, the same lists work for all sufficiently
close $\tilde h$. Erasing loops gives the required crosscuts.
\end{proof}

\begin{cor}\label{flex:approximation}
Let $(u,v)$ be the normalized boundary maps of any welding $h$.
For every $\eps>0$ there is a $\delta>0$ such that each log-singular
orientation-reversing circle homeomorphism $\tilde h$ with
$\|\tilde h-h\|_\infty<\delta$ has a realization whose normalized
boundary maps $(\tilde u,\tilde v)$ satisfy
$$
 \|\tilde u-u\|_\infty<\eps,\qquad
 \|\tilde v-v\|_\infty<\eps.
$$
\end{cor}
\begin{proof}
Take $0<d<\min\{1,\eps/2\}$ and apply \lemref{flex:approximation-pair}
with $d/12$ in place of $\eps$. By the observation following
\lemref{flex:bishop-input} some $(\tilde u,\tilde v)\in\mathcal R_{\tilde h}$
is within $d$ of $[P,Q]$, hence within $\eps$ of $(u,v)$.
\end{proof}

\subsection{Testing an open ball}
\begin{lem}\label{flex:ball}
Let $h$ be orientation reversing and log-singular.
One can semidecide whether an open ball $B(U,R)$ meets
$\mathcal R_h$, uniformly from $h,U,R$.
\end{lem}

\begin{proof}
Search for a rational analytic pair $(P,Q)$ and a rational $0<d<1$
such that
\begin{equation}\label{flex:ball-bound}
 \|[P,Q]-U\|+d<R
\end{equation}
and for each $x\in S^1$ there is a crosscut from $P(x)$ to $Q(p(x))$
of diameter less than $d/12$ as in the proof of
\lemref{flex:approximation-pair}.

Enumerate the rational coefficients and $d$, checking
\eqref{flex:normalization} and $b\ne0$ exactly. Search in parallel
for rational $r>1$ such that $P(z)$ and
$1/Q(1/z)$ are holomorphic and injective on $|z|\le r$, and
$P(\{|z|\le r\})$ and $Q(\{|z|\ge1/r\})$ have positive spherical
distance. On a pole-free disk a positive lower bound for the modulus
of the divided difference, with the derivative on the diagonal,
certifies injectivity. The inequality \eqref{flex:ball-bound} is
also a strict test on a compact set.

For each list of rational internal vertices we use the polygonal
path and the two end arcs in the proof of \lemref{flex:approximation-pair}
with $\eps=d/12$. Positive distance of the polygonal path from
$\riem\setminus A(P,Q)$ and the strict diameter bound on the union
give an effectively open set of $x$. We search for finitely many such
sets covering $S^1$.

If the search succeeds, the observation following
\lemref{flex:bishop-input} and \eqref{flex:ball-bound} give a
realization in the ball. Conversely, let $(u,v)\in B(U,R)\cap\mathcal R_h$.
Choose a rational $0<d<1$ with $\|(u,v)-U\|+2d<R$.
The proof of \lemref{flex:approximation-pair} with $\eps=d/12$
gives such a pair, a rational $r>1$ and finitely many lists passing
all the tests.
\end{proof}

\begin{proof}[Proof of \thmref{flex:main}]
By \cite[Theorem~3]{Bishop2007}, $p$ has a flexible realization,
so $\mathcal R_h$ is nonempty. All its members give flexible curves,
since two realizations are identified by a sphere homeomorphism
conformal off their boundaries.

Working relative to $X$, use \lemref{flex:ball} to enumerate all
balls with rational polygonal centres and positive rational radii
meeting $\mathcal R_h$. Starting in each such ball, search successively
in the enumeration for balls of radii less than $2^{-n}$ whose
closures lie strictly inside the preceding ball. At every step some
such ball contains a member of $\mathcal R_h$. The centres have a
computable limit which belongs to $\mathcal R_h$ by closedness and
lies in the initial ball. Running these searches in parallel gives
the required dense sequence.

The boundary values compute $f_+(z)$ and $B(z)=zf_-(z)$ on $\ov\DD$
by the Poisson formula and \eqref{jm:poisson}. Since $B(0)\ne0$, the pair $(B(z),z)$
computes $f_-$ as a sphere-valued map. The restriction of $f_+$ to
$S^1$ parametrizes the Jordan curve and computes its compact image.
\end{proof}

\section*{Acknowledgements}
Ilia Binder and Michael Yampolsky were each supported by an NSERC
Discovery Grant. Malik Younsi was supported by NSF Grant DMS-2350530.

\begin{samepage}
\section*{Use of artificial intelligence}
We used ChatGPT (OpenAI) and Claude (Anthropic) to check proofs and
improve the exposition. ChatGPT also proposed and drafted parts of
the arguments. The authors subsequently rewrote the arguments. They take responsibility for the results and proofs.
\end{samepage}

\raggedbottom
\bibliographystyle{welding}
\bibliography{references}

\begin{thebibliography}{XXX}
\raggedright

\bibitem{AIM2009}
K.~Astala, T.~Iwaniec, G.~Martin, \emph{Elliptic Partial Differential Equations
  and Quasiconformal Mappings in the Plane}, Princeton Math. Ser. \textbf{48},
  Princeton Univ. Press, Princeton, NJ, 2009. \newblock
  \href{https://doi.org/10.1515/9781400830114}{doi:10.1515/9781400830114}.

\bibitem{AIMO}
K.~Astala, T.~Iwaniec, G.~J.~Martin, J.~Onninen, \emph{Extremal mappings of
  finite distortion}, Proc. Lond. Math. Soc. (3) \textbf{91} (2005), 655--702.
  \newblock
  \href{https://doi.org/10.1112/S0024611505015376}{doi:10.1112/S0024611505015376}.

\bibitem{AJKS2011}
K.~Astala, P.~Jones, A.~Kupiainen, E.~Saksman, \emph{Random conformal
  weldings}, Acta Math. \textbf{207} (2011), 203--254. \newblock
  \href{https://doi.org/10.1007/s11511-012-0069-3}{doi:10.1007/s11511-012-0069-3},
  \href{https://arxiv.org/abs/0909.1003}{arXiv:0909.1003}.

\bibitem{Bes}
A.~S.~Besicovitch, \emph{On sufficient conditions for a function to be
  analytic, and on behaviour of analytic functions in the neighbourhood of
  non-isolated singular points}, Proc. Lond. Math. Soc. (2) \textbf{32} (1931),
  1--9. \newblock
  \href{https://doi.org/10.1112/plms/s2-32.1.1}{doi:10.1112/plms/s2-32.1.1}.

\bibitem{Binder_Rojas_Yampolsky_2014}
I.~Binder, C.~Rojas, M.~Yampolsky, \emph{Computable Carath\'eodory theory},
  Adv. Math. \textbf{265} (2014), 280--312. \newblock
  \href{https://doi.org/10.1016/j.aim.2014.07.039}{doi:10.1016/j.aim.2014.07.039},
  \href{https://arxiv.org/abs/1209.6096v2}{arXiv:1209.6096v2}.

\bibitem{BRY2019}
I.~Binder, C.~Rojas, M.~Yampolsky, \emph{Carath\'eodory convergence and
  harmonic measure}, Potential Anal. \textbf{51} (2019), 499--509. \newblock
  \href{https://doi.org/10.1007/s11118-018-9721-7}{doi:10.1007/s11118-018-9721-7}.

\bibitem{BishopRect}
C.~J.~Bishop, \emph{Conformal welding of rectifiable curves}, Math. Scand.
  \textbf{67} (1990), 61--72. \newblock
  \href{https://doi.org/10.7146/math.scand.a-12320}{doi:10.7146/math.scand.a-12320}.

\bibitem{Bishop2007}
C.~J.~Bishop, \emph{Conformal welding and Koebe's theorem}, Ann. of Math. (2)
  \textbf{166} (2007), 613--656. \newblock
  \href{https://doi.org/10.4007/annals.2007.166.613}{doi:10.4007/annals.2007.166.613}.

\bibitem{BishopRemovability}
C.~J.~Bishop, \emph{Conformal removability is hard}, EMS Surv. Math. Sci.
  (2026), published online first, 29 October 2026. \newblock
  \href{https://doi.org/10.4171/EMSS/123}{doi:10.4171/EMSS/123},
  \href{https://www.math.stonybrook.edu/~bishop/papers/notborel.pdf}{author's
  preprint}.

\bibitem{BrattkaDeBrechtPauly2012}
V.~Brattka, M.~de Brecht, A.~Pauly, \emph{Closed choice and a uniform low basis
  theorem}, Ann. Pure Appl. Logic \textbf{163} (2012), no.~8, 986--1008.
  \newblock
  \href{https://doi.org/10.1016/j.apal.2011.12.020}{doi:10.1016/j.apal.2011.12.020},
  \href{https://arxiv.org/abs/1002.2800v2}{arXiv:1002.2800v2}.

\bibitem{CCH1996}
J.~Chen, Z.~Chen, C.~He, \emph{Boundary correspondence under
  $\mu(z)$-homeomorphisms}, Michigan Math. J. \textbf{43} (1996), 211--220.
  \newblock
  \href{https://doi.org/10.1307/mmj/1029005458}{doi:10.1307/mmj/1029005458}.

\bibitem{David1988}
G.~David, \emph{Solutions de l'\'equation de Beltrami avec $\|\mu\|_\infty=1$},
  Ann. Acad. Sci. Fenn. Ser. A I Math. \textbf{13} (1988), 25--70. \newblock
  \href{https://doi.org/10.5186/aasfm.1988.1303}{doi:10.5186/aasfm.1988.1303}.

\bibitem{FlorincescuMartinYao2026}
M.~Florincescu, G.~Martin, C.~Yao, \emph{Modulus of continuity for finite
  energy homeomorphisms of the circle}, Preprint (2026). \newblock
  \href{https://doi.org/10.48550/arXiv.2611.00904}{doi:10.48550/arXiv.2611.00904},
  \href{https://arxiv.org/abs/2611.00904}{arXiv:2611.00904}.

\bibitem{GM}
J.~B.~Garnett, D.~E.~Marshall, \emph{Harmonic Measure}, New Math. Monogr.
  \textbf{2}, Cambridge Univ. Press, Cambridge, 2005. \newblock
  \href{https://doi.org/10.1017/CBO9780511546617}{doi:10.1017/CBO9780511546617}.

\bibitem{LM}
X.~Gu, J.~H.~Lutz, E.~Mayordomo, \emph{Curves that must be retraced}, Inform.
  Comput. \textbf{209} (2011), 992--1006. \newblock
  \href{https://doi.org/10.1016/j.ic.2011.01.004}{doi:10.1016/j.ic.2011.01.004}.

\bibitem{Hamilton2002}
D.~H.~Hamilton, \emph{Conformal welding}, in Handbook of Complex Analysis:
  Geometric Function Theory, Vol.~1, North-Holland, Amsterdam, 2002, 137--146.
  \newblock
  \href{https://doi.org/10.1016/S1874-5709(02)80006-3}{doi:10.1016/S1874-5709(02)80006-3}.

\bibitem{HKO}
S.~Hencl, P.~Koskela, J.~Onninen, \emph{A note on extremal mappings of finite
  distortion}, Math. Res. Lett. \textbf{12} (2005), 231--237. \newblock
  \href{https://doi.org/10.4310/MRL.2005.v12.n2.a8}{doi:10.4310/MRL.2005.v12.n2.a8}.

\bibitem{JonesSmirnov2000}
P.~W.~Jones, S.~K.~Smirnov, \emph{Removability theorems for Sobolev functions
  and quasiconformal maps}, Ark. Mat. \textbf{38} (2000), 263--279. \newblock
  \href{https://doi.org/10.1007/BF02384320}{doi:10.1007/BF02384320}.

\bibitem{KarafylliaNtalampekos2022}
C.~Karafyllia, D.~Ntalampekos, \emph{Extension of boundary homeomorphisms to
  mappings of finite distortion}, Proc. Lond. Math. Soc. (3) \textbf{125}
  (2022), no.~3, 488--510. \newblock
  \href{https://doi.org/10.1112/plms.12462}{doi:10.1112/plms.12462}.

\bibitem{Lehto1970}
O.~Lehto, \emph{Homeomorphisms with a given dilatation}, in Proceedings of the
  Fifteenth Scandinavian Congress (Oslo, 1968), Lecture Notes in Math.
  \textbf{118}, Springer, Berlin, 1970, 58--73. \newblock
  \href{https://doi.org/10.1007/BFb0060252}{doi:10.1007/BFb0060252}.

\bibitem{LehtoVirtanen1973}
O.~Lehto, K.~I.~Virtanen, \emph{Quasiconformal Mappings in the Plane}, 2nd ed.,
  Grundlehren Math. Wiss. \textbf{126}, Springer, New York--Heidelberg, 1973.
  \newblock
  \href{https://doi.org/10.1007/978-3-642-65513-5}{doi:10.1007/978-3-642-65513-5}.

\bibitem{LMMN}
M.~Lyubich, S.~Merenkov, S.~Mukherjee, D.~Ntalampekos, \emph{David extension of
  circle homeomorphisms, welding, mating, and removability}, Mem. Amer. Math.
  Soc. \textbf{313} (2025), no.~1588. \newblock
  \href{https://doi.org/10.1090/memo/1588}{doi:10.1090/memo/1588}.

\bibitem{MM2024}
V.~Margarint, T.~Mesikepp, \emph{Drivers, hitting times, and weldings in
  Loewner's equation}, J. Lond. Math. Soc. (2) \textbf{109} (2024), no.~1,
  e12843. \newblock
  \href{https://doi.org/10.1112/jlms.12843}{doi:10.1112/jlms.12843},
  \href{https://arxiv.org/abs/2212.08291v1}{arXiv:2212.08291v1}.

\bibitem{Miller2002}
J.~S.~Miller, \emph{Effectiveness for embedded spheres and balls}, Electron.
  Notes Theor. Comput. Sci. \textbf{66} (2002), no.~1, 127--138. \newblock
  \href{https://doi.org/10.1016/S1571-0661(04)80384-0}{doi:10.1016/S1571-0661(04)80384-0}.

\bibitem{OnninenZhong2005}
J.~Onninen, X.~Zhong, \emph{A note on mappings of finite distortion: the sharp
  modulus of continuity}, Michigan Math. J. \textbf{53} (2005), 329--335.
  \newblock
  \href{https://doi.org/10.1307/mmj/1123090772}{doi:10.1307/mmj/1123090772}.

\bibitem{Pommerenke1992}
Ch.~Pommerenke, \emph{Boundary Behaviour of Conformal Maps}, Grundlehren Math.
  Wiss. \textbf{299}, Springer, Berlin, 1992. \newblock
  \href{https://doi.org/10.1007/978-3-662-02770-7}{doi:10.1007/978-3-662-02770-7}.

\bibitem{Rodriguez2026Dimension}
A.~Rodriguez, \emph{Flexible curves and Hausdorff dimension}, preprint (2026).
  \newblock
  \href{https://doi.org/10.48550/arXiv.2601.14125}{doi:10.48550/arXiv.2601.14125},
  \href{https://arxiv.org/abs/2601.14125v1}{arXiv:2601.14125v1}.

\bibitem{RSY2012}
V.~Ryazanov, U.~Srebro, E.~Yakubov, \emph{Integral conditions in the theory of
  the Beltrami equations}, Complex Var. Elliptic Equ. \textbf{57} (2012),
  no.~12, 1247--1270. \newblock
  \href{https://doi.org/10.1080/17476933.2010.534790}{doi:10.1080/17476933.2010.534790},
  \href{https://arxiv.org/abs/1001.2821v11}{arXiv:1001.2821v11}.

\bibitem{Soare2016}
R.~I.~Soare, \emph{Turing Computability: Theory and Applications}, Theory and
  Applications of Computability, Springer, Berlin--Heidelberg, 2016. \newblock
  \href{https://doi.org/10.1007/978-3-642-31933-4}{doi:10.1007/978-3-642-31933-4}.

\bibitem{VW2020}
F.~Viklund, Y.~Wang, \emph{Interplay between Loewner and Dirichlet energies via
  conformal welding and flow-lines}, Geom. Funct. Anal. \textbf{30} (2020),
  289--321. \newblock
  \href{https://doi.org/10.1007/s00039-020-00521-9}{doi:10.1007/s00039-020-00521-9}.

\bibitem{Weihrauch2000}
K.~Weihrauch, \emph{Computable Analysis: An Introduction}, Texts in Theoretical
  Computer Science. An EATCS Series, Springer, Berlin--Heidelberg, 2000.
  \newblock
  \href{https://doi.org/10.1007/978-3-642-56999-9}{doi:10.1007/978-3-642-56999-9}.

\bibitem{You}
M.~Younsi, \emph{On removable sets for holomorphic functions}, EMS Surv. Math.
  Sci. \textbf{2} (2015), 219--254. \newblock
  \href{https://doi.org/10.4171/EMSS/12}{doi:10.4171/EMSS/12}.

\bibitem{Zakeri2008}
S.~Zakeri,
  \emph{\href{https://www.acadsci.fi/mathematica/Vol33/vol33pp241-260.pdf}{On
  boundary homeomorphisms of trans-quasiconformal maps of the disk}}, Ann.
  Acad. Sci. Fenn. Math. \textbf{33} (2008), 241--260.
\end{thebibliography}
\end{document}